\documentclass[11pt,reqno]{amsart}
\usepackage[T1]{fontenc}
\usepackage{lmodern,amssymb,mathtools,mathrsfs}
\usepackage{dutchcal}
\usepackage[a4paper,hmargin=29mm,vmargin=27mm]{geometry}
\usepackage[colorlinks=true,
  linkcolor=blue!50!black,
  citecolor=blue!50!black,
  urlcolor=blue!50!black]{hyperref}
\usepackage{xcolor}
\numberwithin{equation}{section}
\newtheorem{theorem}{Theorem}[section]
\newtheorem{lemma}[theorem]{Lemma}
\newtheorem{proposition}[theorem]{Proposition}
\newtheorem{corollary}[theorem]{Corollary}
\theoremstyle{definition}
\newtheorem{definition}[theorem]{Definition}
\newtheorem{example}[theorem]{Example}
\newtheorem{remark}[theorem]{Remark}
\newcommand{\R}{\mathbb R}
\newcommand{\E}{\mathbb E}
\newcommand{\Prob}{\mathbb P}
\newcommand{\Pc}{\mathcal P}
\newcommand{\F}{\mathcal F}
\newcommand{\A}{\mathcal A}
\newcommand{\Law}{\mathscr L}
\newcommand{\dd}{\mathop{}\!\mathrm{d}}
\newcommand{\ind}{\mathbf 1}
\newcommand{\Lip}{\operatorname{Lip}}

\newcommand{\assumptionlabel}[1]{\textup{\textbf{(#1)}}}
\newcommand{\norm}[1]{\lVert #1\rVert}
\allowdisplaybreaks[4]

\begin{document}
\title[Weak well-posedness for distribution-dependent SDEs]{Weak well-posedness for
  distribution-dependent SDEs driven by L\'evy noise}
\author{Mingkun Ye}
\address{School of Mathematics and Statistics, Wuhan University, Wuhan 430072, China}
\email{mingkunye@foxmail.com}
\date{}
\begin{abstract}
We study distribution-dependent SDEs (DDSDEs) with spatially measurable drift and
additive L\'evy noise $L$. Fix $\theta\geqslant1$ and assume that $L_1$ and the
initial law have finite $\theta$-moments. For some $1<\alpha\leqslant2$, suppose the
noise density $p_t$ satisfies $\|\nabla p_t(\cdot)\|_1\leqslant M_Tt^{-1/\alpha}$ on
every finite horizon $0<t\leqslant T$. On each finite horizon, suppose that for a.e.\ $(t,x)$ the
drift is $\mathbb W_\theta$-continuous at absolutely continuous laws and
satisfies $|b(t,x,\mu)|\leqslant K_1+G(t,x)$ for all $\mu$ with finite
$\theta$-moment. We prove global weak existence for $G\in L^q([0,T];L^p(\R^d))$
when $d/p+\alpha/q<\alpha-1$ and for $G\in L^{q,1}([0,T];L^p(\R^d))$ when
$d/p+\alpha/q=\alpha-1$, with $1<p,q<\infty$.
In both cases, we construct a weak solution whose marginal flow is continuous in
$\mathbb W_\theta$. For every weak solution, the marginal law has a density at each
positive time. In the critical case, this density satisfies
$\|\rho_t\|_{L^{p/(p-1)}(\R^d)}\leqslant C_T t^{-d/(\alpha p)}$ for $0<t\leqslant T$.
If the drift is also $\mathbb W_1$-Lipschitz in the law variable with coefficient
$K_2+H(t,x)$, where $H$ is in the same mixed-norm space, we obtain uniqueness
in law on path space and $\mathbb W_1$-stability of the marginals with respect
to the initial law, uniformly on finite horizons.
\end{abstract}
\maketitle
\raggedbottom

\section{Introduction}
Let $L$ be a L\'evy process on $\R^d$, $d\geqslant1$. We consider the DDSDE
\begin{equation}\label{eq:sde}
  X_t=X_0+\int_0^t b(r,X_r,\Law(X_r))\dd r+L_t,\qquad t\geqslant0,
\end{equation}
where $\Law(X_r)$ is the distribution of $X_r$. We ask which regularity in the law
variable suffices for weak well-posedness with a spatially measurable drift.

\subsection{Assumptions on the noise and coefficients}\label{subsec:notation}
Let $\Pc(\R^d)$ be the set of Borel probability measures on $\R^d$ and let
$\mathcal L^d$ denote Lebesgue measure on
$\R^d$. For $1\leqslant\theta<\infty$, set
\begin{equation*}
  \Pc_\theta=\Pc_\theta(\R^d)
  :=\left\{\mu\in\Pc(\R^d):\int_{\R^d}|x|^\theta\,\mu(\dd x)<\infty\right\}.
\end{equation*}
Its absolutely continuous subclass is
\begin{equation*}
  \Pc_\theta^{ac}:=\{\mu\in\Pc_\theta:\mu\ll\mathcal L^d\}.
\end{equation*}
For a random variable $Y$ and a Borel set $A$ in its state space, write
$\Law(Y)(A):=\Prob(Y\in A)$. For a measure or finite signed measure $\eta$ on $\R^d$, set
$\eta(f):=\int_{\R^d}f(x)\,\eta(\dd x)$ for integrable $f$.
For $\mu,\eta\in\Pc_\theta$, let $\Pi(\mu,\eta)$ be the set of couplings of $\mu$
and $\eta$.
The Wasserstein distance is
\begin{equation*}
  \mathbb W_\theta(\mu,\eta)^\theta
  :=\inf_{\pi\in\Pi(\mu,\eta)}\int_{\R^d\times\R^d}|x-y|^\theta\,\pi(\dd x,\dd y).
\end{equation*}
For $\mu_n,\mu\in\Pc_\theta$, the criterion in \cite[Theorem 6.9]{Villani2009} gives
\begin{equation}\label{eq:wasserstein-convergence}
  \lim_{n\to\infty}\mathbb W_\theta(\mu_n,\mu)=0
  \quad\Longleftrightarrow\quad
  \Bigl(\mu_n\Rightarrow\mu,\ \
    \lim_{n\to\infty}\mu_n(|\cdot|^\theta)=\mu(|\cdot|^\theta)\Bigr),
\end{equation}
where $\Rightarrow$ denotes weak convergence.

Take $L_0=0$. We use the standard small-jump compensation function
$z\ind_{\{|z|\leqslant1\}}$ and write $(b_L,Q,\nu)$ for the corresponding L\'evy
triplet of $L$. Here $b_L\in\R^d$ is the constant drift vector, $Q$ the Gaussian
covariance matrix and $\nu$ the L\'evy measure.

For a Borel set $B\subset\R^d\setminus\{0\}$, define the jump measure of $L$ by
\begin{equation*}
  \mathcal N((0,t]\times B)
  :=\sum_{0<r\leqslant t,\ L_r\ne L_{r-}}\ind_B(L_r-L_{r-}),
  \qquad t\geqslant0.
\end{equation*}
By the L\'evy--It\^o decomposition \cite[Chapter 4]{SATO2013}, $\mathcal N$ is a Poisson
random measure with intensity $\dd r\,\nu(\dd z)$. Almost surely, for all
$t\geqslant0$,
\begin{equation}\label{eq:levy-ito}
  L_t=b_L t+L_t^{\mathrm c}
    +\int_{(0,t]}\int_{0<|z|\leqslant1}
      z\bigl[\mathcal N(\dd r,\dd z)-\dd r\,\nu(\dd z)\bigr]
    +\int_{(0,t]}\int_{|z|>1}z\,\mathcal N(\dd r,\dd z).
\end{equation}
Here $L^{\mathrm c}$ is the continuous Gaussian martingale part with
$\langle L^{\mathrm c}\rangle_t=tQ$, independent of $\mathcal N$.

We now state the assumptions on the driving process and the drift.

\smallskip
\noindent\assumptionlabel{N} Fix a moment order $\theta\in[1,\infty)$. For every
$t>0$, assume that $\Law(L_t)(\dd x)=p_t(x)\dd x$ with $p_t$ and its weak first
derivatives in $L^1(\R^d)$. We require that for some $1<\alpha\leqslant2$ and every
$T>0$, there is $M_T<\infty$ such that
\begin{equation}\label{eq:noise}
  \norm{\nabla p_t(\cdot)}_1\leqslant M_T t^{-1/\alpha},\qquad 0<t\leqslant T,
\end{equation}
and that the L\'evy measure satisfies the large-jump moment condition
\begin{equation}\label{eq:moment}
  \int_{|z|>1}|z|^\theta\,\nu(\dd z)<\infty.
\end{equation}

Fix $p,q\in(1,\infty)$ with $d/p+\alpha/q\leqslant\alpha-1$.
For each $T>0$, the following integrability conditions apply to $G$ in
\assumptionlabel{E} and to $H$ when \assumptionlabel{U} is imposed.
\begin{equation}\label{eq:sub}
  G,H\in
  \begin{cases}
    L^q([0,T];L^p(\R^d)), & \text{if }d/p+\alpha/q<\alpha-1,\\
    L^{q,1}([0,T];L^p(\R^d)), & \text{if }d/p+\alpha/q=\alpha-1.
  \end{cases}
\end{equation}
The rows of \eqref{eq:sub} give the subcritical and critical cases. Here
$L^{q,1}([0,T];L^p(\R^d))$ is the mixed Lorentz space defined in
\eqref{eq:mixed-lorentz-space}.

For weak existence, assume a growth bound and continuity at absolutely continuous laws.

\smallskip
\noindent\assumptionlabel{E} Let $b:[0,\infty)\times\R^d\times\Pc_\theta\to\R^d$ be
jointly Borel for the $\mathbb W_\theta$ topology on $\Pc_\theta$.
For each \mbox{$T>0$}, there exist $K_1\geqslant0$, a nonnegative Borel function
$G$ satisfying \eqref{eq:sub}, and a Borel set $D\subset[0,T]\times\R^d$ with
$\mathcal L^{d+1}(D)=0$ such that, for every
$(t,x)\in([0,T]\times\R^d)\setminus D$,
\begin{equation}\label{eq:drift-growth}
  |b(t,x,\mu)|\leqslant K_1+G(t,x)\qquad\text{for every }\mu\in\Pc_\theta.
\end{equation}
At each such $(t,x)$, for every sequence $(\mu_j)_{j\geqslant1}\subset\Pc_\theta$
and every $\mu\in\Pc_\theta^{ac}$, we require
\begin{equation}\label{eq:drift-continuity}
  \lim_{j\to\infty}\mathbb W_\theta(\mu_j,\mu)=0
  \quad\Longrightarrow\quad \lim_{j\to\infty}b(t,x,\mu_j)=b(t,x,\mu).
\end{equation}
The same exceptional set $D$ applies to the growth and continuity conditions.
The approximating laws $\mu_j$ may be singular.

For weak uniqueness and stability, we further require Lipschitz dependence on the law.

\smallskip
\noindent\assumptionlabel{U} For each $T>0$, there exist $K_2\geqslant0$, a
nonnegative Borel function $H$ satisfying \eqref{eq:sub}, and a Borel set
$D_U\subset[0,T]\times\R^d$ with $\mathcal L^{d+1}(D_U)=0$ such that, for
$(t,x)\in([0,T]\times\R^d)\setminus D_U$,
\begin{equation}\label{eq:law}
  |b(t,x,\mu)-b(t,x,\eta)|\leqslant
  (K_2+H(t,x))\mathbb W_1(\mu,\eta)
  \quad\text{for all }\mu,\eta\in\Pc_\theta.
\end{equation}

\smallskip
Write $P_tf(x):=\E f(x+L_t)$ for the semigroup of $L$. For a bounded twice
continuously differentiable function $f$ with bounded first and second derivatives,
the infinitesimal generator of $L$ is given by
\begin{equation*}
  \A f(x)=b_L\cdot\nabla f(x)+\tfrac12\operatorname{tr}(Q\nabla^2 f(x))
  +\int_{\R^d\setminus\{0\}}
  \big(f(x+z)-f(x)-\ind_{\{|z|\leqslant1\}}z\cdot\nabla f(x)\big)\nu(\dd z).
\end{equation*}
By \eqref{eq:moment} and the moment criterion of
Berger et al. \cite[Theorem 2.1]{BergerKuehnSchilling2022} with $g(x)=(1+|x|)^\theta$, we have
$\E\sup_{0\leqslant r\leqslant T}|L_r|^\theta<\infty$ for every $T>0$.

We use $|\cdot|$ for the Euclidean norm. For a Lebesgue-measurable set
$A\subset\R^k$, we write $|A|:=\mathcal L^k(A)$, where $\mathcal L^k$ is
$k$-dimensional Lebesgue measure. In particular, $|I|$ is the length of a time
interval $I$. For any set $A\subseteq\R^k$, write $A^c:=\R^k\setminus A$ for its
complement and $\overline A$ for its closure in $\R^k$. For $R>0$, set
\begin{equation*}
  B_R:=\{x\in\R^d:|x|<R\},
\end{equation*}
and denote the unit sphere by $\mathbb S^{d-1}:=\{x\in\R^d:|x|=1\}$. We denote the
$d\times d$ identity matrix by $I_d$. For a Borel set $A$, write
$\delta_x(A)=\ind_A(x)$, where $\ind_A(x)=1$ for $x\in A$ and $\ind_A(x)=0$
otherwise. For real $a,b$, write
\begin{equation*}
  a_+:=\max\{a,0\},\quad a\wedge b:=\min\{a,b\},
  \qquad a\vee b:=\max\{a,b\}.
\end{equation*}
We use $(f*\eta)(x):=\int f(x-y)\,\eta(\dd y)$ for convolution with a measure, and
identify a convolution kernel $g$ with $g(y)\dd y$. For a space-time function $g$,
we write $(\phi*_{x}g)(r,x):=\int_{\R^d}\phi(x-y)g(r,y)\dd y$ for convolution in
space. For a spatial function $f$, write
\begin{equation*}
  \|f\|_p:=\left(\int_{\R^d}|f(x)|^p\dd x\right)^{1/p},\qquad\forall p\in[1,\infty),
\end{equation*}
and define the essential supremum norm by $\|f\|_\infty:=\operatorname*{ess\,sup}_{x\in\R^d}|f(x)|$.
For a Lipschitz function $f$, set
\begin{equation*}
  \Lip(f):=\sup_{x,y\in\R^d,\ x\ne y}\frac{|f(x)-f(y)|}{|x-y|}.
\end{equation*}
For a time interval $I$ and a measurable function $g$ on $I\times\R^d$,
define the mixed norm
\begin{equation*}
  \norm{g}_{q,p;I}:=\Big(\int_I\norm{g(r,\cdot)}_p^q\dd r\Big)^{1/q},
\end{equation*}
and set
\begin{equation*}
  L^q(I;L^p(\R^d)):=\{g:\norm{g}_{q,p;I}<\infty\}.
\end{equation*}
For an integer $k\geqslant0$, let
\begin{equation*}
  W^{k,p}:=\{f\in L^p(\R^d):\partial^\gamma f\in L^p(\R^d)
    \text{ for }|\gamma|\leqslant k\},
\end{equation*}
where the derivatives are weak and $|\gamma|=\gamma_1+\cdots+\gamma_d$ for a
multi-index $\gamma$. For integers $m,n\geqslant1$ and $k\geqslant0$, define
\begin{equation*}
  \mathbf{C}^k(\R^m;\R^n):=
  \{f:\R^m\to\R^n:\partial^\gamma f\text{ is continuous for all }|\gamma|\leqslant k\},
\end{equation*}
where the derivatives are classical and $\partial^0f=f$. We write
$\mathbf{C}^k(\R^m):=\mathbf{C}^k(\R^m;\R)$ and omit the domain and range when clear.
On the same domain and range, $\mathbf{C}^\infty:=\bigcap_{k\geqslant0}\mathbf{C}^k$.
For $f\in\mathbf{C}^k$ on $\R^d$, set
\begin{equation*}
  \|f\|_{\mathbf{C}_b^k}:=\sum_{\ell=0}^k\sup_{x\in\R^d}|\nabla^\ell f(x)|,
\end{equation*}
where $\nabla^0 f(x)=f(x)$. We write
$\mathbf{C}_b^k:=\{f\in \mathbf{C}^k:\|f\|_{\mathbf{C}_b^k}<\infty\}$ and
$\mathbf{C}_b^\infty:=\bigcap_{k\geqslant0}\mathbf{C}_b^k$. For $k\in\{0,\infty\}$,
set $\mathbf{C}_c^k:=\{f\in\mathbf{C}^k:\operatorname{supp}f\text{ is compact}\}$ and
write $\mathbf{C}_c:=\mathbf{C}_c^0$. We write $\Prob,\E$ for probability and
expectation and $\stackrel d=$ for equality in law.

\subsection{Main results}
We define weak solutions and state the results on existence, marginal regularity,
uniqueness in law and stability with respect to the initial law.

\begin{definition}\label{def:weak-solution}
A weak solution on $[0,\infty)$ of DDSDE \eqref{eq:sde} with initial law
$\lambda\in\Pc_\theta$ consists of a filtered probability space
$(\Omega,\F,(\F_t)_{t\geqslant0},\Prob)$ and adapted $\R^d$-valued c\`adl\`ag
processes $X,L$. $L$ is a L\'evy process with the triplet
$(b_L,Q,\nu)$ specified in Section \ref{subsec:notation}. We also require that
\begin{equation*}
  (L_{s+u}-L_s)_{u\geqslant0}\quad\text{is independent of}\quad\F_s,
  \qquad\forall s\geqslant0.
\end{equation*}
Writing $\mu_t:=\Law(X_t)$, we require $\mu_0=\lambda$, $\mu_t\in\Pc_\theta$ for
all $t\geqslant0$, and $\int_0^T|b(r,X_r,\mu_r)|\dd r<\infty$ a.s.\ for each
$T>0$. Almost surely, for all $t\geqslant0$, DDSDE \eqref{eq:sde} holds.
\end{definition}

By the bounded convergence theorem, the right continuity of $X$ gives right
continuity of $r\mapsto\mu_r$ for the weak topology. Joint measurability of $X$
makes $r\mapsto\E|X_r|^\theta$ Borel. By \eqref{eq:wasserstein-convergence}, the weak
topology and the moment map $\mu\mapsto\mu(|\cdot|^\theta)$ generate the
$\mathbb W_\theta$ topology, so $r\mapsto\mu_r$ is Borel for $\mathbb W_\theta$.
Since $X$ is adapted and c\`adl\`ag, it is progressively measurable. The Borel
measurability of $b$ and $r\mapsto\mu_r$ then gives progressive measurability of
$b(r,X_r,\mu_r)$.

Write $D(I;\R^d):=\{f:I\to\R^d:f\text{ is c\`adl\`ag}\}$ with the Skorokhod $J_1$
topology. Weak uniqueness means uniqueness of the law of $X$ on
$D([0,\infty);\R^d)$.

\begin{theorem}\label{th:exist}
Assume \assumptionlabel{N} and \assumptionlabel{E} in the subcritical case of
\eqref{eq:sub}. For each $\lambda\in\Pc_\theta$ there exists a global weak solution of
DDSDE \eqref{eq:sde} as in Definition \ref{def:weak-solution} with
$\Law(X_0)=\lambda$. Its marginal laws $\mu_t$ satisfy
\begin{equation*}
  \lim_{s\to t}\mathbb{W}_\theta(\mu_s,\mu_t)=0,\qquad\forall t\geqslant0,
\end{equation*}
and
\begin{equation*}
  \mu_t\in\Pc_\theta^{ac},\qquad\forall t>0.
\end{equation*}
\end{theorem}

\begin{theorem}\label{th:unique}
Assume \assumptionlabel{N}, \assumptionlabel{E} and \assumptionlabel{U} in the
subcritical case of \eqref{eq:sub}. Let $X,\tilde X$ be weak solutions of
DDSDE \eqref{eq:sde} as in Definition \ref{def:weak-solution}, with initial laws
$\lambda,\tilde\lambda\in\Pc_\theta$ and
marginal laws $\mu_t,\tilde\mu_t$, respectively.

\smallskip
\noindent\textup{(i)} For each $T>0$, there exists a constant $C_T$, depending only
on $T,d,\alpha,p,q,M_T,K_1,K_2$ and the mixed norms of $G,H$ on $[0,T]$, such that
\begin{equation}\label{eq:main}
  \sup_{0\leqslant t\leqslant T}\mathbb{W}_1(\mu_t,\tilde\mu_t)\leqslant C_T
    \mathbb{W}_1(\lambda,\tilde\lambda).
\end{equation}

\noindent\textup{(ii)} If $\lambda=\tilde\lambda$, then
\begin{equation*}
  \Law(X)=\Law(\tilde X)\quad\text{on }D([0,\infty);\R^d).
\end{equation*}
Thus, for every $\lambda\in\Pc_\theta$, the weak
solution of DDSDE \eqref{eq:sde} is unique in law.
\end{theorem}

\begin{remark}\label{rem:singular-law}
Assumption \assumptionlabel{E} allows the drift to be discontinuous in the law variable
at a singular law. For example, let $A=\{y\in\R^d:y_1>0\}$ and set
$b(t,x,\mu)=v\mu(A)$ for a nonzero
$v\in\R^d$. Since $A$ is open, $\mu\mapsto\mu(A)$ is Borel.
Suppose $\mathbb W_\theta(\mu_j,\mu)\to0$ and $\mu\in\Pc_\theta^{ac}$.
By \eqref{eq:wasserstein-convergence}, $\mu_j$ converges weakly to $\mu$.
Since $\mu(\partial A)=0$, the Portmanteau theorem gives $\mu_j(A)\to\mu(A)$,
which proves \eqref{eq:drift-continuity}.
The bound \eqref{eq:drift-growth} holds with $K_1=|v|$ and $G=0$.

Take a random vector $Z$ with a smooth density supported in $B_{1/2}$.
For $\varepsilon>0$, let $\mu_\varepsilon'=\Law(\varepsilon(Z+e_1))$ and
$\mu_\varepsilon''=\Law(\varepsilon(Z-e_1))$, where $e_1$ is the first coordinate
vector. The bound $|Z\pm e_1|\leqslant 3/2$ gives
\begin{equation*}
  \max\{\mathbb W_\theta(\mu_\varepsilon',\delta_0),
        \mathbb W_\theta(\mu_\varepsilon'',\delta_0)\}\leqslant 3\varepsilon/2 .
\end{equation*}
The first law is supported in $A$ and the second in $A^c$. Hence
\begin{equation*}
  \lim_{\varepsilon\downarrow0}b(t,x,\mu_\varepsilon')=v,\qquad
  \lim_{\varepsilon\downarrow0}b(t,x,\mu_\varepsilon'')=0 .
\end{equation*}
Thus $b(t,x,\cdot)$ is discontinuous at $\delta_0$ and
\eqref{eq:law} fails.
\end{remark}

\smallskip
\noindent\textbf{The critical case.} For $p,q$ satisfying \eqref{eq:critical},
Theorem \ref{th:critical}\textup{(i)} gives global weak existence under \assumptionlabel{N}
and \assumptionlabel{E}. For every weak solution, the marginal flow is continuous in
$\mathbb W_\theta$, and the marginal density at each $t>0$ satisfies
\eqref{eq:critical-density}. Under \assumptionlabel{U}, Theorem \ref{th:critical}\textup{(ii)}
gives weak uniqueness and the stability estimate \eqref{eq:main}.

For a subcritical pair $p,q$, set $q_c=\alpha/(\alpha-1-d/p)<q$.
For an interval $J\subset[0,T]$, take the Lorentz time exponent $q_c$ and
the Lebesgue time exponent $q$ in \eqref{eq:mixed-lorentz-holder} to obtain
\begin{equation*}
  \norm{G(r,x)}_{L^{q_c,1}(J;L^p(\R^d))}
  \leqslant C_{q_c,q}|J|^{1/q_c-1/q}\norm{G(r,x)}_{q,p;J}.
\end{equation*}
Applying Theorem \ref{th:critical}\textup{(i)} with $(p,q_c)$ gives the density bound
\eqref{eq:critical-density} in the subcritical case. The direct subcritical proof
gives the time exponent $a=1-1/q-d/(\alpha p)$ in \eqref{eq:occ} and the
$L^1(\R^d)$ Duhamel formula \eqref{eq:density-duhamel}.

\subsection{Related work and contributions}
For SDEs with prescribed drift and additive Brownian noise, Krylov and
R\"ockner \cite{KRYLOV05PTRF} proved existence and uniqueness of strong solutions
up to explosion under local mixed-norm bounds with $p\geqslant2$, $q>2$,
and $d/p+2/q<1$. Jin \cite[Theorem 1.1]{JIN2018} proved weak well-posedness for non-degenerate
$\alpha$-stable noise ($d\geqslant2$, $1<\alpha<2$). On each $[0,T]$, the drift is a bounded term
plus a term in $L^q([0,T];L^p(\R^d))$ with $d/p+\alpha/q<\alpha-1$.
Fitoussi et al. \cite{FitoussiJourdainMenozzi2025} treat the same subcritical exponents
with symmetric stable noise whose spectral density is bounded above and below by
positive constants. They obtain weak well-posedness, transition density estimates,
and a density error bound for a randomized Euler scheme. Theorems \ref{th:exist} and \ref{th:unique}
impose the subcritical condition on $G$ in the uniform drift bound \eqref{eq:drift-growth}. The density gradient and moment conditions
in \assumptionlabel{N} apply, for example, to the cylindrical and tempered stable
processes in Example \ref{ex:stable}.

Spatial regularity gives other routes to pathwise results for prescribed drifts.
Zhang \cite[Theorem 1.1]{zhangStochasticDifferentialEquations2013} proves strong
well-posedness up to explosion for symmetric non-degenerate $\alpha$-stable noise,
$1<\alpha<2$, and locally bounded time-dependent drifts with spatial
$W^{\beta,p}_{\mathrm{loc}}$ bounds uniform on finite time intervals, where
$\beta\in(1-\alpha/2,1)$ and $p>2d/\alpha$. For time-independent drifts that are H\"older continuous
in space, Butkovsky et al. \cite[Theorem 2.1]{ButkovskyDareiotisGerencser2025}
prove strong well-posedness and Picard convergence under their noise assumptions
when $1<\alpha\leqslant2$ and the spatial H\"older exponent exceeds $1-\alpha/2$.
Their semigroup gradient bound has the same time factor $t^{-1/\alpha}$
as \eqref{eq:noise}. Here the density gradient bound is used to derive Krylov-type
estimates for spatially measurable drifts.

At the critical Brownian scaling $d/p+2/q=1$, Nam \cite[Theorem 2.1]{Nam}
proves strong well-posedness for a prescribed drift in
$L^{q,1}([0,T];L^p(\R^d))$. In dimension $d\geqslant3$, R\"ockner and
Zhao \cite[Theorem 1.1]{RZcrit} prove weak existence and uniqueness in a Krylov class,
in particular for $b\in L^q([0,T];L^p(\R^d))$ with $d<p<\infty$, $q<\infty$,
and $d/p+2/q=1$. Their subsequent work \cite[Theorem 1.1]{RZcritStrong} proves
strong existence and pathwise uniqueness in the Krylov class and also treats
$b\in C([0,T];L^d(\R^d))$. For prescribed drifts
under symmetric isotropic stable noise, Kinzebulatov and Yue
\cite[Theorem 1]{KY} establish weak existence and uniqueness in a specified class
under a critical Morrey smallness condition on the singular part of the drift.
In our critical case, the time Lorentz norm in \eqref{eq:sub} controls
the kernel $(w-r)^{-1+1/q}$ for $r<w$ in the backward gradient estimate.
For isotropic stable noise with $1<\alpha<2$, Remark \ref{rem:endpoint} shows that
the ordinary critical mixed Lebesgue norm cannot control the gradient of the
backward solution uniformly in the source term.

For Brownian McKean--Vlasov equations, R\"ockner and
Zhang \cite[Theorem 3.6]{RocknerandZhang2021Bernoulli} use compactness for weak
existence. Their strong well-posedness result \cite[Theorem 4.2]{RocknerandZhang2021Bernoulli}
uses a bound on the drift difference in a uniformly local spatial $L^p(\R^d)$
norm in terms of the Wasserstein distance.
Zhao \cite[Theorem 3.2]{ZHAO2025PA} proves weak existence under continuity in a weighted
total variation distance. Huang and Wang
\cite[Theorem 1.1]{HuangWang2022Noise} prove strong well-posedness and Wasserstein
stability under local mixed-norm bounds and a law-Lipschitz condition, with
distribution-dependent diffusion coefficients allowed. For constant non-degenerate
diffusion and $p,q>2$ with $d/p+2/q<1$, \eqref{eq:drift-growth} and \eqref{eq:law}
give their drift conditions on $\Pc_\theta$ after setting $b=0$ on $D\cup D_U$
and using $\mathbb W_1\leqslant\mathbb W_\theta$.

For distribution-dependent SDEs with jumps, Jourdain et al. \cite{JMW} treat
law-dependent noise coefficients. Deng and Huang \cite[Sections 2 and 3]{DENGandHUANG2023ARXIV}
use two fixed points. With the law in the drift fixed, the first determines the law in
the stable noise coefficient. The second determines the law in the drift. For spatially
H\"older drifts, Frikha et al. \cite{FKM} allow a law-dependent jump coefficient,
and Huang and Yang \cite{HUANGandYANG2021} treat additive stable noise.

El Jeddaoui \cite[Theorem 1.1]{ElJeddaoui2026} proves strong well-posedness for
arbitrary initial laws with additive isotropic stable jumps and coefficients Lipschitz in
space and in the Wasserstein distance with cost $|x-y|\wedge1$.
For a drift $b(t,x,\rho_t(x))$, Wu and Hao \cite[Theorem 1.2]{WUandHAO2023SPA}
prove weak existence using continuity in the density argument and local uniform
convergence of a subsequence of Euler densities at positive times.

For convolution drifts $b(t,x,\mu)=(K(t,\cdot)*\mu)(x)$, Chaudru de Raynal
et al. \cite{CJM} use Besov estimates for the marginal density to treat distributional
kernels. Their subsequent work \cite{CJMc} shows how Besov regularity of the initial
law allows more singular kernels.
For isotropic stable noise, Hao \cite{Hao2025Unified} proves strong well-posedness
for $K\in L^\infty([0,T];B^\beta_{\infty,\infty}(\R^d))$ when $\beta>1-\alpha$.
R\"ockner et al. \cite[Theorem 1.6]{RZZ} consider Brownian McKean--Vlasov equations
in dimension $d\geqslant2$ with a divergence-free kernel
$K\in L^\infty([0,T];L^{d,\infty}(\R^d))$. They obtain weak existence for arbitrary initial laws and weak uniqueness in a
Krylov class when the total atomic mass of the initial law is sufficiently small.
The Lorentz condition there is on the spatial integrability of the convolution
kernel. In the critical case of \eqref{eq:sub}, we take the time Lorentz norm of
$\|G(t,\cdot)\|_p$ and, under \assumptionlabel{U}, of $\|H(t,\cdot)\|_p$.

To identify the drift in the weak-existence proof for \eqref{eq:sde}, we use its
continuity at the limit of the grid laws. In a common-noise setting, Crowell \cite[Assumption 1.7]{Crowell}
assumes that convergence of densities in $L^1(\R^d)$ implies convergence of the
drifts in $L^1_{\mathrm{loc}}(\R^d)$ at each fixed time. By \eqref{eq:grid}, our grid laws
converge in $\mathbb W_\theta$ at each fixed time $r$. For a.e.\ $r>0$, the limiting
law is absolutely continuous, so \eqref{eq:drift-continuity} gives convergence of the drifts
for a.e.\ $x$, including when the approximating laws are singular.
Under \assumptionlabel{N} and \assumptionlabel{E},
Theorems \ref{th:exist} and \ref{th:critical} give global weak existence from any
initial law in $\Pc_\theta$, including singular initial laws. At criticality,
every weak solution satisfies the positive-time density bound \eqref{eq:critical-density}.

Comparison after freezing the law is used in several proofs of uniqueness.
Huang et al. \cite[Theorem 1.1 and proof of Theorem 1.3]{HuangRenWang2025Distance}
compare diffusions with different coefficients. The comparison yields a
contraction for the map from a prescribed law flow to the marginals of the
frozen equation.
For singular interactions, they use time-weighted distances on law flows.
In \cite{HuangRenWang2026Entropy}, Girsanov's theorem gives contraction
(Proposition 3.5) for a distance dual to local Lebesgue norms of test functions.
The stability estimate uses the Duhamel formula (5.33) for frozen semigroups.
In \cite[Proposition 4.3]{HuangRenWang2026Local}, the distance uses local
negative Sobolev norms of test functions.
Hao et al. \cite[Theorem 4.1 and Section 4.2]{HaoRenWu2024Cylindrical}
compare the marginals for prescribed spatially H\"older drifts in a dual
H\"older norm and use the estimate to prove uniqueness for McKean--Vlasov equations
with cylindrical stable noise of index below one. In \eqref{eq:sde}, condition \assumptionlabel{U} bounds the drift
difference by $(K_2+H(r,x))\mathbb W_1(\mu,\eta)$. We use the backward gradient
and Krylov-type estimates to control the $\mathbb W_1$ distance between the
marginals on short intervals. Theorems \ref{th:unique} and \ref{th:critical}
give the stability estimate \eqref{eq:main} and, for equal initial laws,
uniqueness in law on path space.

\subsection{Proof outline for the main results}
We regularize the drift in space and freeze the law at the preceding grid point.
Krylov-type estimates give tightness by bounding moments of increments of the drift
integrals. We also use them to identify the limiting drift. To apply \eqref{eq:drift-continuity}, we use
absolute continuity of $\mu_r$ for a.e.\ $r$ in the subcritical case.
At criticality, we obtain a density bound for every $r>0$ before identifying the
limiting drift. Uniqueness for the equation with the marginal flow held fixed
transfers that bound to every weak solution.

For stability, we apply It\^o's formula to the same solution of the backward equation
evaluated along each process. The gradient and Krylov-type estimates bound the contribution of
$b(r,x,\mu_r)-b(r,x,\tilde\mu_r)$ by the supremum of
$\mathbb W_1(\mu_r,\tilde\mu_r)$ on a short interval. Iteration gives
\eqref{eq:main}. With equal initial laws, the marginals coincide, and we compare the
finite-dimensional laws by induction on the observation times.

\section{Weak existence}\label{sec:existence}
We prove weak existence in the subcritical case using Krylov-type estimates. A Duhamel
formula then gives the marginal density of any weak solution at each positive time.

\subsection{Semigroup and Krylov-type estimates}
We first estimate $P_tf$ and $\nabla P_tf$, then use the solution of the
inhomogeneous Kolmogorov backward equation \eqref{eq:krylov-backward} to prove the
stopped Krylov-type bound \eqref{eq:stop}. In the subcritical case of \eqref{eq:sub},
set $a:=1-1/q-d/(\alpha p)$. Since $a>1/\alpha$, the factor $h^{a-1/\alpha}$
in \eqref{eq:stop} tends to zero as $h=t-s\downarrow0$. Put
$p'=p/(p-1)$ and $q'=q/(q-1)$, and write
\begin{equation*}
  P_tf(x)=\int_{\R^d}p_t(z)f(x+z)\dd z=(p_t(-\cdot)*f)(x).
\end{equation*}

\begin{lemma}\label{lem:heat}
Assume the density gradient bound \eqref{eq:noise} and let $1<p<\infty$.
There is $C=C(d,p,\alpha,M_T)$ such that for all $f\in L^p(\R^d)$
and $0<t\leqslant T$,
\begin{gather}
  \norm{(P_t f)(\cdot)}_\infty\leqslant C t^{-d/(\alpha p)}\norm{f(\cdot)}_p,\notag\\
  \shortintertext{and}
  \norm{(\nabla P_t f)(\cdot)}_\infty
    \leqslant C t^{-(1+d/p)/\alpha}\norm{f(\cdot)}_p.\label{eq:heat}
\end{gather}
For bounded Borel $f$ and $0<t\leqslant T$,
\begin{equation*}
  \|(\nabla P_tf)(\cdot)\|_\infty\leqslant M_T t^{-1/\alpha}\|f(\cdot)\|_\infty,
\end{equation*}
where $M_T$ is the constant in \eqref{eq:noise}.
For Lipschitz $g$, we have $\Lip(P_tg)\leqslant\Lip(g)$
if $g$ is bounded or $\E|L_t|<\infty$.
\end{lemma}
\begin{proof}
By the semigroup property, $p_t(x)=(p_{t/d}^{*d})(x)$.
Taking one weak derivative on each of $m$ different factors, we obtain, for
$1\leqslant m\leqslant d$ and $i_1,\ldots,i_m\in\{1,\ldots,d\}$,
\begin{equation*}
  \partial_{i_1}\cdots\partial_{i_m}p_t(x)
    =\big[(\partial_{i_1}p_{t/d})*\cdots*(\partial_{i_m}p_{t/d})*p_{t/d}^{*(d-m)}\big](x),
\end{equation*}
where $p_{t/d}^{*0}=\delta_0$. Young's inequality and \eqref{eq:noise}
at time $t/d$ give
\begin{equation*}
  \|\partial_{i_1}\cdots\partial_{i_m}p_t(\cdot)\|_1
  \leqslant\|\nabla p_{t/d}(\cdot)\|_1^m\|p_{t/d}(\cdot)\|_1^{d-m}
  \leqslant Ct^{-m/\alpha},\qquad 1\leqslant m\leqslant d .
\end{equation*}
Since $p_t$ and all its weak derivatives through order $d$ are in $L^1(\R^d)$, we
have $p_t\in W^{d,1}$. Successive integration yields, for
$u\in \mathbf{C}_c^\infty(\R^d)$,
\begin{equation}\label{eq:mixed-derivative-bound}
  \|u(\cdot)\|_\infty=\sup_{x\in\R^d}
  \left|\int_{-\infty}^{x_1}\!\cdots\!\int_{-\infty}^{x_d}
    \partial_1\cdots\partial_d u(y)\dd y_d\cdots\dd y_1\right|
  \leqslant\|\partial_1\cdots\partial_d u(\cdot)\|_1 .
\end{equation}
Applying \eqref{eq:mixed-derivative-bound} to $\mathbf{C}_c^\infty$ approximations of
$p_t$ converging in $W^{d,1}$ and a.e. gives
\begin{equation*}
  \|p_t(\cdot)\|_\infty\leqslant\|\partial_1\cdots\partial_d p_t(\cdot)\|_1
  \leqslant Ct^{-d/\alpha}.
\end{equation*}
Since $p_t$ is a probability density, $\int_{\R^d}p_t(x)\dd x=1$. Using
$(p'-1)/p'=1/p$, we obtain
\begin{equation*}
  \|p_t(\cdot)\|_{p'}
  =\left(\int_{\R^d}p_t(x)^{p'-1}p_t(x)\dd x\right)^{1/p'}
  \leqslant\|p_t(\cdot)\|_\infty^{1/p}\!
  \left(\int_{\R^d}p_t(x)\dd x\right)^{1/p'}
  \leqslant Ct^{-d/(\alpha p)}.
\end{equation*}
Using $p_t=p_{t/2}*p_{t/2}$, we apply Young's inequality and \eqref{eq:noise}
at time $t/2$ to obtain
\begin{equation}\label{eq:density-gradient-lp}
  \|\nabla p_t(\cdot)\|_{p'}\leqslant\|\nabla p_{t/2}(\cdot)\|_1\|p_{t/2}(\cdot)\|_{p'}
  \leqslant C t^{-(1+d/p)/\alpha}.
\end{equation}
For $f\in L^p(\R^d)$, take $L^\infty(\R^d)$ norms in the convolutions with $p_t(-\cdot)$ and
its weak gradient. Young's inequality gives
\begin{equation*}
  \|(P_tf)(\cdot)\|_\infty\leqslant\|p_t(\cdot)\|_{p'}\|f(\cdot)\|_p
  \leqslant Ct^{-d/(\alpha p)}\|f(\cdot)\|_p.
\end{equation*}
For the gradient, Young's inequality and \eqref{eq:density-gradient-lp} give
\begin{equation*}
  \|(\nabla P_tf)(\cdot)\|_\infty\leqslant\|\nabla p_t(\cdot)\|_{p'}\|f(\cdot)\|_p
  \leqslant Ct^{-(1+d/p)/\alpha}\|f(\cdot)\|_p .
\end{equation*}
For $f\in L^\infty(\R^d)$, Young's inequality and the density gradient
bound \eqref{eq:noise} give
\begin{equation*}
  \|(\nabla P_tf)(\cdot)\|_\infty\leqslant\|\nabla p_t(\cdot)\|_1\|f(\cdot)\|_\infty
  \leqslant M_Tt^{-1/\alpha}\|f(\cdot)\|_\infty .
\end{equation*}
If $g$ is Lipschitz and $\E|L_t|<\infty$, then
\begin{equation*}
  \E|g(x+L_t)|
  \leqslant |g(0)|+\Lip(g)(|x|+\E|L_t|)<\infty .
\end{equation*}
If $g$ is bounded, $\E|g(x+L_t)|\leqslant\|g\|_\infty$. In both cases, we have
\begin{equation*}
  |P_tg(x)-P_tg(y)|\leqslant\E|g(x+L_t)-g(y+L_t)|\leqslant\Lip(g)|x-y| .
\end{equation*}
The proof is complete.
\end{proof}

Let $L$ be adapted to $(\F_u)_{u\geqslant0}$. For each deterministic
$u\geqslant0$, assume that $(L_r-L_u)_{r\geqslant u}$ is independent of $\F_u$.
\par\pagebreak[2]

Fix deterministic times $0\leqslant s<t$. Let $v=(v_r)_{s\leqslant r\leqslant t}$
be a progressively measurable $\R^d$-valued drift with $\int_s^t|v_r|\dd r<\infty$
almost surely. Let $X$ be adapted and satisfy, almost surely for all $u\in[s,t]$,
\begin{equation}\label{eq:add}
  X_u=X_s+\int_s^u v_r\dd r+L_u-L_s.
\end{equation}
We use the adapted c\`adl\`ag version of $X$ given by \eqref{eq:add}.
Write $\E_s[\cdot]:=\E[\,\cdot\mid\F_s]$.

\begin{lemma}\label{lem:occ}
In the subcritical case of \eqref{eq:sub}, assume \assumptionlabel{N}. Let $X$ be
given by \eqref{eq:add}, and take $I=[s,t]\subset[0,T]$ with $0<h=t-s\leqslant1$.
Let $f$ be a nonnegative Borel function in $L^q(I;L^p(\R^d))$.

\smallskip
\noindent\textup{(i)} There is $C=C(d,p,q,\alpha,M_T)$ such that for any stopping time
$s\leqslant\tau\leqslant t$ with $\int_s^\tau |v_r|\dd r\leqslant m$ almost surely for
some constant $m<\infty$,
\begin{equation}\label{eq:stop}
  \E_s\int_s^\tau f(r,X_r)\dd r
  \leqslant C\norm{f(r,x)}_{q,p;I}
  \left(h^a+h^{a-1/\alpha}\E_s\int_s^\tau |v_r|\dd r\right).
\end{equation}
In particular, for every Borel $D\subset I\times\R^d$ with $\mathcal L^{d+1}(D)=0$,
\begin{equation*}
  \E\int_s^t\ind_D(r,X_r)\dd r=0 .
\end{equation*}

\noindent\textup{(ii)} Suppose further that, for some $K,M\geqslant0$ and a
nonnegative Borel function $G$,
\begin{gather}
  |v_r|\leqslant K+G(r,X_r)\quad\mathrm{d}r\mathrm{d}\Prob\text{-a.e.},
  \label{eq:drift-path-pointwise}\\
  \shortintertext{and $G$ satisfies}
  \|G(r,x)\|_{q,p;[0,T]}\leqslant M .\label{eq:drift-path}
\end{gather}
Then there exist $h_0\in(0,1]$ and $C_0>0$, depending only on
$K,M,T,d,p,q,\alpha,M_T$, such that for $h\leqslant h_0$,
\begin{equation}\label{eq:occ}
  \E_s\int_s^t f(r,X_r)\dd r
  \leqslant C_0 h^a\norm{f(r,x)}_{q,p;I},
\end{equation}
and the corresponding drift moment bound is
\begin{equation}\label{eq:mom}
  \E_s\left[\left(\int_s^t |v_r|\dd r\right)^j\right]
  \leqslant j!(C_0h^a)^j,\qquad j=1,2,\ldots .
\end{equation}
The conditional bounds \eqref{eq:stop},
\eqref{eq:occ} and \eqref{eq:mom} hold almost surely.
\end{lemma}
\begin{proof}
\textup{(i)} For $f\in \mathbf{C}_c^\infty(\R\times\R^d)$, consider the inhomogeneous
Kolmogorov backward equation
\begin{gather}
  \partial_r u(r,x)+(\A u(r,\cdot))(x)=-f(r,x),
  \qquad s\leqslant r<t,\quad x\in\R^d,\label{eq:krylov-backward}\\
  \shortintertext{with terminal value $u(t,x)=0$. Define $u$ by}
  u(r,x)=\int_r^t \bigl(P_{w-r}f(w,\cdot)\bigr)(x)\dd w,\qquad s\leqslant r
    \leqslant t.\notag
\end{gather}
Since $f$ has bounded spatial derivatives, differentiating under the expectation gives
\begin{equation*}
  \nabla_x^\ell\bigl(P_{w-r}f(w,\cdot)\bigr)(x)
  =\E\bigl[\nabla_x^\ell f(w,x+L_{w-r})\bigr],\qquad \ell=1,2.
\end{equation*}
Integrating in $w$ gives bounded first and second spatial derivatives of $u$.
For $r<w$, differentiating the semigroup in $r$ gives
$\partial_r\bigl(P_{w-r}f(w,\cdot)\bigr)=-P_{w-r}\A f(w,\cdot)$.
Since $\A f(w,\cdot)$ is bounded uniformly in $w$,
Leibniz's rule gives
\begin{equation*}
  \partial_r u(r,x)
  =-f(r,x)-\int_r^t\big(P_{w-r}\A f(w,\cdot)\big)(x)\dd w.
\end{equation*}
The generator $\A$ commutes with spatial translations, and
\begin{equation*}
  \sup_{y\in\R^d}
  \bigl|f(w,y+z)-f(w,y)-\ind_{\{|z|\leqslant1\}}z\cdot\nabla f(w,y)\bigr|
  \leqslant C|z|^2\ind_{\{|z|\leqslant1\}}+2\|f(w,\cdot)\|_\infty\ind_{\{|z|>1\}}.
\end{equation*}
Fubini's theorem gives $\A P_{w-r}f(w,\cdot)=P_{w-r}\A f(w,\cdot)$.

Integrating in $w$ gives
\begin{equation*}
  (\A u(r,\cdot))(x)
  =\int_r^t\bigl(\A P_{w-r}f(w,\cdot)\bigr)(x)\dd w
  =\int_r^t\bigl(P_{w-r}\A f(w,\cdot)\bigr)(x)\dd w.
\end{equation*}
Thus $u$ satisfies \eqref{eq:krylov-backward}.

In the subcritical case, \eqref{eq:sub} gives $q'(1+d/p)<\alpha$.
Using the bound on $P_tf$ in Lemma \ref{lem:heat} and the gradient bound
\eqref{eq:heat}, H\"older's inequality gives, for $\ell=0,1$ and $s\leqslant r<t$,
\begin{align*}
  \|\nabla^\ell u(r,\cdot)\|_\infty
  &\leqslant C\int_r^t (w-r)^{-(\ell+d/p)/\alpha}\|f(w,\cdot)\|_p\dd w\\
  &\leqslant C\left(\int_r^t (w-r)^{-q'(\ell+d/p)/\alpha}\dd w\right)^{1/q'}
    \|f(r,x)\|_{q,p;I}\\
  &=C\bigl(1-q'(\ell+d/p)/\alpha\bigr)^{-1/q'}
    (t-r)^{a-\ell/\alpha}\|f(r,x)\|_{q,p;I}
  \leqslant C h^{a-\ell/\alpha}\|f(r,x)\|_{q,p;I}.
\end{align*}

Apply It\^o's formula on $[s,\tau]$ with $L^{\mathrm c}$ and $\mathcal N$ from
\eqref{eq:levy-ito}. Since $X_r=X_{r-}$ for Lebesgue-a.e.~$r$, we obtain
\begin{align*}
  u(\tau,X_\tau)-u(s,X_s)
  &=\int_s^\tau\bigl[\partial_r u(r,X_r)+(\A u(r,\cdot))(X_r)
    +v_r\cdot\nabla u(r,X_r)\bigr]\dd r\\
  &\quad+\int_s^\tau\nabla u(r,X_{r-})\cdot\dd L_r^{\mathrm c}\\
  &\quad+\int_{(s,\tau]}\int_{\R^d\setminus\{0\}}
  \bigl[u(r,X_{r-}+z)-u(r,X_{r-})\bigr]
  \bigl[\mathcal N(\dd r,\dd z)-\mathrm{d}r\,\nu(\dd z)\bigr].
\end{align*}
The continuous stochastic integral is square integrable. Since
$\langle L^{\mathrm c}\rangle_r=rQ$, It\^o's isometry gives
\begin{align*}
  \E\left|\int_s^\tau\nabla u(r,X_{r-})\cdot\dd L_r^{\mathrm c}\right|^2
  &=\E\int_s^\tau |Q^{1/2}\nabla u(r,X_{r-})|^2\dd r\\
  &\leqslant h\,\operatorname{tr}(Q)\sup_{r\in I}\|\nabla u(r,\cdot)\|_\infty^2<\infty .
\end{align*}
For the compensated jump integral, we have
\begin{equation*}
  |u(r,X_{r-}+z)-u(r,X_{r-})|
  \leqslant \bigl(\|\nabla u(r,\cdot)\|_\infty |z|\bigr)\wedge\bigl(2\|u(r,\cdot)\|_\infty\bigr).
\end{equation*}
The increment bound and $\int_{\R^d\setminus\{0\}}(1\wedge |z|^2)\nu(\dd z)<\infty$
give square integrability of the jump integral on $I$. The optional sampling theorem
gives zero conditional mean for both integrals stopped at $\tau$. The stopped drift
term is integrable since $\int_s^\tau|v_r|\dd r\leqslant m$. Using the backward
equation \eqref{eq:krylov-backward} and taking conditional expectations, we obtain
\begin{align*}
  \left|\E_s\int_s^\tau f(r,X_r)\dd r\right|
  &=\left|u(s,X_s)-\E_s u(\tau,X_\tau)
    +\E_s\int_s^\tau v_r\cdot\nabla u(r,X_r)\dd r\right|\\
  &\leqslant |u(s,X_s)|+\E_s|u(\tau,X_\tau)|
    +\E_s\int_s^\tau|v_r|\,|\nabla u(r,X_r)|\dd r\\
  &\leqslant 2\sup_{r\in I}\|u(r,\cdot)\|_\infty
    +\sup_{r\in I}\|\nabla u(r,\cdot)\|_\infty\,\E_s\int_s^\tau|v_r|\dd r\\
  &\leqslant C\|f(r,x)\|_{q,p;I}
    \left(h^a+h^{a-1/\alpha}\E_s\int_s^\tau|v_r|\dd r\right).
\end{align*}
The constant $C$ in \eqref{eq:stop} is uniform in $\tau$ and $m$.

To extend the stopped estimate \eqref{eq:stop} from smooth test functions to Borel functions,
fix $B\in\F_s$. For each Borel set $E\subset I\times\R^d$, define
\begin{equation*}
  \gamma_B(E):=\E\left[\ind_B\cdot\left(\int_s^\tau\ind_E(r,X_r)\dd r\right)\right].
\end{equation*}
For smooth $f$, set $\gamma_B(f):=\int f\,\dd\gamma_B
=\E[\ind_B\int_s^\tau f(r,X_r)\dd r]$. The conditional bound gives
\begin{equation*}
  |\gamma_B(f)|\leqslant C\|f(r,x)\|_{q,p;I}
  \left(h^a\Prob(B)+h^{a-1/\alpha}\E\left[\ind_B\cdot
    \left(\int_s^\tau|v_r|\dd r\right)\right]\right).
\end{equation*}
By density of smooth compactly supported test functions and mixed Lebesgue duality,
there is $g_B\in L^{q'}(I;L^{p'}(\R^d))$ such that
\begin{equation*}
  \gamma_B(f)=\int_I\int_{\R^d}f(r,x)g_B(r,x)\dd x\mathrm{d}r,
  \qquad f\in \mathbf{C}_c^\infty ,
\end{equation*}
and $\|g_B\|_{q',p';I}
=\sup_{f\in\mathbf{C}_c^\infty,\,\|f\|_{q,p;I}\leqslant1}|\gamma_B(f)|$.
Equality on smooth test functions identifies $\gamma_B(\dd r,\dd x)=g_B(r,x)\dd r\mathrm{d}x$.
H\"older's inequality in the mixed norm extends the bound on $\gamma_B(f)$ to
nonnegative Borel $f\in L^q(I;L^p(\R^d))$. Applying the bound to the event in $\F_s$ where
the left side of \eqref{eq:stop} exceeds its upper bound proves \eqref{eq:stop}.

Now let $D\subset I\times\R^d$ be Borel with $\mathcal L^{d+1}(D)=0$. Define
\begin{equation*}
  \tau_m:=\inf\left\{u\in[s,t]:\int_s^u|v_r|\dd r\geqslant m\right\}\wedge t .
\end{equation*}
By continuity and finiteness of the drift integral, $\int_s^{\tau_m}|v_r|\dd r\leqslant m$
and $\tau_m\uparrow t$ almost surely. By Fubini's theorem, $\|\ind_D\|_{q,p;I}=0$.
Thus \eqref{eq:stop} and monotone convergence give
\begin{equation*}
  \E\int_s^t\ind_D(r,X_r)\dd r
  =\lim_{m\to\infty}\E\int_s^{\tau_m}\ind_D(r,X_r)\dd r=0 .
\end{equation*}

\smallskip
\noindent\textup{(ii)} Use the drift bound \eqref{eq:drift-path-pointwise} and apply
\eqref{eq:stop} to $G$ with the norm bound \eqref{eq:drift-path} to obtain
\begin{align*}
  \E_s\int_s^{\tau_m}|v_r|\dd r
  &\leqslant Kh+\E_s\int_s^{\tau_m}G(r,X_r)\dd r\\
  &\leqslant Kh+CMh^a+CMh^{a-1/\alpha}\E_s\int_s^{\tau_m}|v_r|\dd r .
\end{align*}
By \eqref{eq:sub}, $a>1/\alpha$, so choose $h_0\in(0,1]$ such that
$CMh_0^{a-1/\alpha}\leqslant1/2$. For
$h\leqslant h_0$, the stopped drift integral is bounded by $m$, so we may
isolate its conditional expectation. Since $h\leqslant h^a$,
\begin{equation*}
  \E_s\int_s^{\tau_m}|v_r|\dd r
  \leqslant \frac{Kh+CMh^a}{1-CMh^{a-1/\alpha}}
  \leqslant 2(K+CM)h^a .
\end{equation*}
Set $C_0=2(K+CM)$.
By the conditional monotone convergence theorem,
\begin{equation*}
  \E_s\int_s^t|v_r|\dd r
  =\lim_{m\to\infty}\E_s\int_s^{\tau_m}|v_r|\dd r
  \leqslant C_0h^a .
\end{equation*}
In the stopped estimate \eqref{eq:stop}, take $\tau=\tau_m$ and insert the bound
$C_0h^a$ for $\E_s\int_s^{\tau_m}|v_r|\dd r$. As $m\to\infty$, the conditional
monotone convergence theorem gives
\begin{align*}
  \E_s\int_s^t f(r,X_r)\dd r
  &\leqslant C h^a(1+C_0h^{a-1/\alpha})\|f(r,x)\|_{q,p;I}\\
  &\leqslant C(1+C_0h_0^{a-1/\alpha})h^a\|f(r,x)\|_{q,p;I}.
\end{align*}
Enlarge $C_0$ to $C_0\vee C(1+C_0h_0^{a-1/\alpha})$ and use the enlarged
constant in \eqref{eq:occ} and \eqref{eq:mom}.

The bound on $\E_s\int_s^t|v_r|\dd r$ gives \eqref{eq:mom} for $j=1$. For
$j\geqslant2$, fix $B\in\F_s$. Applying the fundamental theorem of calculus to
$r\mapsto(\int_r^t|v_w|\dd w)^j$ and then Tonelli's theorem gives
\begin{align*}
  \E\left[\ind_B\left(\int_s^t |v_r|\dd r\right)^j\right]
  &=j\int_s^t \E\left[\ind_B |v_r|
    \left(\int_r^t |v_w|\dd w\right)^{j-1}\right]\dd r\\
  &=j\int_s^t \E\left[\ind_B |v_r|\,\E_r
    \left[\left(\int_r^t |v_w|\dd w\right)^{j-1}\right]\right]\dd r\\
  &\leqslant j!(C_0h^a)^{j-1}\E\left[\ind_B\int_s^t |v_r|\dd r\right]
  \leqslant j!(C_0h^a)^j\Prob(B).
\end{align*}
Here $\ind_B|v_r|$ is $\F_r$-measurable, and the induction hypothesis applies on
$[r,t]$ since $t-r\leqslant h$. Since $B\in\F_s$ is arbitrary, this proves \eqref{eq:mom}.
\end{proof}

For a weak solution as in Definition \ref{def:weak-solution}, the drift
$v_r=b(r,X_r,\mu_r)$ is progressively measurable and pathwise integrable. Part \textup{(i)} gives
$\E\int_s^t\ind_D(r,X_r)\dd r=0$ for the exceptional set $D$ in \assumptionlabel{E}.
Hence $\ind_D(r,X_r)=0$ for $\mathrm{d}r\,\mathrm{d}\Prob$-a.e.~$(r,\omega)$,
so \eqref{eq:drift-growth} gives \eqref{eq:drift-path-pointwise} with $K=K_1$.
By \eqref{eq:sub}, \eqref{eq:drift-path} holds with $M=\|G(r,x)\|_{q,p;[0,T]}$.
The estimates \eqref{eq:occ} and \eqref{eq:mom} then apply on short intervals.

To control the frozen-law approximations in Section \ref{subsec:construction}, we derive
bounds for any process of the form \eqref{eq:add} satisfying
\eqref{eq:drift-path-pointwise} and \eqref{eq:drift-path} on $[0,T]$. Under \assumptionlabel{N} in the subcritical case, partition $[0,T]$
into $N=\lceil T/h_0\rceil$ equal intervals $I_\ell$ of length $T/N\leqslant h_0$.
Taking expectations in the Krylov-type
estimate \eqref{eq:occ} on each $I_\ell$ and summing gives
\begin{equation}\label{eq:krylov-global}
  \E\int_0^T f(r,X_r)\dd r
  \leqslant C_0\sum_{\ell=1}^N|I_\ell|^a\|f(r,x)\|_{q,p;I_\ell}
  \leqslant C_T\|f(r,x)\|_{q,p;[0,T]},\qquad f\geqslant0 .
\end{equation}
For deterministic $0\leqslant s<t\leqslant T$, divide $[s,t]$ into $N$ equal
intervals $I_\ell$ of length $(t-s)/N\leqslant h_0$. For integers $j\geqslant1$,
Jensen's inequality and \eqref{eq:mom} give
\begin{equation}\label{eq:drift-moment-interval}
\begin{aligned}
  \E\left[\left(\int_s^t|v_r|\dd r\right)^j\right]
  &\leqslant N^{j-1}\sum_{\ell=1}^N
    \E\left[\left(\int_{I_\ell}|v_r|\dd r\right)^j\right]\\
  &\leqslant j!C_0^jN^{j-1}\sum_{\ell=1}^N|I_\ell|^{aj}
    =j!C_0^jN^{j(1-a)}(t-s)^{aj}.
\end{aligned}
\end{equation}

\subsection{Construction of a weak solution and marginal densities}\label{subsec:construction}
We construct $X^n$ by freezing the law at the grid times $k/n$.
The moment estimate \eqref{eq:drift-moment-interval} gives tightness of the drift integrals $A^n$.
For a subsequential limit $(X,A)$, we show that $A_v=\int_0^v b(r,X_r,\mu_r)\dd r$.

\begin{proof}[Proof of existence and marginal continuity in Theorem \ref{th:exist}]
\emph{Step 1. Frozen-law approximations.} Take $X_0$ with law $\lambda$,
independent of $L$. Use the filtration
\mbox{$(\sigma(X_0,L_r:0\leqslant r\leqslant t))_{t\geqslant0}$}.
For $R\geqslant0$, define the projection $\pi_R$ onto the
closed ball of radius $R$ by
\begin{equation}\label{eq:ball-projection}
  \pi_R(x):=
  \begin{cases}
    x/(1\vee(|x|/R)), & R>0,\\
    0, & R=0 .
  \end{cases}
\end{equation}
We use $\pi_n$ at each integer $n\geqslant1$. Choose a smooth $\phi_n$ with
\begin{equation}\label{eq:spatial-mollifier}
  \phi_n(x)\geqslant0\quad\forall x\in\R^d,\qquad \int_{\R^d}\phi_n(x)\dd x=1,
  \qquad \operatorname{supp}\phi_n\subset\overline B_{1/n}.
\end{equation}
For $\mu\in\Pc_\theta$, define the regularized drift by
\begin{equation*}
  b_n(r,x,\mu)=\int_{\R^d}\phi_n(x-y)\pi_n(b(r,y,\mu))\dd y,
\end{equation*}
and set the grid time $k_n(r)=\lfloor nr\rfloor/n$. Since $|\pi_n(y)|\leqslant n$
for every $y\in\R^d$, the convolution bounds give
\begin{equation*}
  |b_n(r,x,\mu)|\leqslant n,\qquad
  \Lip(b_n(r,\cdot,\mu))\leqslant n\|\nabla\phi_n(\cdot)\|_1
  \qquad \forall r\geqslant0,\ x\in\R^d,\ \mu\in\Pc_\theta .
\end{equation*}
Write $\mu_t^n:=\Law(X_t^n)$ for the marginal laws of the approximation. Start with
$A_0^n=0$ and $X_0^n=X_0$. For an integer $k\geqslant0$, suppose $A^n$ and
$X^n$ have been constructed up to $k/n$ with $\mu_{k/n}^n\in\Pc_\theta$. Put
$C_n=n\|\nabla\phi_n(\cdot)\|_1$. For the drift increment on $[k/n,(k+1)/n]$, start
with $Z^{(0)}\equiv0$ and set
\begin{equation*}
  Z^{(j+1)}_v=\int_{k/n}^v b_n(r,X_{k/n}^n+L_r-L_{k/n}+Z^{(j)}_r,\mu_{k/n}^n)\dd r .
\end{equation*}
Since $|b_n|\leqslant n$ and $b_n$ is $C_n$-Lipschitz in space, induction gives
\begin{equation*}
  |Z_v^{(j+1)}-Z_v^{(j)}|
  \leqslant\frac{n C_n^j(v-k/n)^{j+1}}{(j+1)!},
  \qquad j\geqslant0,\quad k/n\leqslant v\leqslant(k+1)/n .
\end{equation*}
The factorial bound gives uniform convergence of the continuous adapted iterates.
Set $A_v^n-A_{k/n}^n:=\lim_{j\to\infty}Z_v^{(j)}$, which vanishes at $v=k/n$. Define
$X_v^n=X_{k/n}^n+L_v-L_{k/n}+A_v^n-A_{k/n}^n$.
By the bounded convergence theorem applied to the recursion,
\begin{equation*}
  A_v^n-A_{k/n}^n=\int_{k/n}^v b_n(r,X_r^n,\mu_{k/n}^n)\dd r .
\end{equation*}
Summing the increments up to $v$ and using $|b_n|\leqslant n$, we obtain
$|X_v^n|\leqslant|X_0|+nv+|L_v|$. The initial law $\lambda\in\Pc_\theta$
and the moment condition \eqref{eq:moment} give
$\mu_{(k+1)/n}^n\in\Pc_\theta$ for the next interval.
For $t\geqslant0$, we have
\begin{gather}
  X_t^n=X_0+A_t^n+L_t,\notag\\
  \shortintertext{where}
  A_t^n=\sum_{k=0}^{\lfloor nt\rfloor}\int_{k/n}^{t\wedge((k+1)/n)}
    b_n(r,X_r^n,\mu_{k/n}^n)\dd r
    =\int_0^t b_n(r,X_r^n,\mu_{k_n(r)}^n)\dd r .\label{eq:approx}
\end{gather}

\smallskip
\noindent\emph{Step 2. Tightness and marginal convergence.} Fix $T>0$. To apply
\eqref{eq:drift-moment-interval} to the drift in \eqref{eq:approx}, we first verify
\eqref{eq:drift-path-pointwise} and \eqref{eq:drift-path}.
By \assumptionlabel{E}, \eqref{eq:drift-growth} holds for every $\mu\in\Pc_\theta$ outside
a common Borel set $D\subset[0,T]\times\R^d$ with $\mathcal L^{d+1}(D)=0$.
For $r\in[0,T]$, set
$D_r:=\{y\in\R^d:(r,y)\in D\}$. By Fubini's theorem,
\begin{equation*}
  \int_0^T |D_r|\dd r=|D|=0,
\end{equation*}
and hence $|D_r|=0\quad\text{for a.e.\ }r$. Define the spatial convolution by
\begin{equation*}
  G_n(r,x):=\int_{\R^d}\phi_n(x-y)G(r,y)\dd y .
\end{equation*}
For $r$ with $|D_r|=0$, \eqref{eq:drift-growth} and $|\pi_n(y)|\leqslant|y|$ give,
for every $x\in\R^d$ and $\mu\in\Pc_\theta$,
\begin{equation}\label{eq:regularized-growth}
  |b_n(r,x,\mu)|
  \leqslant\int_{\R^d}\phi_n(x-y)|b(r,y,\mu)|\dd y
  \leqslant K_1+G_n(r,x),
\end{equation}
and Young's inequality gives
\begin{equation*}
  \norm{G_n(r,x)}_{q,p;[0,T]}\leqslant\norm{G(r,x)}_{q,p;[0,T]} .
\end{equation*}
The drift in \eqref{eq:approx} thus satisfies \eqref{eq:drift-path-pointwise}
and \eqref{eq:drift-path} with $G_n$ and $M=\|G(r,x)\|_{q,p;[0,T]}<\infty$ by
\eqref{eq:sub}. Hence the constants $h_0,C_0$ in \eqref{eq:mom} are uniform in $n$.

Fix an integer $j>(\theta\vee 1/a)$. For $0\leqslant s<t\leqslant T$, apply
\eqref{eq:drift-moment-interval} to $v_r=b_n(r,X_r^n,\mu_{k_n(r)}^n)$ and use the
increment identity in \eqref{eq:approx} to obtain
\begin{equation*}
  \sup_{n\geqslant1}\E|A_t^n-A_s^n|^j
  \leqslant j!C_0^j N^{j(1-a)}(t-s)^{aj}.
\end{equation*}
Since $aj>1$ and $A_0^n=0$, Kolmogorov's tightness criterion shows that the
restrictions of $A^n$ to $[0,T]$ are tight in $\mathbf{C}([0,T];\R^d)$.

To prove uniform integrability, use $X_r^n=X_0+A_r^n+L_r$ and \eqref{eq:approx}
to bound $\sup_{0\leqslant r\leqslant T}|X_r^n|^\theta$ pathwise.
\begin{equation}\label{eq:approx-path-moment}
  \sup_{0\leqslant r\leqslant T}|X_r^n|^\theta
  \leqslant 3^{\theta-1}\left(|X_0|^\theta+\sup_{0\leqslant r\leqslant T}|L_r|^\theta
    +\left(\int_0^T\bigl|b_n(r,X_r^n,\mu_{k_n(r)}^n)\bigr|\dd r\right)^\theta\right).
\end{equation}
Applying \eqref{eq:drift-moment-interval} to the drift in \eqref{eq:approx} on $[0,T]$ gives
\begin{equation*}
  \sup_{n\geqslant1}\E\left(\int_0^T|b_n(r,X_r^n,\mu_{k_n(r)}^n)|\dd r\right)^j<\infty .
\end{equation*}
For $R>0$, the truncated $\theta$-moments satisfy
\begin{align*}
  &\sup_{n\geqslant1}\E\left[
    \left(\int_0^T\bigl|b_n(r,X_r^n,\mu_{k_n(r)}^n)\bigr|\dd r\right)^\theta
    \ind_{\{\int_0^T|b_n(r,X_r^n,\mu_{k_n(r)}^n)|\dd r>R\}}\right]\\
  &\qquad\leqslant R^{\theta-j}\sup_{n\geqslant1}\E
    \left(\int_0^T\bigl|b_n(r,X_r^n,\mu_{k_n(r)}^n)\bigr|\dd r\right)^j .
\end{align*}
The first two terms inside the parentheses in \eqref{eq:approx-path-moment} are fixed
integrable random variables by $\lambda\in\Pc_\theta$ and \eqref{eq:moment}. The tail bound and
$j>\theta$ give uniform integrability of the last term. Hence
\begin{equation}\label{eq:ui}
  \left\{\sup_{0\leqslant r\leqslant T}|X_r^n|^\theta:n\geqslant1\right\}
  \quad\text{is uniformly integrable}.
\end{equation}

Equip $\mathbb{C}:=\mathbf{C}([0,\infty);\R^d)$ with the locally uniform topology and
$\mathbb D:=D([0,\infty);\R^d)$ with the local Skorokhod $J_1$ topology. For $\epsilon>0$
and each integer $k\geqslant1$, choose a compact
$\mathcal K_k\subset \mathbf{C}([0,k];\R^d)$ with
$\sup_n\Prob(A^n|_{[0,k]}\notin\mathcal K_k)\leqslant2^{-k}\epsilon$. Consider the set
\begin{equation*}
  \{f\in\mathbb{C}:f|_{[0,k]}\in\mathcal K_k\text{ for every }k\geqslant1\}.
\end{equation*}
Every sequence in this set has a diagonal subsequence converging uniformly on each
$[0,k]$ to limits in $\mathcal K_k$ that agree on their common intervals, so the set is compact.
The union bound gives
\begin{equation*}
  \inf_n\Prob\big(A^n|_{[0,k]}\in\mathcal K_k
    \text{ for every }k\geqslant1\big)
  \geqslant1-\sum_{k\geqslant1}2^{-k}\epsilon=1-\epsilon .
\end{equation*}
Tightness of $A^n$ and the fixed laws of $X_0,L$ give tightness of $(X_0,A^n,L)$
on $\R^d\times\mathbb{C}\times\mathbb D$.

By Prokhorov's theorem and the Skorokhod representation theorem, take copies of the triples
$(X_0,A^n,L)$ on a common probability space $(\Omega,\F,\Prob)$ along a subsequence of
the original indices $n$, so that
\begin{equation*}
  (\xi^n,A^n,L^n)\longrightarrow(\xi,A,L)\quad
  \text{a.s. in }\R^d\times\mathbb{C}\times\mathbb D .
\end{equation*}
Each $(\xi^n,L^n)$ has the joint law of $(X_0,L)$ on the original space, where
$X_0$ and $L$ are independent. This law is constant along the subsequence, so the
convergence above gives
\begin{equation*}
  \Law(\xi,L)=\Law(\xi^n,L^n)=\lambda\otimes\Law(L^n).
\end{equation*}
Thus $L$ has the path law determined by $(b_L,Q,\nu)$ and is independent of $\xi$.
Put $X^n=\xi^n+A^n+L^n$ and $X=\xi+A+L$.

On the event where the above convergence holds, take any $T>0$ at which $L$ is
continuous. By local Skorokhod $J_1$ convergence of $L^n$ to $L$, choose strictly increasing
continuous bijections $\gamma_n:[0,T]\to[0,T]$ with $\gamma_n(0)=0$ and
$\gamma_n(T)=T$ such that
\begin{equation*}
  \lim_{n\to\infty}\left(
  \sup_{0\leqslant v\leqslant T}|\gamma_n(v)-v|
  +\sup_{0\leqslant v\leqslant T}|L^n_{\gamma_n(v)}-L_v|
  \right)=0 .
\end{equation*}
The triangle inequality gives
\begin{equation*}
  \sup_{0\leqslant v\leqslant T}|A^n_{\gamma_n(v)}-A_v|
  \leqslant\sup_{0\leqslant v\leqslant T}|A^n_v-A_v|
    +\sup_{0\leqslant v\leqslant T}|A_{\gamma_n(v)}-A_v|.
\end{equation*}
The right-hand side tends to zero by local uniform convergence of $A^n$ and uniform
continuity of $A$, since $\gamma_n(v)\to v$ uniformly on $[0,T]$.
The same time changes show that $X^n=\xi^n+A^n+L^n$ converges to $X=\xi+A+L$
in the local Skorokhod $J_1$ topology. Fix deterministic times $0\leqslant r<T$.
Almost surely, $L$ is continuous at both times, so $X$ is continuous at $r$.
Substituting $v=\gamma_n(u)$ gives
\begin{equation*}
  \sup_{0\leqslant v\leqslant T}|\gamma_n^{-1}(v)-v|
  =\sup_{0\leqslant u\leqslant T}|\gamma_n^{-1}(\gamma_n(u))-\gamma_n(u)|
  =\sup_{0\leqslant u\leqslant T}|u-\gamma_n(u)|.
\end{equation*}
For $v=r$ and $v=k_n(r)$, the triangle inequality gives
\begin{gather*}
  |\gamma_n^{-1}(v)-r|
  \leqslant|\gamma_n^{-1}(v)-v|+|v-r|
  \leqslant\sup_{0\leqslant u\leqslant T}|u-\gamma_n(u)|+|v-r|,\\
  \shortintertext{and}
  |X_v^n-X_r|
  \leqslant\sup_{0\leqslant u\leqslant T}|X^n_{\gamma_n(u)}-X_u|
    +|X_{\gamma_n^{-1}(v)}-X_r|.
\end{gather*}
Since $0\leqslant r-k_n(r)<1/n$, $\gamma_n^{-1}(r)$ and $\gamma_n^{-1}(k_n(r))$
both tend to $r$. The second inequality and continuity at $r$
give, almost surely,
\begin{equation*}
  \lim_{n\to\infty}\bigl(|X_r^n-X_r|+|X^n_{k_n(r)}-X_r|\bigr)=0 .
\end{equation*}

For each fixed $T>0$, almost surely $X_r^n\to X_r$ for all
$r\in(\mathbb Q\cap[0,T])\cup\{T\}$. Taking the supremum over these times, using right
continuity and applying Fatou's lemma with \eqref{eq:ui}, we get
\begin{equation*}
  \E\sup_{0\leqslant r\leqslant T}|X_r|^\theta
  \leqslant\liminf_{n\to\infty}\E\sup_{0\leqslant r\leqslant T}|X_r^n|^\theta<\infty .
\end{equation*}
Fix $r\in[0,T]$. For $v\in\{r,k_n(r)\}$, we have
\begin{equation*}
  |X_v^n-X_r|^\theta
  \leqslant 2^{\theta-1}\left(\sup_{0\leqslant u\leqslant T}|X_u^n|^\theta+|X_r|^\theta\right).
\end{equation*}
The right-hand side is uniformly integrable by \eqref{eq:ui} and $\E|X_r|^\theta<\infty$.
Vitali's theorem gives
\begin{equation*}
  \lim_{n\to\infty}\bigl(\E|X_r^n-X_r|^\theta
      +\E|X_{k_n(r)}^n-X_r|^\theta\bigr)=0.
\end{equation*}
Put $\mu_r:=\Law(X_r)$. The copied triple $(\xi^n,A^n,L^n)$ has the same law as the
original triple $(X_0,A^n,L)$, so $\Law(X^n_{k_n(r)})=\mu^n_{k_n(r)}$.
Using $\Law(X^n_{k_n(r)},X_r)$ as a coupling of $\mu^n_{k_n(r)}$ and $\mu_r$, we obtain
\begin{gather}
  \mathbb W_\theta(\mu^n_{k_n(r)},\mu_r)^\theta \leqslant \E|X^n_{k_n(r)}
    -X_r|^\theta,\notag\\
  \shortintertext{and hence}
  \lim_{n\to\infty}\mathbb W_\theta(\mu^n_{k_n(r)},\mu_r) =0 .\label{eq:grid}
\end{gather}
Using $\Law(X_s,X_r)$ as a coupling gives
\begin{equation*}
  \mathbb W_\theta(\mu_s,\mu_r)^\theta\leqslant\E|X_s-X_r|^\theta.
\end{equation*}
For $s\in[0,T]$ with $T>r$, we have the integrable bound
\begin{equation*}
  |X_s-X_r|^\theta\leqslant 2^\theta\sup_{0\leqslant u\leqslant T}|X_u|^\theta.
\end{equation*}
By dominated convergence and almost-sure continuity of $X$ at $r$,
$\lim_{s\to r}\E|X_s-X_r|^\theta=0$. Thus $r\mapsto\mu_r$ is $\mathbb W_\theta$-continuous.

\smallskip
\noindent\emph{Step 3. The noise in the limiting filtration.} Complete $(\Omega,\F,\Prob)$
by adding all subsets of $\Prob$-null events. With
$\mathscr{N}_{\mathbb P}:=\{B\in\F:\Prob(B)=0\}$, define, for $s\geqslant0$,
\begin{equation*}
  \F_s^0:=\sigma(\xi,A_u,L_u:0\leqslant u\leqslant s)\vee\sigma(\mathscr{N}_{\mathbb P}),
\end{equation*}
and take the right-continuous filtration $\F_s:=\bigcap_{v>s}\F_v^0$. Both
$X=\xi+A+L$ and $L$ are adapted to $(\F_s)$. To verify the independence in
Definition \ref{def:weak-solution}, we show that $(L_{s+u}-L_s)_{u\geqslant0}$ is
independent of $\F_s$ for each deterministic $s\geqslant0$.

On the original space, $A_u^n$ is
$\sigma(X_0,L_v:0\leqslant v\leqslant u)$-measurable by Step 1. Since $L$ has
independent increments and $X_0$ is independent of $L$, $(L_{s+u}-L_s)_{u\geqslant0}$
is independent of $\sigma(X_0,A_v^n,L_v:0\leqslant v\leqslant s)$.
Take deterministic $s_1,\ldots,s_k\in[0,s]$, $u_1,\ldots,u_m\geqslant0$ and bounded
continuous $f,g$ on $(\R^d)^{1+2k}$ and $(\R^d)^m$, respectively. By equality in law,
$\bigl(\xi^n,(A_{s_i}^n,L_{s_i}^n)_{i=1}^k\bigr)$ and
$\bigl(L_{s+u_i}^n-L_s^n\bigr)_{i=1}^m$ are independent. By Step 2, continuity
of $A$, and the absence of fixed jumps of $L$,
\begin{equation*}
  \bigl(\xi^n,(A_{s_i}^n,L_{s_i}^n)_{i=1}^k,(L_{s+u_i}^n -L_s^n)_{i=1}^m\bigr)
  \longrightarrow \bigl(\xi,(A_{s_i},L_{s_i})_{i=1}^k,(L_{s+u_i} -L_s)_{i=1}^m\bigr) \qquad
    \text{a.s.}
\end{equation*}
The bounded convergence theorem and independence in each copy give
\begin{align*}
  &\E\left[f\big(\xi,(A_{s_i},L_{s_i})_{i=1}^k\big)\,
    g\big((L_{s+u_i}-L_s)_{i=1}^m\big)\right]\\
  &\quad=\lim_{n\to\infty}\E\left[
    f\big(\xi^n,(A_{s_i}^n,L_{s_i}^n)_{i=1}^k\big)\,
    g\big((L_{s+u_i}^n-L_s^n)_{i=1}^m\big)\right]\\
  &\quad=\lim_{n\to\infty}\left(
    \E\left[f\big(\xi^n,(A_{s_i}^n,L_{s_i}^n)_{i=1}^k\big)\right]\,
    \E\left[g\big((L_{s+u_i}^n-L_s^n)_{i=1}^m\big)\right]\right)\\
  &\quad=\E\left[f\big(\xi,(A_{s_i},L_{s_i})_{i=1}^k\big)\right]\,
    \E\left[g\big((L_{s+u_i}-L_s)_{i=1}^m\big)\right].
\end{align*}
The cylinder events obtained by varying the time points generate the past and increment
$\sigma$-algebras. The monotone class theorem and completion give independence of the
future increments of $L$ from $\F_s^0$.

For $B\in\F_s$, take $s_j\downarrow s$ with $s_j>s$, so that $B\in\F_{s_j}^0$.
By right continuity of $L$, the bounded convergence theorem and independence from
$\F_{s_j}^0$, we have
\begin{align*}
  \E\left[\ind_B g\big((L_{s+u_i}-L_s)_{i=1}^m\big)\right]
  &=\lim_{j\to\infty}\E\left[\ind_B g\big((L_{s_j+u_i}-L_{s_j})_{i=1}^m\big)\right]\\
  &=\Prob(B)\lim_{j\to\infty}\E\left[g\big((L_{s_j+u_i}-L_{s_j})_{i=1}^m\big)\right]\\
  &=\Prob(B)\E\left[g\big((L_{s+u_i}-L_s)_{i=1}^m\big)\right].
\end{align*}
Varying $B$, the increment times, and the test function $g$ gives independence of
$(L_{s+u}-L_s)_{u\geqslant0}$ from $\F_s$.

\smallskip
\noindent\emph{Step 4. Identification of the drift.} Fix $T>0$. By Step 2,
\eqref{eq:krylov-global} holds for the original approximations with $C_T$ independent of
$n$. The Skorokhod copies have marginal laws $\mu_r^n$, so Tonelli's theorem gives,
for nonnegative Borel $f\in L^q([0,T];L^p(\R^d))$,
\begin{equation*}
  \sup_{n\geqslant1}\E\int_0^T f(r,X_r^n)\dd r
  =\sup_{n\geqslant1}\int_0^T\int_{\R^d} f(r,x)\mu_r^n(\dd x)\dd r
  \leqslant C_T\norm{f(r,x)}_{q,p;[0,T]} .
\end{equation*}
Take $0\leqslant f\in \mathbf{C}_c([0,T]\times\R^d)$. At each fixed $r$, the bounded
convergence theorem gives $\E f(r,X_r^n)\to\E f(r,X_r)$ since $X_r^n\to X_r$ almost
surely. Applying the bounded convergence theorem in $r$, we obtain
\begin{equation}\label{eq:occ-limit}
  \E\int_0^T f(r,X_r)\dd r
  =\lim_{n\to\infty}\E\int_0^T f(r,X_r^n)\dd r
  \leqslant C_T\norm{f(r,x)}_{q,p;[0,T]} .
\end{equation}
By density of $\mathbf{C}_c([0,T]\times\R^d)$ in $L^q([0,T];L^p(\R^d))$, the map
$f\mapsto\E\int_0^T f(r,X_r)\dd r$ extends to a bounded linear functional on
$L^q([0,T];L^p(\R^d))$. The duality theorem for mixed Lebesgue spaces represents this
functional by a nonnegative $\rho\in L^{q'}([0,T];L^{p'}(\R^d))$ such that
$\norm{\rho(r,x)}_{q',p';[0,T]}\leqslant C_T$ and
\begin{equation*}
  \E\int_0^T f(r,X_r)\dd r
  =\int_0^T\int_{\R^d} f(r,x)\rho(r,x)\dd x\mathrm{d}r.
\end{equation*}
Since the integrals of $f\in \mathbf{C}_c([0,T]\times\R^d)$ determine locally finite
Borel measures, we obtain
\begin{equation*}
  \dd r\,\mu_r(\dd x)=\rho(r,x)\dd r\mathrm{d}x .
\end{equation*}
H\"older's inequality in the mixed norm gives the upper bound in \eqref{eq:occ-limit}
for nonnegative Borel $f$.

For Borel $E\subset[0,T]$ and $B\subset\R^d$, applying
$\dd r\,\mu_r(\dd x)=\rho(r,x)\mathrm{d}r\mathrm{d}x$ to $E\times B$ gives
\begin{equation*}
  \int_E\mu_r(B)\dd r=\int_E\left(\int_B\rho(r,x)\dd x\right)\dd r .
\end{equation*}
Since $E$ is arbitrary, for each fixed $B$ we have
\begin{equation*}
  \mu_r(B)=\int_B\rho(r,x)\dd x\qquad\text{for a.e. }r\in[0,T].
\end{equation*}
Take the union of the exceptional time sets for $\R^d$ and the countably many
half-open boxes with rational endpoints. Outside this null union, $\rho(r,x)\dd x$ has
mass one and agrees with $\mu_r$ on all the
boxes. The boxes determine probability measures, so
\begin{equation*}
  \mu_r(\dd x)=\rho(r,x)\dd x\qquad\text{for a.e. }r\in[0,T].
\end{equation*}

For a Borel measurable law flow $\eta=(\eta_r)_{r\geqslant0}$ in $\Pc_\theta$, write
\begin{equation*}
  b^\eta(r,x):=b(r,x,\eta_r),
  \qquad b_n^\eta(r,x):=b_n(r,x,\eta_r).
\end{equation*}
For the grid laws $(\mu^n\circ k_n)_r:=\mu^n_{k_n(r)}$, we have
\begin{equation*}
  b^{\mu^n\circ k_n}(r,x)=b(r,x,\mu^n_{k_n(r)}).
\end{equation*}
The regularized drift in \eqref{eq:approx} is
\begin{equation*}
  b_n^{\mu^n\circ k_n}(r,x)
  =\int_{\R^d}\phi_n(x-y)\pi_n(b^{\mu^n\circ k_n}(r,y))\dd y.
\end{equation*}
By \eqref{eq:drift-continuity}, \eqref{eq:grid} and absolute continuity of $\mu_r$
for a.e.\ $r$, $\lim_{n\to\infty}b^{\mu^n\circ k_n}(r,x)=b^\mu(r,x)$ for
$\mathrm{d}r\,\mathrm{d}x$-a.e.\ $(r,x)$. Fix $R>0$. By
\eqref{eq:spatial-mollifier}, $\phi_n(x-y)=0$ for $x\in B_R$ and $y\in B_{R+1}^c$.
Apply the triangle inequality, the $1$-Lipschitz bound for
$\pi_n$, and Young's inequality in $L^p(\R^d)$ at each $r$, then take the
$L^q([0,T])$ norm to obtain
\begin{align}
  &\norm{\ind_{B_R}(x)(b_n^{\mu^n\circ k_n}(r,x)-b^\mu(r,x))}_{q,p;[0,T]}\notag\\
  &\quad\leqslant\norm{\ind_{B_R}(x)\bigl[b_n^{\mu^n\circ k_n}
      -\phi_n*_{x}(\pi_n\circ b^\mu)\bigr](r,x)}_{q,p;[0,T]}\notag\\
  &\qquad+\norm{\ind_{B_R}(x)\bigl[\phi_n*_{x}(\pi_n\circ b^\mu-b^\mu)\bigr](r,x)}_{q,p;[0,T]}\notag\\
  &\qquad+\norm{\ind_{B_R}(x)\bigl[(\phi_n*_{x}b^\mu)(r,x)-b^\mu(r,x)\bigr]}_{q,p;[0,T]}\notag\\
  &\quad\leqslant \norm{\ind_{B_{R+1}}(x)(b^{\mu^n\circ k_n}(r,x)-b^\mu(r,x))}_{q,p;[0,T]}\notag\\
  &\qquad+\norm{\ind_{B_{R+1}}(x)(\pi_n(b^\mu(r,x))-b^\mu(r,x))}_{q,p;[0,T]}\notag\\
  &\qquad+\norm{\ind_{B_R}(x)\bigl[(\phi_n*_{x}b^\mu)(r,x)-b^\mu(r,x)\bigr]}_{q,p;[0,T]}
  =:\sum_{i=1}^{3}\mathscr{T}_i .\label{eq:local-error-split}
\end{align}

For $\mathscr{T}_1$ in \eqref{eq:local-error-split}, apply the growth
bound \eqref{eq:drift-growth} to $\mu^n_{k_n(r)}$ and $\mu_r$. For a.e.\ $r$ we have
\begin{equation*}
  |b^{\mu^n\circ k_n}(r,x)-b^\mu(r,x)| \leqslant 2(K_1+G(r,x))
  \qquad\text{for a.e.\ }x\in B_{R+1},
\end{equation*}
and hence
\begin{equation*}
  \norm{\ind_{B_{R+1}}(\cdot)(b^{\mu^n\circ k_n}(r,\cdot)-b^\mu(r,\cdot))}_p
  \leqslant 2K_1|B_{R+1}|^{1/p}+2\norm{G(r,\cdot)}_p .
\end{equation*}
Applying the dominated convergence theorem in $x$, we obtain
\begin{equation*}
  \lim_{n\to\infty}\norm{\ind_{B_{R+1}}(\cdot)(b^{\mu^n\circ k_n}(r,\cdot)-b^\mu(r,\cdot))}_p
    =0
  \qquad\text{for a.e. }r\in[0,T].
\end{equation*}
The $q$-th power of the spatial norm is bounded by
$\bigl(2K_1|B_{R+1}|^{1/p}+2\norm{G(r,\cdot)}_p\bigr)^q$, which is integrable on
$[0,T]$ by \eqref{eq:sub}. Dominated convergence in $r$ gives
\begin{equation*}
  \lim_{n\to\infty}\mathscr{T}_1^q
  =\lim_{n\to\infty}\int_0^T
    \norm{\ind_{B_{R+1}}(\cdot)(b^{\mu^n\circ k_n}(r,\cdot)-b^\mu(r,\cdot))}_p^q\dd r=0 .
\end{equation*}

For $\mathscr{T}_2$, the projection formula \eqref{eq:ball-projection} and
the growth bound \eqref{eq:drift-growth} give, for $\mathrm{d}r\,\mathrm{d}x$-a.e.\ $(r,x)\in[0,T]\times\R^d$,
\begin{equation*}
  \big|\pi_n(b^\mu(r,x))-b^\mu(r,x)\big|=(|b^\mu(r,x)|-n)_+\leqslant K_1+G(r,x),
\end{equation*}
and $\lim_{n\to\infty}(|b^\mu(r,x)|-n)_+=0$. The dominated convergence theorem,
applied first in $x$ and then in $r$, gives
\begin{equation*}
  \lim_{n\to\infty}\mathscr{T}_2=0 .
\end{equation*}

By \eqref{eq:drift-growth} and \eqref{eq:sub},
$\ind_{B_{R+1}}(y)b^\mu(r,y)\in L^q([0,T];L^p(\R^d))$.
For $\mathscr{T}_3$, localization to $B_{R+1}$ gives
\begin{equation*}
  \mathscr{T}_3
    \leqslant\norm{\big[\phi_n*_{x}(\ind_{B_{R+1}}b^\mu)\big](r,x)
        -\ind_{B_{R+1}}(x)b^\mu(r,x)}_{q,p;[0,T]} .
\end{equation*}
By \eqref{eq:spatial-mollifier}, Minkowski's inequality gives, for a.e. $r\in[0,T]$,
\begin{equation*}
  \norm{\phi_n*_{x}(\ind_{B_{R+1}}b^\mu(r,\cdot))
    -\ind_{B_{R+1}}(\cdot)b^\mu(r,\cdot)}_p
  \leqslant \sup_{|y|\leqslant 1/n}
    \norm{\ind_{B_{R+1}}(\cdot-y)b^\mu(r,\cdot-y)
      -\ind_{B_{R+1}}(\cdot)b^\mu(r,\cdot)}_p .
\end{equation*}
The right-hand side tends to zero as $n\to\infty$ by continuity of translations in
$L^p(\R^d)$.
The triangle inequality and Young's inequality with $\|\phi_n(\cdot)\|_1=1$ give
\begin{equation*}
  \norm{\big[\phi_n*_{x}(\ind_{B_{R+1}}b^\mu)\big](r,\cdot)
  -\ind_{B_{R+1}}(\cdot)b^\mu(r,\cdot)}_p
  \leqslant 2\norm{\ind_{B_{R+1}}(\cdot)b^\mu(r,\cdot)}_p .
\end{equation*}
Since $r\mapsto\|\ind_{B_{R+1}}(\cdot)b^\mu(r,\cdot)\|_p$ is in $L^q([0,T])$, the
dominated convergence theorem in $r$ gives
\begin{equation*}
  \lim_{n\to\infty}\mathscr{T}_3=0 .
\end{equation*}
As $\lim_{n\to\infty}\mathscr{T}_i=0$ for $1\leqslant i\leqslant3$, we obtain
\begin{equation}\label{eq:local}
  \lim_{n\to\infty}\norm{\ind_{B_R}(x)(b_n^{\mu^n\circ k_n}(r,x)-b^\mu(r,x))}_{q,p;[0,T]}=0,
    \qquad R>0 .
\end{equation}

Since $\dd r\,\mu_r(\dd x)\ll\mathcal L^{d+1}$, \eqref{eq:drift-growth} holds at
$(r,X_r)$ for $\mathrm{d}r\mathrm{d}\Prob$-a.e.\ $(r,\omega)$. The Krylov-type
estimate \eqref{eq:occ-limit} applied to $G$ in the space of \eqref{eq:sub} gives
\begin{equation*}
  \E\int_0^T|b^\mu(r,X_r)|\dd r
  \leqslant K_1T+\E\int_0^T G(r,X_r)\dd r
  \leqslant K_1T+C_T\norm{G(r,x)}_{q,p;[0,T]}<\infty .
\end{equation*}
Take $R>1$ and choose a smooth cutoff $\chi_R$ with
\begin{equation*}
  0\leqslant\chi_R(x)\leqslant1,\qquad \chi_R(x)=1\quad\forall x\in B_R,
  \qquad \chi_R(x)=0\quad\forall x\in B_{2R}^c.
\end{equation*}
We show that
\begin{equation}\label{eq:drift-tail-limit}
  \lim_{R\to\infty}\Biggl(
    \sup_{n\geqslant1}\E\int_0^T (1-\chi_R(X_r^n))
      \big|b_n^{\mu^n\circ k_n}(r,X_r^n)\big|\dd r
    +\E\int_0^T (1-\chi_R(X_r))|b^\mu(r,X_r)|\dd r
  \Biggr)=0 .
\end{equation}
In fact, by \eqref{eq:spatial-mollifier}, $\phi_n(x-y)=0$ for $x\in B_R^c$ and
$y\in B_{R-1}$. Thus
\begin{equation*}
  \ind_{B_R^c}(x)G_n(r,x)=\ind_{B_R^c}(x)\int_{B_{R-1}^c}\phi_n(x-y)G(r,y)\dd y,
\end{equation*}
and Young's inequality gives
\begin{equation*}
  \sup_{n\geqslant1}\norm{\ind_{B_R^c}(x)G_n(r,x)}_{q,p;[0,T]}
  \leqslant\norm{\ind_{B_{R-1}^c}(x)G(r,x)}_{q,p;[0,T]} .
\end{equation*}
The bounds \eqref{eq:regularized-growth} and \eqref{eq:drift-growth} give
\begin{equation*}
  |b_n^{\mu^n\circ k_n}(r,x)|\leqslant K_1+G_n(r,x),
  \qquad |b^\mu(r,x)|\leqslant K_1+G(r,x).
\end{equation*}
Since $0\leqslant1-\chi_R(x)\leqslant\ind_{B_R^c}(x)$, the Krylov-type
estimates \eqref{eq:krylov-global} and \eqref{eq:occ-limit} control the terms
with $G_n$ and $G$, and Markov's inequality controls the terms with $K_1$. Hence
\begin{align*}
  &\sup_{n\geqslant1}\E\int_0^T (1
    -\chi_R(X_r^n))\big|b_n^{\mu^n\circ k_n}(r,X_r^n)\big|\dd r
    +\E\int_0^T (1-\chi_R(X_r))|b^\mu(r,X_r)|\dd r\\
  &\quad\leqslant K_1TR^{-\theta}\left(
    \sup_{n\geqslant1}\E\sup_{0\leqslant r\leqslant T}|X_r^n|^\theta
    +\E\sup_{0\leqslant r\leqslant T}|X_r|^\theta\right)
    +2C_T\norm{\ind_{B_{R-1}^c}(x)G(r,x)}_{q,p;[0,T]}.
\end{align*}
The bound tends to zero as $R\to\infty$ by \eqref{eq:ui}, the finite supremum
moment of $X$, and the dominated convergence theorem in $x$ and then $r$
applied to $\ind_{B_{R-1}^c}(x)G(r,x)$ using \eqref{eq:sub}.

Fix $R$ and take $\psi\in\mathbf{C}_c^\infty(\R^{1+d};\R^d)$. Insert
$(\chi_R b^\mu)(r,X_r^n)$, $\psi(r,X_r^n)$ and $\psi(r,X_r)$.
The full-interval Krylov-type bounds \eqref{eq:krylov-global} and \eqref{eq:occ-limit}
for $X^n$ and $X$, respectively, give
\begin{align}
  &\E\int_0^T|(\chi_R b_n^{\mu^n\circ k_n})(r,X_r^n)-(\chi_R b^\mu)(r,X_r)|\dd r\notag\\
  &\quad\leqslant C_T\norm{\chi_R(x)(b_n^{\mu^n\circ k_n}(r,x)-b^\mu(r,x))}_{q,p;[0,T]}\notag\\
  &\qquad+2C_T\norm{\chi_R(x)b^\mu(r,x)-\psi(r,x)}_{q,p;[0,T]}
    +\E\int_0^T|\psi(r,X_r^n)-\psi(r,X_r)|\dd r .\label{eq:drift-cutoff}
\end{align}
At fixed $R,\psi$, use \eqref{eq:local} on $B_{2R}$ and apply the bounded
convergence theorem to the evaluations of $\psi$ to obtain
\begin{equation*}
  \limsup_{n\to\infty}\E\int_0^T
  |(\chi_R b_n^{\mu^n\circ k_n})(r,X_r^n)-(\chi_R b^\mu)(r,X_r)|\dd r
  \leqslant 2C_T\norm{\chi_R(x)b^\mu(r,x)-\psi(r,x)}_{q,p;[0,T]} .
\end{equation*}
For fixed $R$, $\chi_R b^\mu\in L^q([0,T];L^p(\R^d))$ by \eqref{eq:drift-growth},
\eqref{eq:sub} and the compact support of $\chi_R$. By density of
$\mathbf{C}_c^\infty(\R^{1+d};\R^d)$, the right-hand side can be made arbitrarily small.
The triangle inequality bounds the full error by the cutoff error plus the two terms
in \eqref{eq:drift-tail-limit}. Letting $R\to\infty$ gives
\begin{equation*}
  \lim_{n\to\infty}\E\int_0^T|b_n^{\mu^n\circ k_n}(r,X_r^n)-b^\mu(r,X_r)|\dd r=0 .
\end{equation*}

Let $\zeta\in\R^d$ be an initial state, $\omega_A\in\mathbb{C}$ an accumulated drift
path, and $\omega_L\in\mathbb D$ a noise path. For fixed $r\geqslant0$, the map
\begin{equation*}
  (\zeta,\omega_A,\omega_L)\longmapsto(\zeta,\omega_A(r),\omega_L(r))
\end{equation*}
is Borel. Set $r_m(r)=2^{-m}(\lfloor2^m r\rfloor+1)$, so $r_m(r)\downarrow r$. By
right continuity, the map
\begin{equation*}
  (r,\zeta,\omega_A,\omega_L)
  \longmapsto (\zeta,\omega_A(r),\omega_L(r))
  =\lim_{m\to\infty}(\zeta,\omega_A(r_m(r)),\omega_L(r_m(r)))
\end{equation*}
is a pointwise limit of Borel maps, since $r_m$ is Borel with countable range.
For fixed $n,v$, the integral
$\int_0^v b_n^{\mu^n\circ k_n}(r,\zeta+\omega_A(r)+\omega_L(r))\dd r$
is a Borel function of $(\zeta,\omega_A,\omega_L)$ because the integrand is bounded
and jointly Borel. Equality of the joint laws transfers the drift identity in
\eqref{eq:approx} to the copies at each fixed $v$.
Intersecting over rational $v$ and all indices of the subsequence gives
\begin{equation*}
  \Prob\left(
    \bigcap_n\bigcap_{v\in\mathbb Q\cap[0,T]}
    \left\{A_v^n=\int_0^v b_n^{\mu^n\circ k_n}(r,X_r^n)\dd r\right\}
  \right)=1 .
\end{equation*}
Continuity of both sides gives the identity for every $v\in[0,T]$ on this event.
Since $A^n$ converges uniformly to $A$ on $[0,T]$ almost surely, Fatou's lemma gives
\begin{align*}
  \E\sup_{0\leqslant v\leqslant T}\Big|A_v-\int_0^v b^\mu(r,X_r)\dd r\Big|
  &\leqslant\liminf_{n\to\infty}\E\sup_{0\leqslant v\leqslant T}
    \Big|A_v^n-\int_0^v b^\mu(r,X_r)\dd r\Big|\\
  &\leqslant\liminf_{n\to\infty}\E\int_0^T
    |b_n^{\mu^n\circ k_n}(r,X_r^n)-b^\mu(r,X_r)|\dd r=0 .
\end{align*}
For each fixed $T>0$, the nonnegative supremum has expectation zero. Hence
\begin{equation*}
  \Prob\left(
    \bigcap_{m=1}^\infty
    \left\{\sup_{0\leqslant v\leqslant m}
      \left|A_v-\int_0^v b^\mu(r,X_r)\dd r\right|=0\right\}
  \right)=1 .
\end{equation*}
Since $[0,\infty)=\bigcup_{m=1}^{\infty}[0,m]$, on this event we have
\begin{equation*}
  A_v=\int_0^v b^\mu(r,X_r)\dd r\quad\text{for all }v\geqslant0 .
\end{equation*}
Substituting in $X=\xi+A+L$ gives DDSDE \eqref{eq:sde} with $X_0=\xi$ and verifies
Definition \ref{def:weak-solution}.
\end{proof}

We next give the Duhamel formula for the marginal density $\rho_t$ of a weak
solution $X$. In the critical case, we derive the corresponding formula for the
approximating processes and use it to bound their densities in $L^{p'}(\R^d)$.
\begin{proposition}\label{prop:density}
Assume \assumptionlabel{N} and \assumptionlabel{E} in the subcritical case of
\eqref{eq:sub}. Let $X$ be a weak solution as in Definition \ref{def:weak-solution}
with initial law $\lambda$, and put $v_r=b(r,X_r,\mu_r)$. For each $t>0$,
$\mu_t$ has a density $\rho_t$ given in $L^1(\R^d)$ by
\begin{equation}\label{eq:density-duhamel}
  \rho_t(y)=(p_t*\lambda)(y)-\E\int_0^t v_r\cdot\nabla p_{t-r}(y-X_r)\dd r .
\end{equation}
\end{proposition}
\begin{proof}
For $0<t\leqslant T$ and $f\in \mathbf{C}_c^\infty(\R^d)$, $P_{t-r}f$ solves the
Kolmogorov backward equation
\begin{equation*}
  \partial_r(P_{t-r}f)(x)+(\A P_{t-r}f)(x)=0,
  \qquad 0\leqslant r<t,\quad x\in\R^d,
\end{equation*}
with terminal value $f$. The function $P_{t-r}f$ and its first two spatial derivatives
are uniformly bounded. Thus the stochastic integrals in It\^o's formula for
$(P_{t-r}f)(X_r)$ are square integrable, as in Lemma \ref{lem:occ}.
Since $\E\int_0^t|v_r|\dd r<\infty$ by \eqref{eq:drift-moment-interval} with $j=1$,
taking expectations gives
\begin{equation*}
  \E f(X_t)=\E P_t f(X_0)+\E\int_0^t v_r\cdot\nabla P_{t-r}f(X_r)\dd r .
\end{equation*}
For $r<t$, differentiating $f$ under the expectation and integrating by parts
with the weak gradient of $p_{t-r}$ give
\begin{equation*}
  \nabla P_{t-r}f(x)=-\int_{\R^d}f(y)\,\nabla p_{t-r}(y-x)\dd y .
\end{equation*}
For $m\in\mathbb Z$, set $u_m=2^{-m-1}$ and take a Borel version $g_m$ of
$\nabla p_{u_m}$. For $u_m<u\leqslant2u_m$, set
\begin{equation*}
  \nabla p_u(y):=\E g_m(y-L_{u-u_m}).
\end{equation*}
The expectation is finite since $g_m\in L^1(\R^d)$ and the proof of
Lemma \ref{lem:heat} gives $p_{u-u_m}\in L^\infty(\R^d)$. Joint measurability of $L$
makes this a Borel function of $(u,y)$. Since $p_u=p_{u_m}*p_{u-u_m}$, it is a
version of the weak gradient of $p_u$.
To apply the moment bound \eqref{eq:mom} near $t$,
take $0<\delta\leqslant t\wedge h_0$, with $h_0$ as in
Lemma \ref{lem:occ}\textup{(ii)}, and set
\begin{equation*}
  I_j=[t-\ell_j,t-\ell_j/2],
\end{equation*}
where $\ell_j=2^{-j}\delta$ for integers $j\geqslant0$. For $r\in I_j$,
$t-r\geqslant\ell_j/2$. Applying the density gradient bound \eqref{eq:noise} and the
drift moment bound \eqref{eq:mom} on $I_j$ gives
\begin{equation*}
  \E\int_{I_j}|v_r|\|\nabla p_{t-r}(\cdot)\|_1\dd r
  \leqslant M_T(2/\ell_j)^{1/\alpha}\E\int_{I_j}|v_r|\dd r
  \leqslant C\ell_j^{a-1/\alpha}.
\end{equation*}
Sum the dyadic estimates using $a>1/\alpha$ from \eqref{eq:sub}, and apply
\eqref{eq:noise} also on $[0,t-\delta]$. We obtain
\begin{equation*}
  \E\int_0^t|v_r|\|\nabla p_{t-r}(\cdot)\|_1\dd r
  \leqslant M_T\delta^{-1/\alpha}\E\int_0^{t-\delta}|v_r|\dd r
    +C\delta^{a-1/\alpha}\sum_{j\geqslant0}2^{-j(a-1/\alpha)}<\infty .
\end{equation*}
Fubini's theorem then gives
\begin{equation*}
  \|\rho_t(\cdot)\|_1
  \leqslant1+\E\int_0^t|v_r|\|\nabla p_{t-r}(\cdot)\|_1\dd r<\infty,
\end{equation*}
and
\begin{equation*}
  \mu_t(f)=\int_{\R^d}f(y)\rho_t(y)\dd y .
\end{equation*}
Since $\mathbf{C}_c^\infty(\R^d)$ determines finite measures,
$\mu_t(\dd y)=\rho_t(y)\dd y$.
\end{proof}

For the weak solution constructed in Steps 1--4, Proposition \ref{prop:density}
gives $\mu_t\ll\mathcal L^d$ for every $t>0$. This completes the proof of
Theorem \ref{th:exist}.

\section{Weak well-posedness and stability}
We first prove the stability estimate \eqref{eq:main}, whose right-hand side vanishes
when $\lambda=\tilde\lambda$. This gives $\mu_r=\tilde\mu_r$ for every $r\geqslant0$.
To pass from $k$ to $k+1$ observation times, we use the backward equation for the
common drift $b(r,x,\mu_r)$ to show that
$(X_{t_1},\ldots,X_{t_k})\in A,\ X_{t_{k+1}}\in B$ and the corresponding event for
$\tilde X$ have the same probability for all Borel sets $A$ and $B$.

\subsection{The frozen equation and comparison of solutions}\label{subsec:comparison}
We approximate the frozen drift $\bar b(r,x)=b(r,x,\mu_r)$ by the smooth functions
$\bar b_j$ defined in \eqref{eq:frozen-drift-approx} and derive a backward gradient
bound uniform in $j$. For the solution $u_j$ of the backward
equation \eqref{eq:back}, we apply It\^o's formula to $u_j(r,X_r)$ and
$u_j(r,\tilde X_r)$ and take expectations. By the gradient bound \eqref{eq:grad}
and the convergence \eqref{eq:res} derived from \eqref{eq:occ}, the terms involving
$\bar b_j(r,x)-\bar b(r,x)$ in both expectations tend to zero as $j\to\infty$.

\begin{lemma}\label{lem:back}
In the subcritical case of \eqref{eq:sub}, assume \assumptionlabel{N}. Fix $T>0$ and
let $\bar b:[0,T]\times\R^d\to\R^d$ be Borel. Assume that
$|\bar b(r,x)|\leqslant K_1+G(r,x)$ for $\mathrm{d}r\,\mathrm{d}x$-a.e.\ $(r,x)$, where
$K_1\geqslant0$ and $G\in L^q([0,T];L^p(\R^d))$ is nonnegative.

\smallskip
\noindent\textup{(i)} There exist $\bar b_j\in \mathbf{C}_c^\infty(\R\times\R^d;\R^d)$
and nonnegative $\bar G_j$ such that
\begin{equation*}
  |\bar b_j(r,x)|\leqslant K_1+\bar G_j(r,x),
\end{equation*}
and
\begin{equation*}
  \|\bar G_j(r,x)\|_{q,p;[0,T]}\leqslant\|G(r,x)\|_{q,p;[0,T]}.
\end{equation*}
For every $R>0$, we have
\begin{equation}\label{eq:frozen-local}
  \lim_{j\to\infty}\|\ind_{B_R}(x)(\bar b_j(r,x)-\bar b(r,x))\|_{q,p;[0,T]}=0 .
\end{equation}
For $\bar G_j$, we have
\begin{equation}\label{eq:frozen-envelope-limit}
  \lim_{j\to\infty}\|\bar G_j(r,x)-G(r,x)\|_{q,p;[0,T]}=0 .
\end{equation}

\noindent\textup{(ii)} Fix $0<t\leqslant T$ and $f\in\mathbf{C}_b^\infty(\R^d)$.
Consider the backward equation
\begin{gather}
  \partial_r u_j(r,x)+(\A u_j(r,\cdot))(x)+\bar b_j(r,x)\cdot\nabla_x u_j(r,x)=0,\quad 0
    \leqslant r<t,\label{eq:back}\\
  \shortintertext{with terminal condition}
  u_j(t,x)=f(x),\quad x\in\R^d.\notag
\end{gather}
Equation \eqref{eq:back} with terminal value $f$ has a unique bounded classical
solution $u_j$ with bounded first and second spatial derivatives.

There exists $h_1\in(0,1]$, depending only on $d,\alpha,p,q,T,M_T,K_1$ and
$\|G(r,x)\|_{q,p;[0,T]}$, such that for every $0\leqslant s<t\leqslant T$ with
$t-s\leqslant h_1$,
\begin{equation}\label{eq:grad}
  \sup_{s\leqslant r\leqslant t}\|\nabla u_j(r,\cdot)\|_\infty\leqslant2\Lip(f),\qquad j
    \geqslant1 .
\end{equation}
\end{lemma}
\begin{proof}
\emph{Step 1. Smooth approximation.} Extend $\bar b$ and $G$ by zero outside
$[0,T]$. Choose smooth cutoffs $\chi_j$ such that
\begin{equation*}
  0\leqslant\chi_j(x)\leqslant1,\quad \chi_j(x)=1\quad\forall x\in B_j,
  \qquad \operatorname{supp}\chi_j\subset B_{2j}.
\end{equation*}
Choose smooth space-time mollifiers $\zeta_j(r,x)\geqslant0$ with
\begin{equation}\label{eq:space-time-mollifier}
  \int_{\R\times\R^d}\zeta_j(r,x)\dd r\mathrm{d}x=1,
  \qquad \operatorname{supp}\zeta_j\subset \{(r,x)\in\R\times\R^d:r^2+|x|^2<j^{-2}\}.
\end{equation}
Apply $\pi_j$ to the values of $\bar b$, multiply by $\chi_j$, and convolve
the product with the space-time kernel $\zeta_j$ to obtain
\begin{equation}\label{eq:frozen-drift-approx}
  \bar b_j(r,x):=\int_{\R\times\R^d}\zeta_j(v,y)\chi_j(x-y)\pi_j(\bar b(r-v,x
    -y))\dd v\mathrm{d}y.
\end{equation}
Convolve $G$ with the same kernel to obtain
\begin{equation*}
  \bar G_j(r,x):=\int_{\R\times\R^d}\zeta_j(v,y)G(r-v,x-y)\dd v\mathrm{d}y.
\end{equation*}
The growth bound for $\bar b$ gives $|\bar b_j(r,x)|\leqslant K_1+\bar G_j(r,x)$. Young's
inequality and continuity of translations give
\begin{equation*}
  \norm{\bar G_j(r,x)}_{L^q(\R;L^p(\R^d))}\leqslant\norm{G(r,x)}_{L^q(\R;L^p(\R^d))},
  \qquad
  \lim_{j\to\infty}\norm{\bar G_j(r,x)-G(r,x)}_{L^q(\R;L^p(\R^d))}=0 .
\end{equation*}
For fixed $R>0$ and $j>R+1$, the cutoff equals one on $B_{R+1}$. Young's
inequality bounds the projection and mollification errors by
\begin{align*}
  &\norm{\ind_{B_R}(x)(\bar b_j(r,x)-\bar b(r,x))}_{L^q(\R;L^p(\R^d))}\\
  &\quad\leqslant \norm{\ind_{B_{R+1}}(x)(\pi_j(\bar b(r,x))-\bar b(r,x))}_{L^q(\R;L^p(\R^d))}\\
  &\qquad+\norm{\big[\zeta_j*(\ind_{B_{R+1}}\bar b)\big](r,x)
      -\ind_{B_{R+1}}(x)\bar b(r,x)}_{L^q(\R;L^p(\R^d))} .
\end{align*}
Since $\ind_{B_{R+1}}(x)\bar b(r,x)$ belongs to $L^q(\R;L^p(\R^d))$, the dominated
convergence theorem controls the projection error and the approximate identity controls
the convolution error. Thus
\begin{equation*}
  \lim_{j\to\infty}\norm{\ind_{B_R}(x)(\bar b_j(r,x)-\bar b(r,x))}_{L^q(\R;L^p(\R^d))}=0 .
\end{equation*}

\smallskip
\noindent\emph{Step 2. The backward equation.} Fix $j$ and the terminal time $t$.
For $r\in[0,t]$ and $x\in\R^d$, let $Y^{r,x}$ be the unique solution on
$[r,t]$ of
\begin{equation}\label{eq:frozen-flow}
  Y_w^{r,x}=x+L_w-L_r+\int_r^w \bar b_j(v,Y_v^{r,x})\dd v.
\end{equation}
Define the backward test function by
\begin{equation*}
  u_j(r,x)=\E f(Y_t^{r,x}).
\end{equation*}
Since $\bar b_j$ is smooth and globally Lipschitz in space, $x\mapsto Y_w^{r,x}$
is differentiable. The increment $L_w-L_r$ does not depend on $x$, so differentiating
\eqref{eq:frozen-flow} with respect to $x$ gives
\begin{equation*}
  \nabla_xY_w^{r,x}=I_d+
  \int_r^w\nabla \bar b_j(v,Y_v^{r,x})\,\nabla_xY_v^{r,x}\dd v .
\end{equation*}
Gronwall's inequality gives
\begin{equation*}
  \|\nabla_xY_w^{r,\cdot}\|_\infty
  \leqslant\mathrm{e}^{(w-r)\|\nabla_x\bar b_j(\cdot,\cdot)\|_\infty}.
\end{equation*}
Differentiating the equation for $Y_w^{r,x}$ twice gives
\begin{equation}\label{eq:flow-second-derivative}
  \|\nabla_x^2Y_w^{r,\cdot}\|_\infty
  \leqslant C_j\int_r^w\bigl(\|\nabla_x^2Y_v^{r,\cdot}\|_\infty
  +\|\nabla_xY_v^{r,\cdot}\|_\infty^2\bigr)\dd v,
\end{equation}
and differentiating three times gives
\begin{equation}\label{eq:flow-third-derivative}
  \|\nabla_x^3Y_w^{r,\cdot}\|_\infty
  \leqslant C_j\int_r^w\bigl(\|\nabla_x^3Y_v^{r,\cdot}\|_\infty
  +\|\nabla_xY_v^{r,\cdot}\|_\infty\|\nabla_x^2Y_v^{r,\cdot}\|_\infty
  +\|\nabla_xY_v^{r,\cdot}\|_\infty^3\bigr)\dd v .
\end{equation}
Applying Gronwall's inequality successively to
\eqref{eq:flow-second-derivative} and \eqref{eq:flow-third-derivative} gives uniform bounds
on $\|\nabla_x^\ell Y_w^{r,\cdot}\|_\infty$ for $\ell=2,3$ and
$0\leqslant r\leqslant w\leqslant t$. The resulting bounds for $\ell=1,2,3$ allow
differentiation under the expectation, giving
\begin{equation*}
  \sup_{0\leqslant r\leqslant t}\norm{u_j(r,\cdot)}_{\mathbf{C}_b^3}\leqslant C_{j,f,T}.
\end{equation*}
For $0\leqslant s<w\leqslant t$ and $h=w-s\leqslant1$, the integral equations for
$\nabla_xY^{s,x}$ and $\nabla_x^2Y^{s,x}$ give
\begin{equation*}
  \sup_{x\in\R^d}\big(|\nabla_xY_w^{s,x}-I_d|+|\nabla_x^2Y_w^{s,x}|\big)\leqslant C_{j,T}h.
\end{equation*}
The integral equation \eqref{eq:frozen-flow} gives
\begin{equation*}
  |Y_w^{s,x}-x|\leqslant |L_w-L_s|+h\|\bar b_j(\cdot,\cdot)\|_\infty .
\end{equation*}
The flow property and independence of the future noise increments give
\begin{equation}\label{eq:backward-flow}
  u_j(s,x)=\E u_j(w,Y_w^{s,x}).
\end{equation}
Differentiating in $x$ by the chain rule gives
\begin{equation*}
  \partial_i u_j(s,x)=\E\big[\nabla u_j(w,Y_w^{s,x})\cdot\partial_iY_w^{s,x}\big].
\end{equation*}
The second derivatives satisfy
\begin{equation*}
  \partial_{i\ell}u_j(s,x)=\E\big[\nabla^2u_j(w,Y_w^{s,x})
    [\partial_iY_w^{s,x},\partial_\ell Y_w^{s,x}]\big]
  +\E\big[\nabla u_j(w,Y_w^{s,x})\cdot\partial_{i\ell}Y_w^{s,x}\big].
\end{equation*}
The estimates for $Y_w^{s,x}-x$, $\nabla_xY_w^{s,x}-I_d$, and
$\nabla_x^2Y_w^{s,x}$, together with the $\mathbf{C}_b^3$ bound for
$u_j(w,\cdot)$, give
\begin{equation*}
  \|u_j(s,\cdot)-u_j(w,\cdot)\|_{\mathbf{C}_b^2}
  \leqslant C_{j,f,T}\big(h+\E[1\wedge|L_h|]\big).
\end{equation*}
By right continuity of $L$ at zero and the bounded convergence theorem,
\begin{equation*}
  \lim_{h\downarrow0}\sup_{0\leqslant s\leqslant t-h}\|u_j(s,\cdot)-u_j(s
    +h,\cdot)\|_{\mathbf{C}_b^2}=0 .
\end{equation*}

To differentiate in time, put
\begin{equation*}
  F_r(x):=(\A u_j(r,\cdot))(x)+\bar b_j(r,x)\cdot\nabla_x u_j(r,x).
\end{equation*}
Taylor's formula for $|z|\leqslant1$ and $\nu(\{|z|>1\})<\infty$ give
\begin{equation*}
  \|(\A g)(\cdot)\|_\infty\leqslant C_{b_L,Q,\nu}\|g(\cdot)\|_{\mathbf{C}_b^2}.
\end{equation*}
Consequently, for $s,w\in[0,t]$,
\begin{align*}
  \|F_s(\cdot)-F_w(\cdot)\|_\infty
  &\leqslant C_{j,T}\|u_j(s,\cdot)-u_j(w,\cdot)\|_{\mathbf{C}_b^2}\\
  &\quad+\|\bar b_j(s,\cdot)-\bar b_j(w,\cdot)\|_\infty
    \sup_{0\leqslant r\leqslant t}\|\nabla u_j(r,\cdot)\|_\infty .
\end{align*}
Continuity of $u_j$ and $\bar b_j$ gives
\begin{equation*}
  \lim_{w\to s}\|F_w(\cdot)-F_s(\cdot)\|_\infty=0 .
\end{equation*}
The spatial derivative is bounded by
\begin{equation*}
  \sup_{0\leqslant r\leqslant t}\|\nabla F_r(\cdot)\|_\infty
  \leqslant C_{j,T}\sup_{0\leqslant r\leqslant t}\|u_j(r,\cdot)\|_{\mathbf{C}_b^3}<\infty .
\end{equation*}
We take $0\leqslant s<w\leqslant t$ in the estimates and limits below.
Applying It\^o's formula to the spatial function $u_j(w,\cdot)$ along $Y_v^{s,x}$
and using \eqref{eq:backward-flow}, we obtain
\begin{equation*}
  \frac{u_j(s,x)-u_j(w,x)}{w-s}
  =\frac1{w-s}\int_s^w
  \E\!\left[(\A u_j(w,\cdot))(Y_v^{s,x})
  +\bar b_j(v,Y_v^{s,x})\cdot\nabla_x u_j(w,Y_v^{s,x})\right]\dd v .
\end{equation*}
Continuity of $u_j$ in $\mathbf{C}_b^2$
and of $\bar b_j$ in the uniform norm gives
\begin{equation}\label{eq:backward-integrand-limit}
  \lim_{s,w\to r}\;\sup_{s\leqslant v\leqslant w}
  \|(\A u_j(w,\cdot))(\cdot)+\bar b_j(v,\cdot)\cdot\nabla_x u_j(w,\cdot)-F_r(\cdot)\|_\infty
    =0 .
\end{equation}
The integral equation \eqref{eq:frozen-flow} gives
\begin{equation*}
  \sup_{s\leqslant v\leqslant w}|Y_v^{s,x}-x|
  \leqslant\sup_{s\leqslant v\leqslant w}|L_v-L_s|
    +(w-s)\norm{\bar b_j(\cdot,\cdot)}_\infty .
\end{equation*}
Stationarity of the increments and right continuity at zero give
\begin{equation*}
  \lim_{s,w\to r}\Prob\!\left(\sup_{s\leqslant v\leqslant w}|Y_v^{s,x}
    -x|>\varepsilon\right)
  =0,\qquad\forall\varepsilon>0.
\end{equation*}
Hence
\begin{align*}
  \left|\frac{u_j(s,x)-u_j(w,x)}{w-s}-F_r(x)\right|
  &\leqslant\sup_{s\leqslant v\leqslant w}
    \|(\A u_j(w,\cdot))(\cdot)+\bar b_j(v,\cdot)\cdot\nabla_x u_j(w,\cdot)
    -F_r(\cdot)\|_\infty\\
  &\quad+C_{j,f,T}\E\left[1\wedge
    \sup_{s\leqslant v\leqslant w}|Y_v^{s,x}-x|\right].
\end{align*}
The probability estimate above and the bound by one give
\begin{equation*}
  \lim_{s,w\to r}
  \E\left[1\wedge\sup_{s\leqslant v\leqslant w}|Y_v^{s,x}-x|\right]=0 .
\end{equation*}
Combining \eqref{eq:backward-integrand-limit} with the expectation limit gives
\begin{equation*}
  \lim_{s,w\to r}
  \left|\frac{u_j(s,x)-u_j(w,x)}{w-s}-F_r(x)\right|=0 .
\end{equation*}
Taking $s=r$ or $w=r$ gives the respective one-sided time derivatives, so
\begin{equation*}
  \partial_r u_j(r,x)=-F_r(x),
\end{equation*}
which is the backward equation \eqref{eq:back}.
For any bounded classical solution $u_j$ of \eqref{eq:back} with bounded first and
second spatial derivatives, apply It\^o's formula to $u_j(v,Y_v^{r,x})$ on $[r,t]$
and take expectations to obtain
\begin{equation*}
  u_j(r,x)=\E f(Y_t^{r,x}).
\end{equation*}

\smallskip
\noindent\emph{Step 3. A gradient bound uniform
in $j$.} Apply It\^o's formula to the process
\begin{equation*}
  v\longmapsto u_j(v,x+L_v-L_r),\qquad r\leqslant v\leqslant t,
\end{equation*}
and take expectations. Using $u_j(t,\cdot)=f(\cdot)$ and the backward
equation \eqref{eq:back}, we obtain
\begin{align*}
  \E f(x+L_t-L_r)-u_j(r,x)
  &=\int_r^t\E\bigl[((\partial_v+\A)u_j)(v,x+L_v-L_r)\bigr]\dd v\\
  &=-\int_r^t\E\bigl[(\bar b_j\cdot\nabla_x u_j)(v,x+L_v-L_r)\bigr]\dd v .
\end{align*}
By stationarity of the increments, $\E f(x+L_t-L_r)=(P_{t-r}f)(x)$ and
\begin{equation*}
  \E\bigl[(\bar b_j\cdot\nabla_x u_j)(v,x+L_v-L_r)\bigr]
  =\bigl(P_{v-r}[\bar b_j(v,\cdot)\cdot\nabla_xu_j(v,\cdot)]\bigr)(x).
\end{equation*}
Substituting the two expectations and solving for $u_j(r,x)$ gives the mild equation
\begin{equation}\label{eq:frozen-mild}
  u_j(r,x)=P_{t-r}f(x)+\int_r^t \big(P_{v-r}[\bar b_j(v,\cdot)\cdot\nabla_x u_j(v,
    \cdot)]\big)(x)\dd v .
\end{equation}
Set $h:=t-s$ and
\begin{equation*}
  D_j:=\sup_{s\leqslant r\leqslant t}\|\nabla u_j(r,\cdot)\|_\infty .
\end{equation*}
The definition of $\pi_{K_1}$ in \eqref{eq:ball-projection} and the bound
$|\bar b_j(r,x)|\leqslant K_1+\bar G_j(r,x)$ give
\begin{equation*}
  |\pi_{K_1}(\bar b_j(r,x))|\leqslant K_1,
\end{equation*}
and
\begin{equation*}
  |\bar b_j(r,x)-\pi_{K_1}(\bar b_j(r,x))|
  =(|\bar b_j(r,x)|-K_1)_+\leqslant\bar G_j(r,x).
\end{equation*}
In \eqref{eq:frozen-mild}, use the gradient bound for bounded functions from
Lemma \ref{lem:heat} for the projected drift, and \eqref{eq:heat} for the remainder.
The first bound follows from \eqref{eq:noise}.
The subcritical condition in \eqref{eq:sub} gives $1/q'-(1+d/p)/\alpha=a-1/\alpha>0$.
For $s\leqslant r<t$, H\"older's inequality and
$\norm{\bar G_j(r,x)}_{q,p;[0,T]}\leqslant\norm{G(r,x)}_{q,p;[0,T]}$ give
\begin{align*}
  \|\nabla u_j(r,\cdot)\|_\infty
  &\leqslant \Lip(f)+CD_j\int_r^t
  \left[K_1(v-r)^{-1/\alpha}
    +(v-r)^{-(1+d/p)/\alpha}\|\bar G_j(v,\cdot)\|_p\right]\dd v\\
  &\leqslant \Lip(f)+CD_j\left(K_1h^{1-1/\alpha}
    +h^{a-1/\alpha}\|G(r,x)\|_{q,p;[0,T]}\right).
\end{align*}
Since $a>1/\alpha$, choose $h_1\leqslant1$ so that
\begin{equation*}
  C\left(K_1h_1^{1-1/\alpha}+h_1^{a-1/\alpha}\|G(r,x)\|_{q,p;[0,T]}\right)\leqslant\tfrac12 .
\end{equation*}
For $h\leqslant h_1$, take the supremum in $r$ to obtain
\begin{equation*}
  D_j\leqslant\Lip(f)+\tfrac12D_j\quad\Longrightarrow\quad
  D_j\leqslant2\Lip(f),\qquad j\geqslant1 .
\end{equation*}
The proof is complete.
\end{proof}

Let $Z$ be c\`adl\`ag and satisfy \eqref{eq:occ} on short subintervals with a common
constant. We show that
\begin{equation}\label{eq:res}
  \lim_{j\to\infty}\E\int_0^T |\bar b_j(r,Z_r)-\bar b(r,Z_r)|\dd r=0 .
\end{equation}
Taking expectations in \eqref{eq:occ} on short subintervals and summing gives
\eqref{eq:krylov-global} for $Z$. Applying this estimate to the indicator of the
space-time null set in the growth bound gives zero occupation time for $Z$.
On $B_R^c$, the growth bounds for $\bar b_j$ and $\bar b$ give the error bound
$2K_1+|\bar G_j(r,x)-G(r,x)|+2G(r,x)$. Splitting the integral according to whether
$Z_r\in B_R$ and applying the full-interval estimate to the mixed-norm terms gives
\begin{align}
  &\E\int_0^T |\bar b_j(r,Z_r)-\bar b(r,Z_r)|\dd r
  =\E\int_0^T\bigl(\ind_{B_R}(Z_r)+\ind_{B_R^c}(Z_r)\bigr)
    |\bar b_j(r,Z_r)-\bar b(r,Z_r)|\dd r\notag\\
  &\quad\leqslant C_T\norm{\ind_{B_R}(x)(\bar b_j(r,x)-\bar b(r,x))}_{q,p;[0,T]}
  +2K_1T\Prob\!\left(\sup_{0\leqslant r\leqslant T}|Z_r|\geqslant R\right)\notag\\
  &\qquad+C_T\norm{\bar G_j(r,x)-G(r,x)}_{q,p;[0,T]}
  +2C_T\norm{\ind_{B_R^c}(x)G(r,x)}_{q,p;[0,T]} .\label{eq:res-localized}
\end{align}
Letting $j\to\infty$ in \eqref{eq:res-localized} and using \eqref{eq:frozen-local}
and \eqref{eq:frozen-envelope-limit} gives
\begin{align*}
  &\limsup_{j\to\infty}\E\int_0^T |\bar b_j(r,Z_r)-\bar b(r,Z_r)|\dd r\\
  &\quad\leqslant 2K_1T\Prob\!\left(\sup_{0\leqslant r\leqslant T}|Z_r|\geqslant R\right)
    +2C_T\norm{\ind_{B_R^c}(x)G(r,x)}_{q,p;[0,T]} .
\end{align*}
The boundedness of each c\`adl\`ag path on $[0,T]$ and the mixed-norm integrability of
$G$ give \eqref{eq:res} as $R\to\infty$.

\begin{proof}[Proof of Theorem \ref{th:unique}]
\emph{(i) Marginal stability.} Fix $T>0$. Write $b^\mu$ and $b^{\tilde\mu}$ for
the drifts frozen along the marginal flows $(\mu_r)_{r\geqslant0}$ of $X$ and
$(\tilde\mu_r)_{r\geqslant0}$ of $\tilde X$, respectively.
For $r\in[0,T]$ and $(r,x)\in D^c$, \eqref{eq:drift-growth} gives
\begin{equation*}
  |b^\mu(r,x)|\leqslant K_1+G(r,x),
  \qquad |b^{\tilde\mu}(r,x)|\leqslant K_1+G(r,x).
\end{equation*}
For $r\in[0,T]$ and $(r,x)\in D_U^c$, \eqref{eq:law} gives
\begin{equation*}
  |b^\mu(r,x)-b^{\tilde\mu}(r,x)|
  \leqslant (K_2+H(r,x))\mathbb W_1(\mu_r,\tilde\mu_r).
\end{equation*}
Since $\mathcal L^{d+1}(D\cup D_U)=0$, apply Lemma \ref{lem:occ}\textup{(i)}
on intervals of length at most one and sum to obtain
\begin{equation*}
  \E\int_0^T\ind_{D\cup D_U}(r,X_r)\dd r
  =\widetilde\E\int_0^T\ind_{D\cup D_U}(r,\tilde X_r)\dd r=0 .
\end{equation*}
Thus \eqref{eq:drift-growth} gives \eqref{eq:drift-path-pointwise} along both paths,
and \eqref{eq:sub} gives \eqref{eq:drift-path}.
Applying \eqref{eq:drift-moment-interval} on $[0,T]$ with an integer $j\geqslant\theta$
shows that both drift integrals have finite $\theta$th moments. With $\lambda,\tilde\lambda\in\Pc_\theta$
and the noise moment from \eqref{eq:moment}, \eqref{eq:sde} gives
\begin{equation*}
  \E\sup_{0\leqslant r\leqslant T}|X_r|^\theta+
  \widetilde\E\sup_{0\leqslant r\leqslant T}|\tilde X_r|^\theta<\infty .
\end{equation*}
Since $L$ has no fixed jumps and the drift integral is continuous, the dominated
convergence theorem gives
\begin{equation*}
  \lim_{u\to r}\left(\E|X_u-X_r|^\theta+\widetilde\E|\tilde X_u-\tilde X_r|^\theta\right)
    =0 .
\end{equation*}
The couplings $\Law(X_u,X_r)$ and $\Law(\tilde X_u,\tilde X_r)$ then give
\begin{equation*}
  \lim_{u\to r}\mathbb W_\theta(\mu_u,\mu_r)=0,
  \qquad \lim_{u\to r}\mathbb W_\theta(\tilde\mu_u,\tilde\mu_r)=0 .
\end{equation*}

For $0\leqslant s\leqslant t\leqslant T$, set
\begin{equation*}
  D_{s,t}:=\sup_{s\leqslant r\leqslant t}\mathbb W_1(\mu_r,\tilde\mu_r).
\end{equation*}
Assume $0<h=t-s\leqslant h_0\wedge h_1$. By \eqref{eq:drift-growth} and
\eqref{eq:sub}, Lemma \ref{lem:back} applies with $\bar b(r,x)=b^\mu(r,x)$.
For $s<v\leqslant t$, solve the backward equation \eqref{eq:back} with
\begin{equation*}
  u_j(v,x)=f(x),\qquad f\in \mathbf{C}_b^\infty(\R^d),\qquad \Lip(f)\leqslant1 .
\end{equation*}
Apply It\^o's formula to $u_j(r,X_r)$ and $u_j(r,\tilde X_r)$ on $[s,v]$. Since
$u_j$ and its spatial derivatives are bounded, the martingale terms have mean zero.
Taking expectations and using the terminal
condition and \eqref{eq:back} gives, for $X$,
\begin{equation}\label{eq:comparison-ito-x}
  \begin{aligned}
    \E\bigl[u_j(v,X_v)-u_j(s,X_s)\bigr]
    &=\mu_v(f)-\mu_s(u_j(s,\cdot))\\
    &=\E\int_s^v\big((b^\mu-\bar b_j)\cdot\nabla u_j\big)(r,X_r)\dd r.
  \end{aligned}
\end{equation}
For $\tilde X$, the same argument gives
\begin{equation}\label{eq:comparison-ito-tilde}
  \begin{aligned}
    \widetilde\E\bigl[u_j(v,\tilde X_v)-u_j(s,\tilde X_s)\bigr]
    &=\tilde\mu_v(f)-\tilde\mu_s(u_j(s,\cdot))\\
    &=\widetilde\E\int_s^v\big((b^{\tilde\mu}-\bar b_j)\cdot\nabla u_j\big)(r,\tilde
      X_r)\dd r .
  \end{aligned}
\end{equation}
By the approximation estimate \eqref{eq:res} along $X$ and $\tilde X$, the
approximation error satisfies
\begin{equation*}
  \varepsilon_j:=
  \E\int_0^T \big|b^\mu(r,X_r)-\bar b_j(r,X_r)\big|\dd r+
  \widetilde\E\int_0^T \big|b^\mu(r,\tilde X_r)-\bar b_j(r,\tilde X_r)\big|\dd r,
\end{equation*}
with $\lim_{j\to\infty}\varepsilon_j=0$. Subtract \eqref{eq:comparison-ito-tilde} from
\eqref{eq:comparison-ito-x} and write
$b^{\tilde\mu}-\bar b_j=(b^{\tilde\mu}-b^\mu)+(b^\mu-\bar b_j)$.
Use the gradient bound \eqref{eq:grad} for the initial and
approximation errors and apply the Lipschitz bound \eqref{eq:law} and the Krylov-type
estimate \eqref{eq:occ} to the drift difference along $\tilde X$, using the
mixed-norm bound on $H$ in \eqref{eq:sub}. For the test function $f$, we obtain
\begin{align*}
  |(\mu_v-\tilde\mu_v)(f)|
  &\leqslant 2\mathbb W_1(\mu_s,\tilde\mu_s)+2\varepsilon_j
    +2\widetilde\E\int_s^v\big|b^{\tilde\mu}(r,\tilde X_r)-b^\mu(r,\tilde X_r)\big|\dd r\\
  &\leqslant 2\mathbb W_1(\mu_s,\tilde\mu_s)+2\varepsilon_j
    +2D_{s,t}\left(K_2h+\widetilde\E\int_s^t H(r,\tilde X_r)\dd r\right)\\
  &\leqslant 2\mathbb W_1(\mu_s,\tilde\mu_s)+2\varepsilon_j+
    2\big(K_2h+C_0h^a\|H(r,x)\|_{q,p;[s,t]}\big)D_{s,t}.
\end{align*}

For a $1$-Lipschitz function $f$ with $f(0)=0$,
mollify its truncations at scale $1/n$ to obtain
\begin{equation*}
  f_n(x):=\int_{\R^d}\phi_n(x-y)\big((-n)\vee(f(y)\wedge n)\big)\dd y .
\end{equation*}
The mollified test functions $f_n\in\mathbf{C}_b^\infty(\R^d)$ satisfy
\begin{equation*}
  \Lip(f_n)\leqslant1,\qquad \lim_{n\to\infty}f_n(x)=f(x),
  \qquad |f_n(x)|
    \leqslant |x|+1 .
\end{equation*}
The dominated convergence theorem gives
\begin{equation*}
  \lim_{n\to\infty}\mu_v(f_n)=\mu_v(f),
  \qquad \lim_{n\to\infty}\tilde\mu_v(f_n)=\tilde\mu_v(f).
\end{equation*}
The Kantorovich--Rubinstein duality theorem then gives
\begin{equation*}
  \mathbb W_1(\mu_v,\tilde\mu_v)
    =\sup_{f\in\mathbf{C}_b^\infty(\R^d),\,\Lip(f)\leqslant1}
    |(\mu_v-\tilde\mu_v)(f)|.
\end{equation*}
Let $j\to\infty$, then take the suprema over $f$ and $v\in[s,t]$. We obtain
\begin{equation*}
  D_{s,t}\leqslant 2\mathbb W_1(\mu_s,\tilde\mu_s)+
  2\big(K_2 h+C_0h^a\|H(r,x)\|_{q,p;[0,T]}\big)D_{s,t}.
\end{equation*}
The mixed norm of $H$ is finite by \eqref{eq:sub}, so we can choose
$h_*\leqslant h_0\wedge h_1$ such that
\begin{equation*}
  2\big(K_2h_*+C_0h_*^a\|H(r,x)\|_{q,p;[0,T]}\big)\leqslant\tfrac12 .
\end{equation*}
For $t-s\leqslant h_*$, we have
\begin{equation*}
  D_{s,t}\leqslant2\mathbb W_1(\mu_s,\tilde\mu_s)+\tfrac12D_{s,t}
  \quad\Longrightarrow\quad D_{s,t}\leqslant4\mathbb W_1(\mu_s,\tilde\mu_s) .
\end{equation*}
With $n=\lceil T/h_*\rceil$ and $s_i=iT/n$, iteration gives
\begin{equation*}
  D_{s_i,s_{i+1}}\leqslant4\mathbb W_1(\mu_{s_i},\tilde\mu_{s_i})
  \leqslant4^{i+1}\mathbb W_1(\lambda,\tilde\lambda),
  \qquad 0\leqslant i\leqslant n-1 .
\end{equation*}
Since $[0,T]=\bigcup_{i=0}^{n-1}[s_i,s_{i+1}]$, we have
\begin{equation*}
  D_{0,T}=\max_{0\leqslant i\leqslant n-1}D_{s_i,s_{i+1}}
  \leqslant4^n \mathbb{W}_1(\lambda,\tilde\lambda).
\end{equation*}
This proves the stability estimate \eqref{eq:main}.

\smallskip
\noindent\emph{(ii) Uniqueness in law on path space.} If $\lambda=\tilde\lambda$,
\eqref{eq:main} gives $\mu_r=\tilde\mu_r$ for every $r\geqslant0$. Hence
$b^\mu(r,\cdot)=b^{\tilde\mu}(r,\cdot)$ for every $r\geqslant0$. We identify the
joint laws by induction on the number of times. The case $k=1$ follows from
part \textup{(i)}. For the induction step, fix $0\leqslant t_1<\cdots<t_k=s<v\leqslant T$
and assume
\begin{equation*}
  \Law(X_{t_1},\ldots,X_{t_k})=\Law(\tilde X_{t_1},\ldots,\tilde X_{t_k}).
\end{equation*}
Fix a Borel set $A\subset(\R^d)^k$. For $r\geqslant s$ and Borel
$B\subset\R^d$, define the finite measures by
\begin{equation*}
  \Gamma_r(B):=\Prob\big((X_{t_1},\ldots,X_{t_k})\in A,\,X_r\in B\big)
\end{equation*}
and
\begin{equation*}
  \tilde\Gamma_r(B):=\widetilde\Prob\big((\tilde X_{t_1},\ldots,\tilde X_{t_k})\in A,\,
    \tilde X_r\in B\big).
\end{equation*}
Since $s=t_k$, the induction hypothesis gives
\begin{align*}
  \Gamma_s(B)
  &=\Prob\big((X_{t_1},\ldots,X_{t_k})\in A,\,X_{t_k}\in B\big)\\
  &=\widetilde\Prob\big((\tilde X_{t_1},\ldots,\tilde X_{t_k})\in A,\,\tilde X_{t_k}\in
    B\big)
    =\tilde\Gamma_s(B).
\end{align*}
Since $B$ is arbitrary, $\Gamma_s=\tilde\Gamma_s$.

Take a partition $s=r_0<\cdots<r_N=v$ of mesh at most $h_*$. For
$0\leqslant\ell<N$ and $f\in\mathbf{C}_c^\infty(\R^d)$, solve
\eqref{eq:back} with
terminal value $u_j(r_{\ell+1},x)=f(x)$. Set
\begin{equation*}
  Z:=\ind_A(X_{t_1},\ldots,X_{t_k}),
  \qquad \tilde Z:=\ind_A(\tilde X_{t_1},\ldots,\tilde X_{t_k}).
\end{equation*}
Since $t_1<\cdots<t_k=s\leqslant r_\ell$, $Z$ and $\tilde Z$ are measurable
at $r_\ell$ in their respective filtrations. Let $\mathcal{M}$ be the martingale
term in It\^o's formula for
$u_j(r,X_r)$ on $[r_\ell,r_{\ell+1}]$, i.e.,
\begin{align*}
  \mathcal{M}_r
  &=\int_{r_\ell}^r\nabla_xu_j(w,X_{w-})\cdot\dd L_w^{\mathrm c}\\
  &\quad+\int_{r_\ell}^r\int_{\R^d\setminus\{0\}}
  \bigl[u_j(w,X_{w-}+z)-u_j(w,X_{w-})\bigr]
  \bigl(\mathcal{N}(\dd w,\dd z)-\dd w\,\nu(\dd z)\bigr).
\end{align*}
Both integrals are square integrable by boundedness of $u_j$ and $\nabla_xu_j$, as
in Lemma \ref{lem:occ}\textup{(i)}. Thus
\begin{equation*}
  \E[Z(\mathcal{M}_{r_{\ell+1}}-\mathcal{M}_{r_\ell})]
  =\E\big[Z\,\E(\mathcal{M}_{r_{\ell+1}}-\mathcal{M}_{r_\ell}\mid\F_{r_\ell})\big]=0 .
\end{equation*}
Conditioning at $r_\ell$ also removes the martingale increment multiplied by
$\tilde Z$. Applying It\^o's formula to $u_j(r,X_r)$ and $u_j(r,\tilde X_r)$,
multiplying the two identities by $Z$ and $\tilde Z$, respectively, and taking
expectations, we have
\begin{gather}
  \Gamma_{r_{\ell+1}}(f)-\Gamma_{r_\ell}(u_j(r_\ell,\cdot))
  =\E\left[Z\int_{r_\ell}^{r_{\ell+1}}
    \big((b^\mu-\bar b_j)\cdot\nabla u_j\big)(r,X_r)\dd r\right],
  \label{eq:past-ito-x}\\
  \shortintertext{and}
  \tilde\Gamma_{r_{\ell+1}}(f)-\tilde\Gamma_{r_\ell}(u_j(r_\ell,\cdot))
  =\widetilde\E\left[\tilde Z\int_{r_\ell}^{r_{\ell+1}}
    \big((b^\mu-\bar b_j)\cdot\nabla u_j\big)(r,\tilde X_r)\dd r\right].
  \label{eq:past-ito-tilde}
\end{gather}
Subtracting \eqref{eq:past-ito-tilde} from \eqref{eq:past-ito-x} gives
\begin{align}
  (\Gamma_{r_{\ell+1}}-\tilde\Gamma_{r_{\ell+1}})(f)
  &=\Gamma_{r_\ell}(u_j(r_\ell,\cdot))-\tilde\Gamma_{r_\ell}(u_j(r_\ell,\cdot))\notag\\
  &\quad+\E\left[Z\int_{r_\ell}^{r_{\ell+1}}
    \big((b^\mu-\bar b_j)\cdot\nabla u_j\big)(r,X_r)\dd r\right]\notag\\
  &\quad-\widetilde\E\left[\tilde Z\int_{r_\ell}^{r_{\ell+1}}
    \big((b^\mu-\bar b_j)\cdot\nabla u_j\big)(r,\tilde X_r)\dd r\right].
  \label{eq:past-ito-difference}
\end{align}
If $\Gamma_{r_\ell}=\tilde\Gamma_{r_\ell}$, the two integrals of
$u_j(r_\ell,\cdot)$ in \eqref{eq:past-ito-difference} cancel. Since
$0\leqslant Z,\tilde Z\leqslant1$, \eqref{eq:grad} gives
\begin{equation*}
  |(\Gamma_{r_{\ell+1}}-\tilde\Gamma_{r_{\ell+1}})(f)|
  \leqslant 2\Lip(f)\varepsilon_j.
\end{equation*}
Here $\varepsilon_j$ is the approximation error on $[0,T]$ defined in part \textup{(i)}.
By \eqref{eq:res}, $\varepsilon_j\to0$, so
$(\Gamma_{r_{\ell+1}}-\tilde\Gamma_{r_{\ell+1}})(f)=0$ for every
$f\in\mathbf{C}_c^\infty(\R^d)$. Since $\mathbf{C}_c^\infty(\R^d)$ determines finite
measures, we have
\begin{equation}\label{eq:past-measure-induction}
  \Gamma_{r_\ell}=\tilde\Gamma_{r_\ell}
  \quad\Longrightarrow\quad
  \Gamma_{r_{\ell+1}}=\tilde\Gamma_{r_{\ell+1}},\qquad 0\leqslant\ell<N.
\end{equation}
Keeping $Z,\tilde Z$ fixed, start from $\Gamma_s=\tilde\Gamma_s$ and apply
\eqref{eq:past-measure-induction} successively on $[r_\ell,r_{\ell+1}]$ to obtain
$\Gamma_v=\tilde\Gamma_v$. For Borel $A\subset(\R^d)^k$ and $B\subset\R^d$,
\begin{align*}
  \Prob\big((X_{t_1},\ldots,X_{t_k})\in A,\,X_v\in B\big)
  &=\Gamma_v(B)=\tilde\Gamma_v(B)\\
  &=\widetilde\Prob\big((\tilde X_{t_1},\ldots,\tilde X_{t_k})\in A,\,\tilde X_v\in B\big).
\end{align*}
Equality of all finite-dimensional distributions identifies the path laws, since the
rational coordinate maps generate the Borel $\sigma$-algebra on
$D([0,\infty);\R^d)$. In particular,
\begin{equation*}
  \Law(X)=\Law(\tilde X).
\end{equation*}
Existence of a weak solution follows from Theorem \ref{th:exist}.
\end{proof}

\subsection{The critical case}\label{subsec:critical}
Let $I\subset\R$ be a time interval and $1<p,q<\infty$. For a function $f$ on
$I\times\R^d$, set $F(r):=\|f(r,\cdot)\|_p$.
The decreasing rearrangement of $F$ on $I$ is
\begin{equation}\label{eq:decreasing-rearrangement}
  F_I^*(y):=\inf\{\lambda\geqslant0:|\{r\in I:F(r)>\lambda\}|\leqslant y\},
  \qquad y>0.
\end{equation}
Using Lorentz's rearrangement formula \cite[Eq.~(1.1)]{Lorentz1951}, define the mixed norm by
\begin{equation}\label{eq:lorentzspace}
  \norm{f}_{L^{q,1}(I;L^p(\R^d))}:=\int_0^{|I|} y^{1/q-1}F_I^*(y)\dd y,
\end{equation}
and the corresponding space by
\begin{equation}\label{eq:mixed-lorentz-space}
  L^{q,1}(I;L^p(\R^d)):=\{f:\norm{f}_{L^{q,1}(I;L^p(\R^d))}<\infty\}.
\end{equation}
Extend $f$ by zero outside $I$ and set, for $h>0$,
\begin{equation}\label{eq:lorentz-modulus}
  \omega_f(h)
  :=\sup_{J\text{ an interval in }\R,\ |J|\leqslant h}
    \norm{f}_{L^{q,1}(J;L^p(\R^d))}.
\end{equation}
Let $I=[0,T]$ and $f\in L^{q,1}([0,T];L^p(\R^d))$. For any interval $J$ and
$\lambda\geqslant0$, zero extension gives
$\{r\in J:F(r)>\lambda\}\subseteq\{r\in[0,T]:F(r)>\lambda\}$.
Thus \eqref{eq:decreasing-rearrangement} gives
$F_J^*(y)\leqslant F_{[0,T]}^*(y)$. By \eqref{eq:mixed-lorentz-space}
and \eqref{eq:lorentzspace}, $y^{1/q-1}F_{[0,T]}^*(y)$ is integrable on $(0,T)$.
By \eqref{eq:lorentz-modulus},
\begin{equation}\label{eq:lorentz-modulus-limit}
  0\leqslant\omega_f(h)\leqslant\int_0^{h\wedge T} y^{1/q-1}F_{[0,T]}^*(y)\dd y,
  \qquad
  \lim_{h\downarrow0}\omega_f(h)=0.
\end{equation}
For additive Brownian noise, Nam \cite[Propositions 3.2 and 3.9]{Nam} uses time Lorentz
norms at $d/p+2/q=2$ for occupation integrals and at $d/p+2/q=1$ for Kolmogorov
gradient estimates.
Here the $L^{q,1}(I)$ time norm controls the time kernel in the Krylov-type and
backward gradient estimates.

\begin{theorem}\label{th:critical}
Suppose that \assumptionlabel{N} holds and that
\begin{equation}\label{eq:critical}
  d/p+\alpha/q=\alpha-1,\qquad 1<p,q<\infty .
\end{equation}
Assume \assumptionlabel{E} with $G$ in the space specified by the critical case of
\eqref{eq:sub} on each finite time horizon.

\smallskip
\noindent\textup{(i)} For every $\lambda\in\Pc_\theta$, there exists a global weak
solution of DDSDE \eqref{eq:sde} with initial law $\lambda$ as in
Definition \ref{def:weak-solution}.
For every weak solution, the marginal flow is continuous in $\mathbb W_\theta$
and $\mu_t$ has a density $\rho_t$ for every $t>0$. For every $T>0$,
\begin{equation}\label{eq:critical-density}
  \|\rho_t\|_{p'}\leqslant C_T t^{-d/(\alpha p)},\qquad 0<t\leqslant T .
\end{equation}
The constant $C_T$ depends only on $T,d,\alpha,p,q,M_T,K_1$ and $\omega_G$
on this horizon.

\noindent\textup{(ii)} Suppose further that \assumptionlabel{U} holds with $H$ in the
space specified by the critical case of \eqref{eq:sub} on each finite time horizon. Any
two weak solutions with initial laws $\lambda,\tilde\lambda \in\Pc_\theta$ satisfy
\eqref{eq:main}. In particular, for each initial law the weak solution is unique in law
on $D([0,\infty);\R^d)$. The constant $C_T$ depends only on
$T,d,\alpha,p,q,M_T,K_1,K_2$, the Lorentz norms
of $G,H$ on $[0,T]$, and $\omega_G$.
\end{theorem}
\begin{proof}
Fix $T>0$ and $I=[s,t]\subset[0,T]$, with $0<h=t-s\leqslant1$.
The construction and comparison follow Sections \ref{subsec:construction}
and \ref{subsec:comparison}, respectively. We establish the estimates in the mixed
Lorentz norm and derive the density bound used to identify the limiting drift.

\smallskip
\noindent\textup{(i)} We construct a weak solution with a continuous marginal flow and prove
\eqref{eq:critical-density} for this solution. At the end of the proof, we use uniqueness
for the equation with the marginal flow held fixed to obtain both conclusions for
every weak solution.

\smallskip
\noindent\emph{Step 1. Approximation in the mixed Lorentz norm.} To prove order continuity
of the norm on $L^{q,1}(I;L^p(\R^d))$, set $F_n(r):=\norm{f_n(r,\cdot)}_p$
and suppose that
\begin{equation*}
  \lim_{n\to\infty}F_n(r)=0\quad\text{for a.e. }r\in I,\qquad
  0\leqslant F_n(r)\leqslant F(r),\qquad F\in L^{q,1}(I).
\end{equation*}
Fix $y>0$ and $\varepsilon>0$. The dominated convergence theorem gives
\begin{equation*}
  \lim_{n\to\infty}|\{r\in I:F_n(r)>\varepsilon\}|=0.
\end{equation*}
For all large $n$, $|\{r\in I:F_n(r)>\varepsilon\}|\leqslant y$.
Applying \eqref{eq:decreasing-rearrangement} with $F_n$ in place of $F$ gives
\begin{equation*}
  0\leqslant F_{n,I}^*(y)\leqslant\varepsilon.
\end{equation*}
Since $\varepsilon>0$ is arbitrary,
$\lim_{n\to\infty}F_{n,I}^*(y)=0$. Since $F_n(r)\leqslant F(r)$ for a.e.\ $r\in I$,
the inclusion
\begin{equation*}
  \{r\in I:F_n(r)>\lambda\}\subseteq\{r\in I:F(r)>\lambda\}
\end{equation*}
holds up to a Lebesgue null set for every $\lambda\geqslant0$.
For $y>0$, the inclusion of the level sets gives
\begin{equation*}
  \bigl\{\lambda\geqslant0:|\{r\in I:F(r)>\lambda\}|\leqslant y\bigr\}
  \subseteq
  \bigl\{\lambda\geqslant0:|\{r\in I:F_n(r)>\lambda\}|\leqslant y\bigr\}.
\end{equation*}
Taking infima as in \eqref{eq:decreasing-rearrangement} yields
\begin{equation*}
  F_{n,I}^*(y)\leqslant F_I^*(y).
\end{equation*}
By \eqref{eq:lorentzspace}, $y^{1/q-1}F_I^*(y)$ is integrable. The dominated
convergence theorem now gives
\begin{equation*}
  \lim_{n\to\infty}\norm{f_n(r,x)}_{L^{q,1}(I;L^p(\R^d))}
  =\lim_{n\to\infty}\int_0^{|I|} y^{1/q-1}F_{n,I}^*(y)\dd y=0 .
\end{equation*}
For $f\in L^{q,1}(I;L^p(\R^d))$ and $n>2/(t-s)$, set
\begin{equation*}
  g_n(r,x):=f(r,x)\ind_{\{|f(r,x)|\leqslant n\}}
  \ind_{[s+1/n,t-1/n]}(r)\ind_{B_n}(x).
\end{equation*}
For a.e.\ $r\in I$, the cutoffs give $\lim_{n\to\infty}g_n(r,x)=f(r,x)$
for a.e.\ $x$ and $|f(r,x)-g_n(r,x)|^p\leqslant |f(r,x)|^p$.
The dominated convergence theorem in $x$ gives
\begin{equation*}
  \lim_{n\to\infty}\|f(r,\cdot)-g_n(r,\cdot)\|_p=0,
  \qquad \|f(r,\cdot)-g_n(r,\cdot)\|_p\leqslant F(r).
\end{equation*}
Order continuity applied to $f-g_n$ yields
\begin{equation*}
  \lim_{n\to\infty}\norm{(f-g_n)(r,x)}_{L^{q,1}(I;L^p(\R^d))}=0.
\end{equation*}
Let $q_0\in(1,\infty)$ and $q_0':=q_0/(q_0-1)$. The weight $y^{1/q-1}$ belongs to
$L^{q_0'}(0,|I|)$ exactly when
\begin{equation*}
  1+(1/q-1)q_0'=q_0'(1/q-1/q_0)>0,
\end{equation*}
that is, when $q_0>q$. For such $q_0$, direct integration gives
\begin{equation*}
  \left(\int_0^{|I|} y^{(1/q-1)q_0'}\dd y\right)^{1/q_0'}
  =\frac{|I|^{1/q-1/q_0}}{\big[q_0'(1/q-1/q_0)\big]^{1/q_0'}}
  =: C_{q,q_0}|I|^{1/q-1/q_0}.
\end{equation*}
By equimeasurability,
\begin{equation*}
  \|F_I^*\|_{L^{q_0}(0,|I|)}=\|F\|_{L^{q_0}(I)}.
\end{equation*}
H\"older's inequality with exponents $q_0,q_0'$ then gives
\begin{align}
  \norm{f(r,x)}_{L^{q,1}(I;L^p(\R^d))}
  &\leqslant\|F_I^*\|_{L^{q_0}(0,|I|)}
    \left(\int_0^{|I|} y^{(1/q-1)q_0'}\dd y\right)^{1/q_0'}\notag\\
  &= C_{q,q_0}|I|^{1/q-1/q_0}\|f(r,x)\|_{q_0,p;I}.\label{eq:mixed-lorentz-holder}
\end{align}
Fix $n$ and mollify the zero extension of $g_n$ at scales $1/j$ in space
and time to obtain $\psi_j\in\mathbf C_c^\infty(\R\times\R^d)$. Since
$\lim_{j\to\infty}\norm{(\psi_j-g_n)(r,x)}_{q_0,p;I}=0$, \eqref{eq:mixed-lorentz-holder} gives
\begin{equation*}
  \lim_{j\to\infty}\norm{(\psi_j-g_n)(r,x)}_{L^{q,1}(I;L^p(\R^d))}
  \leqslant C_{q,q_0}|I|^{1/q-1/q_0}
    \lim_{j\to\infty}\norm{(\psi_j-g_n)(r,x)}_{q_0,p;I}=0.
\end{equation*}
Choosing $j$ for each $n$ and using the triangle inequality gives smooth
approximation of $f$ in $L^{q,1}(I;L^p(\R^d))$. If $f\geqslant0$, truncation and
convolution with a nonnegative smooth kernel preserve nonnegativity. Since convergence
in the mixed Lorentz norm implies convergence in $L^1(I\times B_m)$ for each integer
$m\geqslant1$, a diagonal subsequence converges to $f$ for
$\mathrm{d}r\,\mathrm{d}x$-a.e.\ $(r,x)\in I\times\R^d$.

For $I=\R$, the integral in \eqref{eq:lorentzspace} has upper limit $\infty$.
For $F\in L^{q,1}(\R)$ and $\varepsilon>0$, \eqref{eq:decreasing-rearrangement}
gives $F_{\R}^*(y)\geqslant\varepsilon$ for
$0<y<|\{r\in\R:F(r)>\varepsilon\}|$. Integrating over this range gives
\begin{equation*}
  q\varepsilon\,|\{r\in\R:F(r)>\varepsilon\}|^{1/q}
  \leqslant\int_0^\infty y^{1/q-1}F_{\R}^*(y)\dd y
  =\|F\|_{L^{q,1}(\R)}<\infty.
\end{equation*}
If $F_n\to0$ a.e. and $0\leqslant F_n\leqslant F$, then
$\ind_{\{F_n>\varepsilon\}}\leqslant\ind_{\{F>\varepsilon\}}$ a.e.
The latter indicator is integrable by the estimate above, so the dominated
convergence argument at the start of Step 1 gives order continuity on $\R$.
For $f\in L^{q,1}(\R;L^p(\R^d))$, order continuity gives
\begin{equation*}
  \lim_{m\to\infty}\norm{\ind_{\{|r|>m\}}f(r,x)}_{L^{q,1}(\R;L^p(\R^d))}=0,
\end{equation*}
since the spatial norms of the discarded tails are $\ind_{\{|r|>m\}}F(r)$.
The approximation on bounded intervals applies to $I=[-m,m]$. Choose $1/j<1/n$ so
the mollifications of $g_n$ stay inside $I$ and the norm of the approximation
error on $\R$ equals its norm on $I$. This gives density of
$\mathbf C_c^\infty(\R\times\R^d)$ in $L^{q,1}(\R;L^p(\R^d))$.

Lebesgue measure is translation invariant, so time and space translations preserve
the mixed norm. For $\psi\in\mathbf C_c^\infty(\R\times\R^d)$ and $|v|+|y|\leqslant1$,
the translates $\psi(\cdot-v,\cdot-y)$ have support in a common bounded set $I\times B_R$.
The dominated convergence theorem gives
\begin{equation*}
  \lim_{(v,y)\to(0,0)}\|\psi(\cdot-v,\cdot-y)-\psi\|_{L^{q_0}(I;L^p(\R^d))}=0.
\end{equation*}
Both functions vanish outside $I$ in time, so \eqref{eq:mixed-lorentz-holder} gives
convergence in $L^{q,1}(\R;L^p(\R^d))$.

For $f\in L^{q,1}(\R;L^p(\R^d))$ and $\varepsilon>0$, choose
$\psi\in\mathbf C_c^\infty(\R\times\R^d)$ with
$\norm{f-\psi}_{L^{q,1}(\R;L^p(\R^d))}<\varepsilon$.
The triangle inequality and translation invariance give
\begin{equation*}
  \norm{f(\cdot-v,\cdot-y)-f}_{L^{q,1}(\R;L^p(\R^d))}
  \leqslant 2\norm{f-\psi}_{L^{q,1}(\R;L^p(\R^d))}
    +\norm{\psi(\cdot-v,\cdot-y)-\psi}_{L^{q,1}(\R;L^p(\R^d))}.
\end{equation*}
As $(v,y)\to(0,0)$, the last term tends to zero, so the limit superior is at most
$2\varepsilon$. Letting $\varepsilon\downarrow0$ gives translation continuity for $f$.

For the mollifiers $\zeta_j$ in \eqref{eq:space-time-mollifier},
Minkowski's inequality gives
\begin{equation*}
  \norm{(\zeta_j*f)(r,x)-f(r,x)}_{L^{q,1}(\R;L^p(\R^d))}
  \leqslant\int_{\R\times\R^d}\zeta_j(v,y)
    \norm{f(\cdot-v,\cdot-y)-f(\cdot,\cdot)}_{L^{q,1}(\R;L^p(\R^d))}\dd v\mathrm{d}y .
\end{equation*}
By \eqref{eq:space-time-mollifier}, $\zeta_j(v,y)=0$ for $v^2+|y|^2\geqslant j^{-2}$,
so translation continuity gives
\begin{equation*}
  \lim_{j\to\infty}\norm{(\zeta_j*f)(r,x)-f(r,x)}_{L^{q,1}(\R;L^p(\R^d))}=0.
\end{equation*}
For the spatial mollifiers $\phi_n$ in \eqref{eq:spatial-mollifier}, the same argument
with $v=0$ gives
\begin{equation*}
  \lim_{n\to\infty}\norm{(\phi_n*_{x}f)(r,x)-f(r,x)}_{L^{q,1}(\R;L^p(\R^d))}=0.
\end{equation*}

\smallskip
\noindent\emph{Step 2. Krylov-type and drift moment estimates.} In the critical case
\eqref{eq:critical}, we have
\begin{equation*}
  \frac{1+d/p}{\alpha}=\frac1{q'},\qquad
  \frac d{\alpha p}=\frac1{q'}-\frac1\alpha .
\end{equation*}
For $s\leqslant r<t$, put
\begin{equation*}
  K_r(w)=
  \begin{cases}(w-r)^{-1/q'},&r<w<t,\\0,&\text{otherwise},\end{cases}.
\end{equation*}
By \eqref{eq:decreasing-rearrangement}, shifting $K_r$ from $(r,t)$
to $(0,t-r)$ gives its decreasing rearrangement
\begin{equation*}
  K_r^*(y)=y^{-1/q'}\ind_{(0,t-r)}(y).
\end{equation*}
The Hardy--Littlewood rearrangement inequality \cite[Theorem 378]{HardyLittlewoodPolya1952}
and \eqref{eq:lorentzspace} give
\begin{equation*}
  \int_r^t (w-r)^{-1/q'}F(w)\dd w
  \leqslant\int_0^{t-r}y^{-1/q'}F_I^*(y)\dd y
  \leqslant \norm{f(r,x)}_{L^{q,1}(I;L^p(\R^d))}.
\end{equation*}
For $f\in \mathbf{C}_c^\infty(\R\times\R^d)$, let $u_f$ be the semigroup solution of
the backward equation \eqref{eq:krylov-backward} on $I=[s,t]$. The gradient bound in
\eqref{eq:heat} gives
\begin{equation*}
  \|\nabla u_f(r,\cdot)\|_\infty
  \leqslant C\int_r^t(w-r)^{-1/q'}F(w)\dd w\leqslant C \norm{f(r,x)}_{L^{q,1}(I;L^p(\R^d))},
\end{equation*}
and the semigroup bound gives
\begin{equation*}
  \|u_f(r,\cdot)\|_\infty
  \leqslant C\int_r^t(w-r)^{1/\alpha}(w-r)^{-1/q'}F(w)\dd w
  \leqslant C h^{1/\alpha}\norm{f(r,x)}_{L^{q,1}(I;L^p(\R^d))}.
\end{equation*}

For $X$ as in \eqref{eq:add} with drift $v$, set
\begin{equation*}
  \tau_m:=\inf\left\{u\in[s,t]:\int_s^u|v_r|\dd r\geqslant m\right\}\wedge t .
\end{equation*}
It\^o's formula for $u_f$ gives
\begin{align*}
  \E_s\int_s^{\tau_m}f(r,X_r)\dd r
  &=u_f(s,X_s)-\E_s u_f(\tau_m,X_{\tau_m})
    +\E_s\int_s^{\tau_m} v_r\cdot\nabla u_f(r,X_r)\dd r\\
  &\leqslant C \norm{f(r,x)}_{L^{q,1}(I;L^p(\R^d))}\left(h^{1/\alpha}
    +\E_s\int_s^{\tau_m}|v_r|\dd r\right).
\end{align*}
By \eqref{eq:critical}, $d/p+\alpha/q_0<\alpha-1$ for any $q_0>q$. For a Borel set
$E\subset I\times\R^d$ with $|E|=0$, $\norm{\ind_E}_{q_0,p;I}=0$.
Since $\int_s^{\tau_m}|v_r|\dd r\leqslant m$ almost surely,
\eqref{eq:stop} with $q_0$ in place of $q$ gives
\begin{equation*}
  \E\int_s^{\tau_m}\ind_E(r,X_r)\dd r=0 .
\end{equation*}
For nonnegative Borel $f$ with $\norm{f(r,x)}_{L^{q,1}(I;L^p(\R^d))}<\infty$, choose
nonnegative $f_n\in\mathbf C_c^\infty(\R\times\R^d)$ converging to $f$ for
$\mathrm{d}r\,\mathrm{d}x$-a.e.\ $(r,x)\in I\times\R^d$ and satisfying
\begin{equation*}
  \lim_{n\to\infty}\norm{f_n(r,x)-f(r,x)}_{L^{q,1}(I;L^p(\R^d))}=0.
\end{equation*}
Taking $E$ to be the set where $f_n(r,x)$ fails to converge to $f(r,x)$ gives
\begin{equation*}
  \lim_{n\to\infty}f_n(r,X_r(\omega))=f(r,X_r(\omega))
  \quad\text{for }\dd r\mathrm{d}\Prob\text{-a.e.\ }(r,\omega)
  \text{ with }s\leqslant r\leqslant\tau_m(\omega).
\end{equation*}
For $B\in\F_s$, Fatou's lemma therefore yields
\begin{align*}
  \E\left[\ind_B\int_s^{\tau_m}f(r,X_r)\dd r\right]
  &\leqslant\liminf_{n\to\infty}\E\left[\ind_B\int_s^{\tau_m}f_n(r,X_r)\dd r\right]\\
  &\leqslant C \norm{f(r,x)}_{L^{q,1}(I;L^p(\R^d))}\left(h^{1/\alpha}\Prob(B)
    +\E\left[\ind_B\int_s^{\tau_m}|v_r|\dd r\right]\right).
\end{align*}
The second inequality above uses convergence in the mixed Lorentz norm.
Since $B\in\F_s$ is arbitrary, for nonnegative Borel $f$ we have
\begin{equation}\label{eq:lorentz-stopped}
  \E_s\int_s^{\tau_m}f(r,X_r)\dd r
  \leqslant C \norm{f(r,x)}_{L^{q,1}(I;L^p(\R^d))}\left(h^{1/\alpha}
    +\E_s\int_s^{\tau_m}|v_r|\dd r\right).
\end{equation}

Suppose that $|v_r|\leqslant K_1+\bar G(r,X_r)$
$\mathrm{d}r\mathrm{d}\Prob$-a.e. for a nonnegative Borel
$\bar G\in L^{q,1}(I;L^p(\R^d))$. Taking $f=\bar G$ in
\eqref{eq:lorentz-stopped} gives
\begin{align}
  \E_s\int_s^{\tau_m}|v_r|\dd r
  &\leqslant K_1h+\E_s\int_s^{\tau_m}\bar G(r,X_r)\dd r\notag\\
  &\leqslant K_1h+C\norm{\bar G(r,x)}_{L^{q,1}(I;L^p(\R^d))}
  \left(h^{1/\alpha}+\E_s\int_s^{\tau_m}|v_r|\dd r\right).\label{eq:stopped-drift-lorentz}
\end{align}
For $G_n=\phi_n*_{x}G$ as in Section \ref{subsec:construction},
Minkowski's inequality and \eqref{eq:lorentz-modulus} give
\begin{equation*}
  \norm{G_n(r,x)}_{L^{q,1}(I;L^p(\R^d))}\leqslant \norm{G(r,x)}_{L^{q,1}(I;L^p(\R^d))}
    \leqslant\omega_G(h).
\end{equation*}
Since $G$ belongs to the critical space in \eqref{eq:sub}, \eqref{eq:lorentz-modulus-limit}
allows us to choose $0<h_0\leqslant1$ with $C\omega_G(h_0)\leqslant1/2$.
For $h\leqslant h_0$ and $\|\bar G(r,x)\|_{L^{q,1}(I;L^p(\R^d))}\leqslant\omega_G(h)$,
use $\omega_G(h)\leqslant\omega_G(h_0)$ to absorb the stopped drift term on the
right-hand side of \eqref{eq:stopped-drift-lorentz}. This gives
\begin{equation*}
  \E_s\int_s^{\tau_m}|v_r|\dd r
  \leqslant2K_1h+2C h^{1/\alpha}\norm{\bar G(r,x)}_{L^{q,1}(I;L^p(\R^d))}\leqslant C_0 h^{1/\alpha}.
\end{equation*}
For $\bar G=G$ and $\bar G=G_n$, the bound is uniform in $s,n,m$ and the initial
law. Insert the bound into \eqref{eq:lorentz-stopped}. The conditional monotone
convergence theorem as $m\to\infty$ gives, after enlarging $C_0$, for $f\geqslant0$,
\begin{equation}\label{eq:lorocc}
  \E_s\int_s^t f(r,X_r)\dd r\leqslant C_0 h^{1/\alpha}\norm{f(r,x)}_{L^{q,1}(I;L^p(\R^d))}.
\end{equation}
On $[r,t]$, the mixed Lorentz norm of $\bar G$ is still at most
$\omega_G(h_0)$. Thus \eqref{eq:stopped-drift-lorentz}, with the stopping time
starting at $r$, gives the first-moment bound with the same $C_0$.
Conditional monotone convergence as $m\to\infty$ gives
\begin{equation*}
  \E_r\int_r^t |v_w|\dd w\leqslant C_0(t-r)^{1/\alpha}.
\end{equation*}
The induction argument of Lemma \ref{lem:occ}\textup{(ii)} then gives
\begin{equation}\label{eq:lorentz-moments}
  \E_s\left(\int_s^t |v_r|\dd r\right)^k
  \leqslant k!(C_0 h^{1/\alpha})^k,\qquad k=1,2,\ldots .
\end{equation}

\smallskip
\noindent\emph{Step 3. Construction of a weak solution.} Construct $X^n,A^n$ as in
Step 1 of Section \ref{subsec:construction}, with $A^n$ given by \eqref{eq:approx}.
By \eqref{eq:regularized-growth}, the drift of $X^n$ satisfies
\eqref{eq:drift-path-pointwise} with $K_1,G_n$. Fix an integer $k>(\alpha\vee\theta)$.
Partition $[s,t]$ into $\lceil T/h_0\rceil$ equal intervals, with $h_0$ chosen
above. Use the Jensen step in \eqref{eq:drift-moment-interval} and apply
\eqref{eq:lorentz-moments} on each interval to obtain
\begin{equation*}
  \sup_{n\geqslant1}
  \E\left(\int_s^t\big|b_n(r,X_r^n,\mu_{k_n(r)}^n)\big|\dd r\right)^k
  \leqslant C_{k,T}|t-s|^{k/\alpha},\qquad 0\leqslant s<t\leqslant T .
\end{equation*}
The same bound holds for $\E|A_t^n-A_s^n|^k$. Since $k/\alpha>1$ and $A_0^n=0$,
Kolmogorov's criterion gives tightness of $A^n$ on $[0,T]$.
For $[s,t]=[0,T]$, the bound with $k>\theta$ combines with
\eqref{eq:approx-path-moment} to give \eqref{eq:ui}. The Skorokhod construction in
Step 2 of Section \ref{subsec:construction} then gives $X=\xi+A+L$, \eqref{eq:grid}, and
$\mathbb W_\theta$-continuity of $\mu$. The cylinder argument in Step 3 of
Section \ref{subsec:construction} gives independence of the future increments of $L$
from the limiting filtration.

To prove the density bound \eqref{eq:critical-density}, fix $0\leqslant s<s+h\leqslant T$
with $h\leqslant h_0$, and put $\beta=d/(\alpha p)$. For $s<u\leqslant s+h$ and
$f\in\mathbf C_c^\infty(\R^d)$, apply It\^o's formula to $(P_{u-r}f)(X_r^n)$ on
the original probability space. As in the derivation of \eqref{eq:density-duhamel},
this gives the Duhamel formula on $[s,u]$ with initial law $\mu_s^n$.
The drift in \eqref{eq:approx} is bounded by $n$, and the time exponent in
\eqref{eq:density-gradient-lp} is $(1+d/p)/\alpha=1/q'<1$ by \eqref{eq:critical}.
Thus $\mu_u^n$ has a density $\rho_u^n$ and Minkowski's inequality gives
\begin{equation*}
  \|\rho_u^n(\cdot)\|_{p'}\leqslant \|p_{u-s}(\cdot)\|_{p'}
  +n\int_s^u\|\nabla p_{u-r}(\cdot)\|_{p'}\dd r
  \leqslant C(u-s)^{-\beta}+Cn(u-s)^{1/q}.
\end{equation*}
Choose smooth compactly supported test functions $(f_k)$ in $L^p(\R^d)$ that
form a countable dense subset of its unit ball. For $s<r\leqslant s+h$,
\begin{equation*}
  \|\rho_r^n(\cdot)\|_{p'}=\sup_k|\mu_r^n(f_k)|.
\end{equation*}
The right-hand side is Borel in $r$ by joint measurability of $X^n$.
The regularized growth bound \eqref{eq:regularized-growth}, unit mass of
$\rho_r^n$, and H\"older's inequality in space give
\begin{align*}
  \|\rho_u^n(\cdot)\|_{p'}
  &\leqslant C(u-s)^{-\beta}+CK_1(u-s)^{1/q}\\
  &\quad+C\int_s^u (u-r)^{-1/q'}\|G_n(r,\cdot)\|_p\|\rho_r^n(\cdot)\|_{p'}\dd r.
\end{align*}
For simplicity, write $M_n:=\sup_{s<u\leqslant s+h}(u-s)^\beta
\|\rho_u^n(\cdot)\|_{p'}$. The bound using $|b_n|\leqslant n$ gives $M_n<\infty$
for each $n$. Multiply by $(u-s)^\beta$ and use
$\|\rho_r^n(\cdot)\|_{p'}\leqslant M_n(r-s)^{-\beta}$.
By \eqref{eq:critical}, $\beta=1/q'-1/\alpha<1/q'$. Splitting at $(s+u)/2$ gives
\begin{equation*}
  \frac{(u-s)^\beta}{(u-r)^{1/q'}(r-s)^\beta}
  \leqslant
  \begin{cases}
    2^{1/q'}(r-s)^{-1/q'}, & s<r\leqslant(s+u)/2,\\
    2^\beta(u-r)^{-1/q'}, & (s+u)/2<r<u.
  \end{cases}
\end{equation*}
On $(s,u)$, the kernels $(r-s)^{-1/q'}$ and $(u-r)^{-1/q'}$ have the same
decreasing rearrangement $y^{-1/q'}$ for $0<y<u-s$.
Apply the Hardy--Littlewood rearrangement inequality \cite[Theorem 378]{HardyLittlewoodPolya1952}
with the norm in \eqref{eq:lorentzspace} and use \eqref{eq:lorentz-modulus} on $[s,u]$.
Then
\begin{align*}
  &\int_s^u \big[(r-s)^{-1/q'}+(u-r)^{-1/q'}\big]\|G_n(r,\cdot)\|_p\dd r\\
  &\quad\leqslant 2\norm{G_n(r,x)}_{L^{q,1}([s,u];L^p(\R^d))}
    \leqslant 2\norm{G(r,x)}_{L^{q,1}([s,u];L^p(\R^d))}
    \leqslant 2\omega_G(h).
\end{align*}
Taking the supremum over $s<u\leqslant s+h$ yields
\begin{equation*}
  M_n\leqslant C+CK_1h^{\beta+1/q}+C\omega_G(h)M_n.
\end{equation*}
The constants are independent of $n,s,h$ and the law at time $s$.
By \eqref{eq:lorentz-modulus-limit}, choose $h_d\in(0,h_0]$ with $C\omega_G(h_d)\leqslant1/2$. For $0<t\leqslant T$,
take $h=t\wedge h_d$ and $s=t-h$. Absorbing the term with $M_n$ and
evaluating at $u=t$ gives
\begin{equation*}
  \|\rho_t^n(\cdot)\|_{p'}
  \leqslant 2(C+CK_1h_d^{\beta+1/q})(t\wedge h_d)^{-\beta}
  \leqslant C_T t^{-\beta} .
\end{equation*}
The last inequality uses $t/(t\wedge h_d)\leqslant 1\vee(T/h_d)$.
By weak convergence, for $f\in\mathbf C_c^\infty(\R^d)$,
\begin{equation*}
  |\mu_t(f)|=\lim_{n\to\infty}|\mu_t^n(f)|\leqslant C_T t^{-\beta}\|f(\cdot)\|_p .
\end{equation*}
By $L^p(\R^d)$ duality, $\mu_t$ has a density satisfying
\eqref{eq:critical-density}.

Fix $I=[s,t]\subset[0,T]$ with $0<h=t-s\leqslant h_0$, and take
$0\leqslant f\in\mathbf{C}_c(I\times\R^d)$. On the Skorokhod representation space,
$\lim_{n\to\infty}X_r^n=X_r$ almost surely for each fixed $r$.
The bounded convergence theorem and \eqref{eq:lorocc} give
\begin{align*}
  \E\int_I f(r,X_r)\dd r
  &=\lim_{n\to\infty}\E\int_I f(r,X_r^n)\dd r\\
  &=\lim_{n\to\infty}\int_I\int_{\R^d} f(r,x)\,\mu_r^n(\dd x)\dd r
  \leqslant C_0h^{1/\alpha}\norm{f(r,x)}_{L^{q,1}(I;L^p(\R^d))}.
\end{align*}
For any Borel set $E\subset I\times\R^d$ with
$|E|=0$, Fubini's theorem gives $|E_r|=0$ for a.e.\ $r\in I$, where
$E_r:=\{x\in\R^d:(r,x)\in E\}$. Since $\mu_r\ll\mathcal L^d$ for every $r>0$,
\begin{equation*}
  \E\int_I\ind_E(r,X_r)\dd r=\int_I\mu_r(E_r)\dd r=0 .
\end{equation*}
Hence $\dd r\,\mu_r(\dd x)\ll\mathcal L^{d+1}$ on $I\times\R^d$. For a
nonnegative Borel $f\in L^{q,1}(I;L^p(\R^d))$, use Step~1 to choose nonnegative
$f_n\in\mathbf C_c^\infty(\R\times\R^d)$ converging to $f$ for
$\mathrm{d}r\,\mathrm{d}x$-a.e.\ $(r,x)\in I\times\R^d$ and in $L^{q,1}(I;L^p(\R^d))$.
Taking $E$ to be the set where $f_n(r,x)$ fails to converge to $f(r,x)$ gives
\begin{equation*}
  \lim_{n\to\infty} f_n(r,X_r)=f(r,X_r)
  \qquad\text{for }\mathrm{d}r\mathrm{d}\Prob\text{-a.e.\ }(r,\omega).
\end{equation*}
Fatou's lemma yields
\begin{equation*}
  \E\int_I f(r,X_r)\dd r
  \leqslant\liminf_{n\to\infty}\E\int_I f_n(r,X_r)\dd r
  \leqslant C_0h^{1/\alpha}\norm{f(r,x)}_{L^{q,1}(I;L^p(\R^d))}.
\end{equation*}

On intervals of length at most $h_0$, take expectations in \eqref{eq:lorocc} for
$X^n$ and use the preceding estimate for $X$. The constant $C_0$ is uniform in
$n$. For a process $Z$ satisfying this estimate, divide $[0,T]$ into
$N=\lceil T/h_0\rceil$ equal intervals $I_\ell$. Summing the bounds and using
monotonicity of the norm under restriction gives, for nonnegative Borel $f$,
\begin{align*}
  \E\int_0^T f(r,Z_r)\dd r
  &=\sum_{\ell=1}^N\E\int_{I_\ell} f(r,Z_r)\dd r\\
  &\leqslant C_0\sum_{\ell=1}^N |I_\ell|^{1/\alpha}
    \norm{f(r,x)}_{L^{q,1}(I_\ell;L^p(\R^d))}
  \leqslant C_T\norm{f(r,x)}_{L^{q,1}([0,T];L^p(\R^d))}.
\end{align*}
Since $\dd r\,\mu_r(\dd x)\ll\mathcal L^{d+1}$,
\eqref{eq:drift-growth} holds along $X$. Apply the full-interval estimate to
$G$, which belongs to the mixed Lorentz space by \eqref{eq:sub}. This gives
$\E\int_0^T |b^\mu(r,X_r)|\dd r<\infty$.

Use the spatial $L^p(\R^d)$ estimates leading to \eqref{eq:local-error-split},
with the $L^{q,1}([0,T])$ time norm throughout, including in the three
terms $\mathscr T_i$. On $B_{R+1}$, the first error converges for
$\mathrm{d}r\,\mathrm{d}x$-a.e.\ $(r,x)$ by \eqref{eq:grid}, $\mu_r\ll\mathcal L^d$
for $r>0$, and \eqref{eq:drift-continuity}. The projection error converges pointwise by
\eqref{eq:ball-projection}. By \eqref{eq:drift-growth}, both errors are bounded by
$2(K_1+G(r,x))$. The resulting bound on the spatial norms,
$2K_1|B_{R+1}|^{1/p}+2\|G(r,\cdot)\|_p$, belongs to $L^{q,1}([0,T])$
by \eqref{eq:sub}. Dominated convergence in space and order continuity in time give
$\lim_{n\to\infty}(\mathscr T_1+\mathscr T_2)=0$.
For $\mathscr T_3$, extend $\ind_{B_{R+1}}(x)b^\mu(r,x)$ by zero in time outside
$[0,T]$. Restricting the spatial mollifier convergence of Step 1 to $[0,T]$ gives
$\lim_{n\to\infty}\mathscr T_3=0$. Hence, for every $R>0$,
\begin{equation*}
  \lim_{n\to\infty}
    \norm{\ind_{B_R}(x)(b_n^{\mu^n\circ k_n}(r,x)-b^\mu(r,x))}_{L^{q,1}([0,T];L^p(\R^d))}=0 .
\end{equation*}

With the full-interval bound for $X^n$ and $X$, use the decomposition
\eqref{eq:drift-cutoff}. For fixed $R$ and fixed smooth $\psi$, let $n\to\infty$
using the local convergence on $B_{2R}$ and bounded convergence for $\psi$
along the paths. Then approximate $\chi_R(x)b^\mu(r,x)$ by $\psi(r,x)$ in the
mixed Lorentz norm using Step 1. For the tails, use the Markov estimate for
the term with $K_1$ in the proof of \eqref{eq:drift-tail-limit}. The spatial
convolution bound in that proof and monotonicity of the time norm control the
remaining terms by $2C_T
\norm{\ind_{B_{R-1}^c}(x)G(r,x)}_{L^{q,1}([0,T];L^p(\R^d))}$. This tends to zero
by order continuity. Letting $R\to\infty$ now gives
\begin{equation*}
  \lim_{n\to\infty}\E\int_0^T|b_n^{\mu^n\circ k_n}(r,X_r^n)-b^\mu(r,X_r)|\dd r=0 .
\end{equation*}
By Step 4 of Section \ref{subsec:construction}, \eqref{eq:approx} holds for the copies.
Local uniform convergence of $A^n$ and Fatou's lemma then give, for each integer $m\geqslant1$,
\begin{equation*}
  \E\sup_{0\leqslant v\leqslant m}\left|A_v-\int_0^v b^\mu(r,X_r)\dd r\right|=0 .
\end{equation*}
On the intersection of the probability-one events where these suprema vanish,
\begin{equation*}
  A_v=\int_0^v b^\mu(r,X_r)\dd r\qquad\text{for all }v\geqslant0 .
\end{equation*}
Substituting into $X=\xi+A+L$ proves DDSDE \eqref{eq:sde} as required in
Definition \ref{def:weak-solution}.

\smallskip
\noindent\textup{(ii)} We prove marginal stability and uniqueness in law in three steps.

\smallskip
\noindent\emph{Step 1. The backward gradient bound.} For a Borel drift $\bar b$ with
$|\bar b(r,x)|\leqslant K_1+G(r,x)$ for $\mathrm{d}r\,\mathrm{d}x$-a.e.\ $(r,x)$,
construct $\bar b_j$ by \eqref{eq:frozen-drift-approx}. As in Step 1 of the proof of Lemma \ref{lem:back},
$|\bar b_j(r,x)|\leqslant K_1+\bar G_j(r,x)$. Since $\bar b_j$ is smooth and compactly
supported, Step 2 of the proof of Lemma \ref{lem:back} gives a classical solution $u_j$
with terminal data $f\in\mathbf{C}_b^\infty(\R^d)$. Step 3 of that proof gives
\eqref{eq:frozen-mild}. Set
$D_j:=\sup_{s\leqslant r\leqslant t} \|\nabla u_j(r,\cdot)\|_\infty$. Use the
gradient bound for bounded functions in Lemma \ref{lem:heat}, derived from
\eqref{eq:noise}, for $\pi_{K_1}(\bar b_j)$, and \eqref{eq:heat} for the remainder. By \eqref{eq:critical}, $(1+d/p)/\alpha=1/q'$, so the rearrangement estimate of
part \textup{(i)} gives
\begin{align*}
  \|\nabla u_j(r,\cdot)\|_\infty
  &\leqslant\Lip(f)+CD_j\int_r^t
  \big[K_1(w-r)^{-1/\alpha}+(w-r)^{-1/q'}\|\bar G_j(w,\cdot)\|_p\big]\dd w\\
  &\leqslant\Lip(f)+C\big(K_1h^{1-1/\alpha}+\norm{\bar G_j(r,x)}_{L^{q,1}(I;L^p(\R^d))}\big)D_j .
\end{align*}
For $\bar G_j=\zeta_j*G$ with $G$ extended by zero in time, Minkowski's
inequality and \eqref{eq:lorentz-modulus} with $|I-v|=|I|$ give
\begin{equation*}
  \norm{\bar G_j(r,x)}_{L^{q,1}(I;L^p(\R^d))}
  \leqslant\int_{\R\times\R^d}\zeta_j(v,y)\norm{G(r,x)}_{L^{q,1}(I-v;L^p(\R^d))}\dd v\mathrm{d}y
  \leqslant\omega_G(h).
\end{equation*}
Since $\alpha>1$ and $\omega_G(h)\to0$ as $h\downarrow0$ by
\eqref{eq:lorentz-modulus-limit}, choose $h_0$ no larger than the value used in
\eqref{eq:lorocc} and \eqref{eq:lorentz-moments} so that
\begin{equation*}
  C\big(K_1h_0^{1-1/\alpha}+\omega_G(h_0)\big)\leqslant\tfrac12 .
\end{equation*}
For $h\leqslant h_0$, this gives
\begin{equation}\label{eq:lorentz-gradient}
  D_j\leqslant\Lip(f)+\tfrac12D_j
  \quad\Longrightarrow\quad D_j\leqslant2\Lip(f).
\end{equation}

\smallskip
\noindent\emph{Step 2. Marginal stability.} Assume \assumptionlabel{U}, and let
$X,\tilde X$ be weak solutions with initial laws $\lambda,\tilde\lambda$. By
\eqref{eq:critical}, any $q_0>q$ gives $d/p+\alpha/q_0<\alpha-1$.
Apply the zero-occupation conclusion of Lemma \ref{lem:occ}\textup{(i)} with exponent
$q_0$ and $f=\ind_{D\cup D_U}$ on intervals of length at most one. Summing over
the intervals shows that both paths spend zero time in $D\cup D_U$. Thus
\eqref{eq:drift-growth} holds along both paths, with $G$ as in \eqref{eq:sub}.
The moment estimate \eqref{eq:lorentz-moments}, subdivision and
\eqref{eq:moment} give finite supremum moments of order $\theta$. Since
$\theta\geqslant1$, $D_{s,t}$ from the proof of Theorem \ref{th:unique} is
finite. Taking expectations in \eqref{eq:lorocc} gives the short-interval
bound for $X$ and $\tilde X$, so the partition estimate of part \textup{(i)}
applies to each solution with its own expectation.

Construct $\bar b_j$ by \eqref{eq:frozen-drift-approx} with
$\bar b(r,x)=b^\mu(r,x)$ and the zero extensions in time. For $j>R+1$, the
cutoff equals one on $B_{R+1}$, which contains the spatial arguments of
the convolution on $B_R$. There the projection error is $(|b^\mu(r,x)|-j)_+$.
By \eqref{eq:drift-growth} and dominated convergence in space, its spatial norm tends
to zero a.e.\ in time and is bounded by
$\ind_{[0,T]}(r)(K_1|B_{R+1}|^{1/p}+\|G(r,\cdot)\|_p)$.
This bound is in $L^{q,1}(\R)$ by \eqref{eq:sub} and zero extension in time.

By order continuity and the mollifier limits of part \textup{(i)}, we have
\begin{equation*}
  \lim_{j\to\infty}\norm{\ind_{B_R}(x)(\bar b_j(r,x)-b^\mu(r,x))}_{L^{q,1}([0,T];L^p(\R^d))}=0
\end{equation*}
for every $R>0$, and
\begin{equation*}
  \lim_{j\to\infty}\norm{\bar G_j(r,x)-G(r,x)}_{L^{q,1}([0,T];L^p(\R^d))}=0 .
\end{equation*}
Let $Z=X$ or $Z=\tilde X$, with $\E$ and $\Prob$ taken on the space of $Z$.
For $R>0$, split the integral as in \eqref{eq:res-localized}. Taking expectations
in \eqref{eq:lorocc} and summing over the partition gives
\begin{align*}
  &\E\int_0^T|\bar b_j(r,Z_r)-b^\mu(r,Z_r)|\dd r\\
  &\quad=\E\int_0^T\bigl(\ind_{B_R}(Z_r)+\ind_{B_R^c}(Z_r)\bigr)
    |\bar b_j(r,Z_r)-b^\mu(r,Z_r)|\dd r\\
  &\quad\leqslant C_T\norm{\ind_{B_R}(x)(\bar b_j(r,x)-b^\mu(r,x))}_{L^{q,1}([0,T];L^p(\R^d))}
    +2K_1T\Prob\!\left(\sup_{0\leqslant r\leqslant T}|Z_r|\geqslant R\right)\\
  &\qquad+C_T\norm{\bar G_j(r,x)-G(r,x)}_{L^{q,1}([0,T];L^p(\R^d))}
    +2C_T\norm{\ind_{B_R^c}(x)G(r,x)}_{L^{q,1}([0,T];L^p(\R^d))}.
\end{align*}
For fixed $R>0$, the two convergence formulas above give
\begin{align*}
  &\limsup_{j\to\infty}\E\int_0^T|\bar b_j(r,Z_r)-b^\mu(r,Z_r)|\dd r\\
  &\quad\leqslant 2K_1T\Prob\!\left(\sup_{0\leqslant r\leqslant T}|Z_r|\geqslant R\right)
    +2C_T\norm{\ind_{B_R^c}(x)G(r,x)}_{L^{q,1}([0,T];L^p(\R^d))}.
\end{align*}
As $R\to\infty$, the probability tends to zero since $Z$ has bounded paths
on $[0,T]$, and the norm tends to zero by order continuity.
This proves \eqref{eq:res} for $X$ and $\tilde X$.

For $s<v\leqslant t$ and $h=t-s\leqslant h_0$, take the backward solution from
Step 1 with $u_j(v,\cdot)=f(\cdot)$ for a test function $f\in\mathbf C_b^\infty(\R^d)$
with $\Lip(f)\leqslant1$. Subtracting \eqref{eq:comparison-ito-tilde}
from \eqref{eq:comparison-ito-x} gives
\begin{align*}
  (\mu_v-\tilde\mu_v)(f)
  &=(\mu_s-\tilde\mu_s)(u_j(s,\cdot))
    +\widetilde\E\int_s^v\big((b^\mu-b^{\tilde\mu})\cdot\nabla u_j\big)(r,\tilde X_r)\dd r\\
  &\quad+\E\int_s^v\big((b^\mu-\bar b_j)\cdot\nabla u_j\big)(r,X_r)\dd r
    -\widetilde\E\int_s^v\big((b^\mu-\bar b_j)\cdot\nabla u_j\big)(r,\tilde X_r)\dd r .
\end{align*}
Use \eqref{eq:lorentz-gradient} and let $j\to\infty$ in the last two terms by
\eqref{eq:res}. For the drift difference, use \eqref{eq:law} and take expectations
in \eqref{eq:lorocc} for $\tilde X$ with $f=H$ in the critical space of \eqref{eq:sub}.
Take the suprema over $f$ and $v\in[s,t]$, using Kantorovich--Rubinstein duality
as in the proof of Theorem \ref{th:unique}\textup{(i)}. This gives
\begin{equation*}
  D_{s,t}\leqslant 2\mathbb W_1(\mu_s,\tilde\mu_s)
    +2\bigl(K_2h+C_0h^{1/\alpha}\norm{H(r,x)}_{L^{q,1}(I;L^p(\R^d))}\bigr)D_{s,t}.
\end{equation*}
Choose $h_*\in(0,h_0]$ so that
\begin{equation*}
  2\bigl(K_2h_*+C_0h_*^{1/\alpha}\norm{H(r,x)}_{L^{q,1}([0,T];L^p(\R^d))}\bigr)
  \leqslant 1/2 .
\end{equation*}
Then $D_{s,t}\leqslant4\mathbb W_1(\mu_s,\tilde\mu_s)$ for $h\leqslant h_*$.
Iterating on a grid of mesh at most $h_*$ as in
Theorem \ref{th:unique}\textup{(i)} proves \eqref{eq:main}.

\smallskip
\noindent\emph{Step 3. Uniqueness in law.} If $\lambda=\tilde\lambda$, \eqref{eq:main}
gives $\mu_r=\tilde\mu_r$ for every $r\geqslant0$. Thus $b^\mu=b^{\tilde\mu}$,
so we use the same backward equation with drift $\bar b_j$ from Step 2 for both
solutions. Use the finite measures $\Gamma_r,\tilde\Gamma_r$ from the proof of
Theorem \ref{th:unique}\textup{(ii)}.
On $[r_\ell,r_{\ell+1}]$ of length at most $h_0$, take the solution from Step 1
with $u_j(r_{\ell+1},x)=f(x)$ for $f\in\mathbf{C}_c^\infty(\R^d)$.
If $\Gamma_{r_\ell}=\tilde\Gamma_{r_\ell}$, the initial terms in
\eqref{eq:past-ito-difference} cancel. By \eqref{eq:lorentz-gradient} and \eqref{eq:res},
\begin{equation*}
  \big|(\Gamma_{r_{\ell+1}}-\tilde\Gamma_{r_{\ell+1}})(f)\big|
  \leqslant 2\Lip(f)\varepsilon_j,\qquad
  \lim_{j\to\infty}\varepsilon_j=0 ,
\end{equation*}
where $\varepsilon_j$ is the sum of the two approximation errors on $[0,T]$.
Thus $\Gamma_{r_{\ell+1}}=\tilde\Gamma_{r_{\ell+1}}$ and the finite-dimensional
induction of Theorem \ref{th:unique}\textup{(ii)} gives equality of the path laws.

We finish the proof of part \textup{(i)} by applying uniqueness to the equation with
the marginal flow held fixed. Assume \assumptionlabel{N} and \assumptionlabel{E},
and let $X$ be any weak
solution with marginal flow $\mu_r=\Law(X_r)$. This flow is Borel by the
argument following Definition \ref{def:weak-solution}. Consider the frozen equation
\begin{equation*}
  Y_t=Y_0+\int_0^t b(r,Y_r,\mu_r)\dd r+L_t,\qquad \Law(Y_0)=\Law(X_0),
\end{equation*}
with the prescribed noise law. The Borel coefficient $(r,x,\eta)\mapsto b(r,x,\mu_r)$
satisfies the growth bound \eqref{eq:drift-growth}. Since it is constant in $\eta$,
it satisfies \eqref{eq:drift-continuity} and \eqref{eq:law} with $K_2=0$ and
$H(r,x)=0$.
The construction in Step 3 of part \textup{(i)} gives a weak solution $Y$ with
a $\mathbb W_\theta$-continuous marginal flow and densities satisfying
\eqref{eq:critical-density}. Since $X$ solves the same equation with the same initial
law, part \textup{(ii)} gives equality of their path laws. Thus
$\Law(X_t)=\Law(Y_t)$ for every $t\geqslant0$, so the continuity and density
bound also hold for $X$.
\end{proof}

\begin{remark}\label{rem:endpoint}
For isotropic stable noise, the $L^q([0,1/2];L^p(\R^d))$ source norm does not give
a uniform gradient bound for \eqref{eq:krylov-backward} at the critical exponents
\eqref{eq:critical}. Take $1<\alpha<2$ and choose
$\phi\in\mathbf{C}_c^\infty(\R^d)$ with $\partial_1P_1\phi(0)>0$, using
$\partial_1p_1\not\equiv0$.
For $0<\varepsilon<1/2$ and $1/q<\beta\leqslant1$, set
\begin{equation*}
  f_\varepsilon(r,x)=\ind_{(\varepsilon,1/2)}(r)\,
  r^{-1/q-d/(\alpha p)}(\log(\mathrm{e}/r))^{-\beta}\phi(x/r^{1/\alpha}).
\end{equation*}
Changing variables $x=r^{1/\alpha}y$ in the spatial norm and integrating in time gives
\begin{equation*}
  \|f_\varepsilon(r,x)\|_{q,p;[0,1/2]}^q
  =\|\phi(\cdot)\|_p^q\int_\varepsilon^{1/2}\frac{\dd r}{r(\log(\mathrm{e}/r))^{\beta q}} .
\end{equation*}
Since $\beta q>1$, this bound is uniform in $\varepsilon$.
Let $u_{f_\varepsilon}$ be the mild solution of the backward
equation \eqref{eq:krylov-backward} with source $f_\varepsilon$ and terminal time
$t=1/2$. For fixed $\varepsilon>0$, $\nabla_x f_\varepsilon$ is bounded, so we may
differentiate under the time integral. By \eqref{eq:critical},
$1/q+(1+d/p)/\alpha=1$. Stable scaling gives
\begin{equation*}
  \partial_1 u_{f_\varepsilon}(0,0)
  =\int_\varepsilon^{1/2}(\partial_1 P_r f_\varepsilon(r,\cdot))(0)\dd r
  =\partial_1 P_1\phi(0)\int_\varepsilon^{1/2} r^{-1}(\log(\mathrm{e}/r))^{-\beta}\dd r .
\end{equation*}
Since $\beta\leqslant1$, $\lim_{\varepsilon\downarrow0}\partial_1 u_{f_\varepsilon}(0,0)
=+\infty$.
\end{remark}

\begin{corollary}[Small-time increments]\label{cor:tangent}
Let $X$ be a weak solution as in Definition \ref{def:weak-solution}. Assume
\assumptionlabel{N} and \assumptionlabel{E}, with $G$ in the space specified by
\eqref{eq:sub}. For deterministic $s\geqslant0$, $h>0$, and
$0\leqslant v\leqslant1$, put
\begin{equation*}
  X^{s,h}_v=h^{-1/\alpha}(X_{s+hv}-X_s),\qquad
  L^{s,h}_v=h^{-1/\alpha}(L_{s+hv}-L_s).
\end{equation*}
With $\|Y\|_{[0,1]}=\sup_{0\leqslant v\leqslant1}|Y_v|$ for paths on $[0,1]$, for
each $T>0$ we have
\begin{equation}\label{eq:smalltime}
  \lim_{h\downarrow0}\sup_{0\leqslant s\leqslant T-h}
  \left\|\E\!\left[\|X^{s,h}-L^{s,h}\|_{[0,1]}\mid\F_s\right]\right\|_{L^\infty(\Omega,\F_s,\Prob)}
  =0 .
\end{equation}
In $D([0,1];\R^d)$ with the Skorokhod $J_1$ topology, if
$h^{-1/\alpha}L_{h\cdot}\Rightarrow Z$ as $h\downarrow0$, then
\begin{equation*}
  X^{s(h),h}\Rightarrow Z
\end{equation*}
for every deterministic choice of $s(h)\in[0,T-h]$ with $T$ fixed.
\end{corollary}
\begin{proof}
Fix $T>0$, $0<h\leqslant1\wedge T$ and $0\leqslant s\leqslant T-h$. Put
$I=[s,s+h]$. In the critical case of \eqref{eq:sub}, take $q_0>q$, which gives
$d/p+\alpha/q_0<\alpha-1$. Lemma \ref{lem:occ}\textup{(i)}, with $q_0$ in
the critical case, gives $\E\int_I\ind_D(r,X_r)\dd r=0$ for the exceptional
set $D$ in \assumptionlabel{E}. Subtracting $L^{s,h}$ from
$X^{s,h}$ in DDSDE \eqref{eq:sde} and applying \eqref{eq:drift-growth}, we obtain
\begin{equation*}
  \E_s\|X^{s,h}-L^{s,h}\|_{[0,1]}
  \leqslant K_1h^{1-1/\alpha}+h^{-1/\alpha}\E_s\int_I G(r,X_r)\dd r .
\end{equation*}
For sufficiently small $h$, apply \eqref{eq:occ} to $G$ in the subcritical case
of \eqref{eq:sub}. In the critical case, use \eqref{eq:lorocc} with $f=G$ and
\eqref{eq:lorentz-modulus}. This gives
\begin{equation*}
  h^{-1/\alpha}\E_s\int_I G(r,X_r)\dd r\leqslant
  \begin{cases}
    C_0 h^{a-1/\alpha}\|G(r,x)\|_{q,p;[0,T]}, & d/p+\alpha/q<\alpha-1,\\
    C_0 \norm{G(r,x)}_{L^{q,1}(I;L^p(\R^d))}\leqslant C_0\omega_G(h), & d/p+\alpha/q=\alpha-1 .
  \end{cases}
\end{equation*}
Since $\alpha>1$, $a>1/\alpha$ in the subcritical case, and
$\lim_{h\downarrow0}\omega_G(h)=0$ by \eqref{eq:lorentz-modulus-limit} in the critical
case, the bounds give
\eqref{eq:smalltime} uniformly for deterministic $s\in[0,T-h]$.

Let $d_S$ denote the usual Skorokhod $J_1$ metric on $D([0,1];\R^d)$.
The identity time change gives
\begin{equation*}
  d_S(x,y)\leqslant\|x-y\|_{[0,1]} .
\end{equation*}
For $0\leqslant s\leqslant T-h$ and $\varepsilon>0$,
\begin{equation*}
  \varepsilon\Prob\big(d_S(X^{s,h},L^{s,h})>\varepsilon\big)
  \leqslant\E\|X^{s,h}-L^{s,h}\|_{[0,1]}.
\end{equation*}
By stationarity of the noise increments,
\begin{equation*}
  L^{s,h}_{\cdot}\stackrel d=h^{-1/\alpha}L_{h\cdot}.
\end{equation*}
By the tower property, the expectation in the probability bound is at most the
$L^\infty(\Omega,\F_s,\Prob)$ norm in \eqref{eq:smalltime}, which tends to zero
uniformly in $s$. Thus, for deterministic $s(h)\in[0,T-h]$,
\begin{equation*}
  \lim_{h\downarrow0}\Prob\big(d_S(X^{s(h),h},L^{s(h),h})>\varepsilon\big)
  =0,\qquad\forall\varepsilon>0.
\end{equation*}
Slutsky's theorem in the Skorokhod $J_1$ topology therefore transfers the limit law of
$h^{-1/\alpha}L_{h\cdot}$ to $X^{s(h),h}$. The proof is complete.
\end{proof}

\section{Examples}\label{sec:examples}
We verify \assumptionlabel{N} for several classes of L\'evy processes and illustrate
the drift hypotheses in the subcritical and critical cases.

\subsection{Driving noises}
A finite measure on $\mathbb S^{d-1}$ is non-degenerate if its support spans $\R^d$.
For $d\geqslant2$ and $1<\alpha<2$, stable scaling and Jin's density
estimate \cite[Lemma 3.1]{JIN2018} give \eqref{eq:noise} for $\alpha$-stable
processes with a non-degenerate spectral measure. For gradient estimates via the
L\'evy symbol, see Schilling et al. \cite[Theorem 1.3]{SSW}.
We next prove \eqref{eq:noise} for L\'evy processes with zero Gaussian covariance
whose L\'evy measures dominate a non-degenerate $\alpha$-stable L\'evy measure
near the origin.

\begin{lemma}\label{lem:stable-component}
Let $1<\alpha<2$, and let $\sigma$ be a non-degenerate finite measure on
$\mathbb S^{d-1}$. Write $\nu_{1,\sigma}$ for
$r^{-1-\alpha}\dd r\,\sigma(\dd\xi)$ in polar coordinates $z=r\xi$.
Suppose $L$ has triplet $(b_L,0,\nu)$ and
$\nu\geqslant c\ind_{\{0<|z|\leqslant r_0\}}\nu_{1,\sigma}$ for some $c,r_0>0$.
Then $L_t$ has a density $p_t\in W^{1,1}(\R^d)$ for every $t>0$, and
\eqref{eq:noise} holds with $M_T$ depending only on $T,d,\alpha,\sigma,c,r_0$.
\end{lemma}
\begin{proof}
Let $Y$ be an $\alpha$-stable process with L\'evy measure $\nu_{1,\sigma}$.
Obtain $Y^0$ from $Y$ by removing the $|z|>1$ integral in \eqref{eq:levy-ito}
and keeping the deterministic drift. For $u\in\R^d$, define their characteristic exponents by
\begin{equation*}
  \E\mathrm{e}^{\mathrm{i}\langle u,Y_t\rangle}=\mathrm{e}^{-t\psi(u)},
  \qquad
  \E\mathrm{e}^{\mathrm{i}\langle u,Y_t^0\rangle}=\mathrm{e}^{-t\psi_0(u)}.
\end{equation*}
The non-degeneracy of $\sigma$ gives
\begin{equation*}
  c_\sigma:=\min_{|v|=1}\int_{\mathbb S^{d-1}}
    |\langle v,\xi\rangle|^\alpha\sigma(\dd\xi)>0 .
\end{equation*}
The L\'evy--Khintchine formula in polar coordinates gives, with
$c_\alpha=\int_0^\infty(1-\cos r)r^{-1-\alpha}\dd r$,
\begin{equation*}
  \operatorname{Re}\psi(u)
  =c_\alpha\int_{\mathbb S^{d-1}}|\langle u,\xi\rangle|^\alpha\sigma(\dd\xi)
  \geqslant c_\alpha c_\sigma|u|^\alpha .
\end{equation*}
For the small-jump part,
\begin{align*}
  \operatorname{Re}\psi_0(u)
  &=\operatorname{Re}\psi(u)-\int_{|z|>1}(1
    -\cos\langle u,z\rangle)\nu_{1,\sigma}(\dd z)\\
  &\geqslant c_\alpha c_\sigma|u|^\alpha-2\nu_{1,\sigma}(\{|z|>1\}).
\end{align*}
Differentiating the small-jump exponent gives
\begin{equation*}
  |\nabla\psi_0(u)|\leqslant C+|u|\int_{|z|\leqslant1}|z|^2\nu_{1,\sigma}(\dd z),
  \qquad
  |\partial^\gamma\psi_0(u)|\leqslant\int_{|z|\leqslant1}|z|^{|\gamma|}\nu_{1,\sigma}(\dd z),
  \qquad |\gamma|\geqslant2 .
\end{equation*}
Hence, for every multi-index $\gamma$ and $N\geqslant0$,
\begin{equation*}
  \sup_{u\in\R^d}(1+|u|)^N|\partial^\gamma\mathrm{e}^{-\psi_0(u)}|
  \leqslant C_{\gamma,N}\sup_{u\in\R^d}
    (1+|u|)^{N+|\gamma|}
    \mathrm{e}^{-c_\alpha c_\sigma|u|^\alpha}<\infty .
\end{equation*}
By the Fourier inversion theorem, $Y_1^0$ has a Schwartz density $p_1^{Y^0}$. Independence of
the large-jump component gives the density $p_1^Y(x)=(p_1^{Y^0}*\Law(Y_1-Y_1^0))(x)$
of $Y_1$. By Young's inequality,
\begin{equation*}
  \|\nabla p_1^Y(\cdot)\|_1\leqslant\|\nabla p_1^{Y^0}(\cdot)\|_1<\infty .
\end{equation*}
Stable scaling, up to translation, yields
\begin{equation*}
  \|\nabla p_t^Y(\cdot)\|_1=t^{-1/\alpha}\|\nabla p_1^Y(\cdot)\|_1,\qquad t>0.
\end{equation*}

Decompose $L$ in law as the sum of independent L\'evy processes $U,V$, with zero
Gaussian covariances, drift vectors $0,b_L$, and measures
\begin{equation*}
  \nu^U=c\ind_{\{|z|\leqslant r_0\}}\nu_{1,\sigma},
  \qquad \nu^V=\nu-\nu^U.
\end{equation*}
We recover the density of $U_t$ by inverting convolution with the law of the omitted
compound Poisson component. Its jump measure is $c\ind_{\{|z|>r_0\}}\nu_{1,\sigma}$
and its intensity is
\begin{equation*}
  c\int_{|z|>r_0}\nu_{1,\sigma}(\dd z)
  =\frac{c\,\sigma(\mathbb S^{d-1})}{\alpha r_0^\alpha}<\infty .
\end{equation*}
The superscript ${*k}$ denotes the $k$-fold convolution power, with zeroth power
$\delta_0$. The compound Poisson law is
\begin{equation*}
  \eta_t=\mathrm{e}^{-tc\,\sigma(\mathbb S^{d-1})/(\alpha r_0^\alpha)}
  \sum_{k\geqslant0}\frac{t^k}{k!}
    \bigl(c\ind_{\{|z|>r_0\}}\nu_{1,\sigma}\bigr)^{*k}.
\end{equation*}
Define a finite signed measure by
\begin{equation*}
  R_t=\mathrm{e}^{tc\,\sigma(\mathbb S^{d-1})/(\alpha r_0^\alpha)}
  \sum_{k\geqslant0}\frac{(-t)^k}{k!}
    \bigl(c\ind_{\{|z|>r_0\}}\nu_{1,\sigma}\bigr)^{*k}.
\end{equation*}
Recall that the total variation norm of a finite signed measure $\eta$ is given by
\begin{equation*}
  \|\eta\|_{\rm TV}
  =\sup_{f:\R^d\to[-1,1]\ \text{Borel}}|\eta(f)|.
\end{equation*}
If $\eta$ is nonnegative, then $|\eta(f)|\leqslant\eta(\R^d)$ for $|f|\leqslant1$,
with equality at $f\equiv1$. Since convolution multiplies total masses by Fubini's
theorem,
\begin{equation*}
  \left\|\bigl(c\ind_{\{|z|>r_0\}}\nu_{1,\sigma}\bigr)^{*k}\right\|_{\rm TV}
  =\left(c\int_{|z|>r_0}\nu_{1,\sigma}(\dd z)\right)^k
  =\left(\frac{c\,\sigma(\mathbb S^{d-1})}{\alpha r_0^\alpha}\right)^k .
\end{equation*}
Both series converge absolutely in total variation. Grouping their convolution
terms by total degree gives
\begin{equation*}
  \eta_t*R_t
  =\sum_{n\geqslant0}t^n\bigl(c\ind_{\{|z|>r_0\}}\nu_{1,\sigma}\bigr)^{*n}
    \sum_{k=0}^n\frac{(-1)^k}{k!(n-k)!}=\delta_0.
\end{equation*}
The series for $R_t$ also gives
\begin{equation*}
  \|R_t\|_{\rm TV}
  \leqslant\mathrm{e}^{tc\,\sigma(\mathbb S^{d-1})/(\alpha r_0^\alpha)}
    \sum_{k\geqslant0}\frac{1}{k!}
    \left(\frac{tc\,\sigma(\mathbb S^{d-1})}{\alpha r_0^\alpha}\right)^k
  =\mathrm{e}^{2tc\,\sigma(\mathbb S^{d-1})/(\alpha r_0^\alpha)}.
\end{equation*}
Let $S$ be the sum of $U$ and an independent compound Poisson process with law
$\eta_t$ at time $t$. By \eqref{eq:levy-ito}, the triplet of $S$ is
$\bigl(c\int_{\{r_0<|z|\leqslant1\}}z\,\nu_{1,\sigma}(\dd z),\,0,\,c\nu_{1,\sigma}\bigr)$.
Thus $p_t^S$ is a translate of $p_{ct}^Y$. Since $\eta_t*R_t=\delta_0$,
\begin{equation*}
  \Law(U_t)=(\Law(U_t)*\eta_t)*R_t=\Law(S_t)*R_t,
\end{equation*}
and convolution with $\Law(V_t)$ gives the density of $L_t$
\begin{equation*}
  p_t(x)=(p_t^S*R_t*\Law(V_t))(x).
\end{equation*}
Convolving $p_t^S\in W^{1,1}(\R^d)$ with the finite measures $R_t$ and
$\Law(V_t)$ gives $p_t\in W^{1,1}(\R^d)$. For $0<t\leqslant T$, Young's inequality and stable scaling give
\begin{equation}\label{eq:stable-component-gradient}
  \|\nabla p_t(\cdot)\|_1 \leqslant\|\nabla p_t^S(\cdot)\|_1\|R_t\|_{\rm TV}
  \leqslant\mathrm{e}^{2Tc\,\sigma(\mathbb S^{d-1})/(\alpha r_0^\alpha)} \|\nabla p_1^S(\cdot)\|_1\,t^{-1/\alpha}.
\end{equation}
The proof is complete.
\end{proof}

For a Borel function $w:(0,\infty)\to[0,\infty)$, define the measure
\begin{equation*}
  \nu_{w,\sigma}(D)=\int_{\mathbb S^{d-1}}\int_0^\infty
    \ind_D(r\xi)w(r)\,\frac{\dd r}{r^{1+\alpha}}\,\sigma(\dd\xi),
  \qquad D\subset\R^d\setminus\{0\}\text{ Borel},
\end{equation*}
where $1<\alpha<2$ and $\sigma$ is a finite measure on $\mathbb S^{d-1}$.

\begin{example}\label{ex:stable}
The following noises satisfy \assumptionlabel{N} with the indicated indices and moment
orders. A constant drift may be added in each case.
\begin{enumerate}
\item \emph{A stable small-jump component.} Let $L$ satisfy the hypotheses of
Lemma \ref{lem:stable-component} and the moment condition \eqref{eq:moment}. In the
radial family $\nu=\nu_{w,\sigma}$ with non-degenerate $\sigma$ and $Q=0$, it
suffices that $\int_0^1 r^{1-\alpha}w(r)\dd r<\infty$,
$\inf_{0<r\leqslant r_0}w(r)>0$ for some $r_0>0$, and
\begin{equation*}
  \int_{|z|>1}|z|^\theta\nu_{w,\sigma}(\dd z)
  =\sigma(\mathbb S^{d-1})\int_1^\infty r^{\theta-1-\alpha}w(r)\dd r<\infty .
\end{equation*}
The choices of $w$ and the corresponding moment ranges are as follows.
\begin{enumerate}
  \item \emph{Stable.} $w(r)=1$ and $1\leqslant\theta<\alpha$.
  \item \emph{Truncated.} For $R>0$, $w(r)=\ind_{(0,R]}(r)$ and
    $1\leqslant\theta<\infty$.
  \item \emph{Tempered.} For $R>0$, $w(r)=\mathrm{e}^{-r/R}$ and
    $1\leqslant\theta<\infty$.
  \item \emph{Layered stable} \cite{HKLayered2007}.
    $w(r)=\ind_{(0,1]}(r)+r^{\alpha-\beta}\ind_{(1,\infty)}(r)$ with
    large-jump index $\beta>1$ and moment range $1\leqslant\theta<\beta$.
\end{enumerate}
For $w\equiv1$, uniform $\sigma$ gives isotropic stable noise. The measure
$\sigma=\sum_{i=1}^d(\delta_{e_i}+\delta_{-e_i})$, with $e_1,\ldots,e_d$ the standard
coordinate vectors, gives cylindrical stable noise.

\item \emph{Non-degenerate Brownian motion.} If $\nu=0$ and $Q$ is positive
definite, one may take $\alpha=2$ and any $1\leqslant\theta<\infty$.

\item \emph{Independent sums.} Let $L=Y+Z$ for independent L\'evy processes $Y,Z$
on $\R^d$. Suppose $Y_t$ has a density $p_t^Y\in W^{1,1}(\R^d)$ for every $t>0$
and \eqref{eq:noise} holds for $p_t^Y$ with index $\alpha$. If both summands satisfy
\eqref{eq:moment} for the same $\theta$, then $L$ satisfies \assumptionlabel{N} with
$\alpha,\theta$. For two non-degenerate
stable summands with $1<\alpha_1,\alpha_2<2$, we may take
\begin{equation*}
  \alpha=\alpha_1\vee\alpha_2,
  \qquad 1\leqslant\theta<(\alpha_1\wedge\alpha_2).
\end{equation*}
For a non-degenerate Brownian summand and a nontrivial stable summand of index
$0<\beta<2$, one can take $\alpha=2$ and $1\leqslant\theta<\beta$.
This moment range is nonempty exactly when $\beta>1$.

\item \emph{Independent coordinates.} Let $L_t=(L_t^1,\ldots,L_t^d)$ for independent
one-dimensional L\'evy processes. If each coordinate satisfies \assumptionlabel{N}
with index $\alpha_i$ and a common moment order $\theta$, then $L$ satisfies
\assumptionlabel{N} with $\alpha=\alpha_*:=\min_{1\leqslant i\leqslant d}\alpha_i$
and the same $\theta$. For nontrivial symmetric stable coordinates with
$1<\alpha_i<2$, the moment range is $1\leqslant\theta<\alpha_*$.
In dimension two, a Brownian first coordinate with positive variance and a
nontrivial symmetric $\beta$-stable second coordinate with $1<\beta<2$ give
$\alpha=\beta$ and $1\leqslant\theta<\beta$, with Gaussian covariance of rank one.
\end{enumerate}
\end{example}

\begin{proof}
For (1), \eqref{eq:stable-component-gradient} gives \eqref{eq:noise}. In the radial
family, the domination required by Lemma \ref{lem:stable-component} follows from
\begin{equation*}
  \nu_{w,\sigma}\geqslant
  \Big(\inf_{0<r\leqslant r_0}w(r)\Big)\ind_{\{0<|z|\leqslant r_0\}}\nu_{1,\sigma}.
\end{equation*}
Substituting each $w(r)$ in the radial integral gives the stated ranges of
$\theta$ for \eqref{eq:moment}.

For (2), differentiating the Gaussian density gives
\begin{equation*}
  \|\nabla p_t(\cdot)\|_1
  =t^{-1}\E\big|Q^{-1}(L_t-b_Lt)\big|=t^{-1/2}\E|Q^{-1/2}Z|,
\end{equation*}
where $Z$ is standard Gaussian in $\R^d$. This gives \eqref{eq:noise}
with $\alpha=2$, and $\nu=0$ gives \eqref{eq:moment} for all $\theta\geqslant1$.

For (3), $p_t(x)=(p_t^Y*\Law(Z_t))(x)$. Young's inequality and \eqref{eq:noise}
for $Y$ give
\begin{equation*}
  \|\nabla p_t(\cdot)\|_1\leqslant\|\nabla p_t^Y(\cdot)\|_1
  \leqslant M_Tt^{-1/\alpha},\qquad 0<t\leqslant T.
\end{equation*}
If both summands satisfy \eqref{eq:noise}, take $Y$ to be the one with the larger
index. Since the L\'evy measures add, \eqref{eq:moment} holds for the sum exactly
when it holds for both summands. A nontrivial $\beta$-stable summand contributes
a positive multiple of $\int_1^\infty r^{\theta-1-\beta}\dd r$, which is finite exactly
when $\theta<\beta$. A Brownian summand contributes zero.

For (4), write $p_t^i$ and $\nu_i$ for the coordinate densities and L\'evy measures.
Use $p_t(x)=\prod_{i=1}^d p_t^i(x_i)$, $\|p_t^i(\cdot)\|_1=1$, and
\eqref{eq:noise} with constant $M_{T,i}$ for coordinate $i$ to obtain
\begin{equation*}
  \|\nabla p_t(\cdot)\|_1
  \leqslant\sum_{i=1}^d\|(p_t^i)'(\cdot)\|_1
  \leqslant\sum_{i=1}^d M_{T,i}t^{-1/\alpha_i}
  \leqslant C_T t^{-1/\alpha_*},
  \qquad 0<t\leqslant T.
\end{equation*}
The jumps lie on the coordinate axes, so
\begin{equation*}
  \int_{|z|>1}|z|^\theta\nu(\dd z)
  =\sum_{i=1}^d\int_{|u|>1}|u|^\theta\nu_i(\dd u).
\end{equation*}
For \eqref{eq:moment}, the moment ranges follow from (1) and (2).
In the two-dimensional example, the
Gaussian covariance comes from the first coordinate.
\end{proof}

\subsection{Law-dependent drifts}\label{subsec:law-drifts}
\begin{example}\label{ex:singular}
Take a tempered stable process from Example \ref{ex:stable}. We verify
\assumptionlabel{E} and \assumptionlabel{U} for two unbounded space--time multipliers.
For the critical drift, neither $G$ in \eqref{eq:drift-growth} nor $H$ in
\eqref{eq:law} can be chosen in the subcritical class for the same $\alpha$.

\noindent\emph{Subcritical case.} Fix $p,q$ in the subcritical case of \eqref{eq:sub} and
choose $0<\kappa<d/p$, $0<\eta<1/q$. Set
\begin{equation*}
  g(t,x)=
  \begin{cases}
    t^{-\eta}|x|^{-\kappa}, & 0<t\leqslant1,\ 0<|x|\leqslant1,\\
    0, & \text{otherwise}.
  \end{cases}
\end{equation*}
Take a unit vector $v\in\R^d$ and bounded
Lipschitz functions $F:\R\to\R$, $\varphi:\R^d\to\R$.
For a Borel function $b_0$ satisfying
\begin{equation*}
  |b_0(t,x)|\leqslant K_1+G_0(t,x),
\end{equation*}
where $G_0$ is a nonnegative Borel function in $L^q([0,T];L^p(\R^d))$ for
every $T>0$, consider
\begin{equation*}
  b(t,x,\mu)=b_0(t,x)+v\,g(t,x)F\big(\mu(\varphi)\big).
\end{equation*}
By the polar-coordinate integration formula,
\begin{equation*}
  \|g(r,x)\|_{q,p;[0,1]}
  =\left(\frac{d|B_1|}{d-\kappa p}\right)^{1/p}
  (1-\eta q)^{-1/q}<\infty .
\end{equation*}
Boundedness of $F$ gives
\begin{equation*}
  |b(t,x,\mu)|\leqslant K_1+G_0(t,x)+\|F(\cdot)\|_\infty g(t,x)
\end{equation*}
and the Kantorovich--Rubinstein duality theorem gives
\begin{equation*}
  |b(t,x,\mu)-b(t,x,\tilde\mu)|
  \leqslant g(t,x)\Lip(F)|(\mu-\tilde\mu)(\varphi)|
  \leqslant g(t,x)\Lip(F)\Lip(\varphi)\mathbb W_1(\mu,\tilde\mu).
\end{equation*}
Use the same $K_1$ as for $b_0$ in \eqref{eq:drift-growth}, take $K_2=0$ in
\eqref{eq:law}, and set
\begin{equation*}
  G(t,x)=G_0(t,x)+\|F(\cdot)\|_\infty g(t,x),
  \qquad H(t,x)
    =\Lip(F)\Lip(\varphi)g(t,x).
\end{equation*}
The Lipschitz bound also gives \eqref{eq:drift-continuity}, since
$\mathbb W_1\leqslant\mathbb W_\theta$. Taking $\theta=1$ for the tempered
stable process, Theorem \ref{th:unique} applies to every initial law in $\Pc_1$.

\smallskip
\noindent\emph{Critical case.} For $0<t<\mathrm{e}^{-2}$, take
\begin{equation*}
  g(t,x)=t^{-(1-1/\alpha)}(\log(\mathrm{e}/t))^{-2}\ind_{\{|x|\leqslant t^{1/\alpha}\}},
\end{equation*}
with zero extension in time. For $p,q$ in the critical case of \eqref{eq:sub},
\begin{equation*}
  \|g(t,\cdot)\|_p=|B_1|^{1/p}t^{-1/q}(\log(\mathrm{e}/t))^{-2},
  \qquad 0<t<\mathrm{e}^{-2}.
\end{equation*}
Choose $0<\delta<\mathrm{e}^{-2}$ with $\log(\mathrm{e}/\delta)>2q$.
The spatial norm then decreases on $(0,\delta)$, so its decreasing rearrangement
on $[0,\delta]$ gives
\begin{equation*}
  \norm{g(r,x)}_{L^{q,1}([0,\delta];L^p(\R^d))}
    =|B_1|^{1/p}\int_0^\delta\frac{\dd t}{t(\log(\mathrm{e}/t))^2}
  =\frac{|B_1|^{1/p}}{\log(\mathrm{e}/\delta)} .
\end{equation*}
The spatial norm is bounded on $[\delta,\mathrm{e}^{-2}]$, so $g\in L^{q,1}([0,\mathrm{e}^{-2}];L^p(\R^d))$.
For the unit vector $v$ above, set
\begin{equation*}
  b(t,x,\mu)=v\,g(t,x)
  \left(1+\int_{\R^d}(1\wedge |y|)\,\mu(\dd y)\right).
\end{equation*}
Since $1\wedge |y|$ takes values in $[0,1]$, $|b(t,x,\mu)|\leqslant2g(t,x)$.
The integrand is $1$-Lipschitz, so the Kantorovich--Rubinstein duality theorem gives
\begin{equation*}
  |b(t,x,\mu)-b(t,x,\tilde\mu)|
  \leqslant g(t,x)\mathbb W_1(\mu,\tilde\mu).
\end{equation*}
Thus \eqref{eq:drift-growth} and \eqref{eq:law} hold with $K_1=K_2=0$,
$G=2g$ and $H=g$. The bound in the law variable gives
\eqref{eq:drift-continuity} since $\mathbb W_1\leqslant\mathbb W_\theta$.
Theorem \ref{th:critical} then applies.

Fix $p_1,q_1$ in the subcritical case of \eqref{eq:sub} and set
$\delta_1:=1-1/\alpha-d/(\alpha p_1)>1/q_1$. For $0<t<\mathrm{e}^{-2}$,
\begin{equation*}
  \|g(t,\cdot)\|_{p_1}=|B_1|^{1/p_1}t^{-\delta_1}(\log(\mathrm{e}/t))^{-2}.
\end{equation*}
For each $K\geqslant0$, choose $t_*\in(0,\mathrm{e}^{-2})$ small enough that
$g(t,x)\geqslant2K$ on its spatial support for $0<t<t_*$. In that time interval
$(g(t,x)-K)_+\geqslant g(t,x)/2$, so
\begin{align*}
  \|(g(r,x)-K)_+\|_{q_1,p_1;[0,\mathrm{e}^{-2}]}^{q_1}
  &\geqslant 2^{-q_1}\int_0^{t_*}\|g(t,\cdot)\|_{p_1}^{q_1}\dd t\\
  &=2^{-q_1}|B_1|^{q_1/p_1}\int_0^{t_*}
    t^{-\delta_1 q_1}(\log(\mathrm{e}/t))^{-2q_1}\dd t=\infty .
\end{align*}
The integral in parentheses equals $0$ at $\mu=\delta_0$ and $1$ at
$\mu=\delta_{e_1}$. Thus
\begin{equation*}
  |b(t,x,\delta_0)|=|b(t,x,\delta_{e_1})-b(t,x,\delta_0)|=g(t,x).
\end{equation*}
Since $\mathbb W_1(\delta_0,\delta_{e_1})=1$, for
$\mathrm{d}t\,\mathrm{d}x$-a.e.\ $(t,x)$,
\eqref{eq:drift-growth} and \eqref{eq:law} imply
\begin{equation*}
  G(t,x)\geqslant(g(t,x)-K_1)_+,
  \qquad H(t,x)\geqslant(g(t,x)-K_2)_+.
\end{equation*}
Since $(g(t,x)-K)_+$ has infinite mixed norm for every $K\geqslant0$ and every
subcritical pair $p_1,q_1$, the two lower bounds rule out subcritical choices of
$G$ and $H$.
\end{example}

\begin{example}\label{ex:peano}
H\"older dependence on the law can lead to distinct weak solutions with the same initial law.
Take centered one-dimensional stable noise with $1<\alpha<2$, fix
$1\leqslant\theta<\alpha$, and put
\begin{equation*}
  X_0=0,\qquad h(y)=1\wedge(y_+)^\beta,
  \qquad b(t,x,\mu)
    =h\Big(\int_{\R}y\,\mu(\dd y)\Big),\qquad 0<\beta<1 .
\end{equation*}
The $\beta$-H\"older bound for $h$ gives
\begin{equation*}
  |b(t,x,\mu)-b(t,x,\eta)|
  \leqslant\left|\int_{\R}y\,(\mu-\eta)(\dd y)\right|^\beta
  \leqslant\mathbb W_1(\mu,\eta)^\beta .
\end{equation*}
This bound gives \eqref{eq:drift-continuity}, and $0\leqslant h\leqslant1$ gives
\eqref{eq:drift-growth} with $K_1=1$ and $G=0$.
For $\mu=\delta_\varepsilon$ and $\eta=\delta_0$ with $0<\varepsilon<1$, the ratio
$|b(t,x,\mu)-b(t,x,\eta)|/\mathbb W_1(\mu,\eta)=\varepsilon^\beta/\varepsilon=\varepsilon^{\beta-1}$
diverges as $\varepsilon\downarrow0$, so \assumptionlabel{U} fails.

Since $\E L_t=0$, \eqref{eq:sde} gives
\begin{equation*}
  \E X_t=\int_0^t h(\E X_r)\dd r,\qquad X_t=L_t+\E X_t.
\end{equation*}
For any waiting time $s\geqslant0$, put $t_s=s+(1-\beta)^{-1}$ and define
\begin{equation*}
  m_s(t)=
  \begin{cases}
    0, & t\leqslant s,\\
    ((1-\beta)(t-s))^{1/(1-\beta)}, & s<t<t_s,\\
    1+t-t_s, & t\geqslant t_s .
  \end{cases}
\end{equation*}
The function $m_s$ is locally absolutely continuous with $m_s(0)=0$ and
$m_s'(t)=h(m_s(t))$ for a.e.\ $t\geqslant0$. Set
\begin{equation*}
  X_t^s:=L_t+m_s(t)=L_t+\int_0^t h(m_s(r))\dd r,\qquad t\geqslant0 .
\end{equation*}
Since $\E X_t^s=m_s(t)$, this identity verifies \eqref{eq:sde}. The function $m_s$ is
deterministic and continuous, so $X^s$ is c\`adl\`ag and adapted to the natural
filtration of $L$, and its marginals remain in $\Pc_\theta$. Thus $X^s$ is a
weak solution as in Definition \ref{def:weak-solution}.
For $0\leqslant s_1<s_2$ and $s_1<t\leqslant s_2$,
\begin{equation*}
  \E X_t^{s_1}=m_{s_1}(t)>0=\E X_t^{s_2},
\end{equation*}
so $\Law(X_t^{s_1})\ne\Law(X_t^{s_2})$.
\end{example}

For $b(t,x,\mu)=0$ and deterministic initial states $x,y$, the difference of means
and the coupling with the same noise $L_t$ give
\begin{align*}
  |x-y|
  &=|\E(x+L_t)-\E(y+L_t)|
  \leqslant\mathbb W_1(\Law(x+L_t),\Law(y+L_t))\\
  &\leqslant \E|(x+L_t)-(y+L_t)|=|x-y|.
\end{align*}
Thus the linear order in the initial distance in \eqref{eq:main} is attained.

\bibliographystyle{plain}
\bibliography{references}
\end{document}